\documentclass[10pt,reqno,a4paper]{amsart}

\usepackage{amsmath,amssymb,amsthm,mathtools,bm,mathrsfs,color}
\usepackage[colorlinks=true,linkcolor=black,citecolor=black,urlcolor=blue]{hyperref}

\IfFileExists{dsfont.sty}{\usepackage{dsfont}}{\let\mathds\dsfallback}
\IfFileExists{bbm.sty}{\usepackage{bbm}}{}

\newtheorem{thm}{Theorem}[section]
\newtheorem{lem}[thm]{Lemma}
\newtheorem{prop}[thm]{Proposition}
\newtheorem{cor}[thm]{Corollary}

\theoremstyle{definition}
\newtheorem{definition}{Definition}[section]

\theoremstyle{remark}

\newtheorem*{remarks*}{Remarks}
\newtheorem*{remark*}{Remark}
\numberwithin{equation}{section}

\newcommand{\C}{\mathbb{C}}
\newcommand{\N}{\mathbb{N}}
\newcommand{\Z}{\mathbb{Z}}
\newcommand{\R}{\mathbb{R}}
\newcommand{\T}{\mathbb{T}}
\newcommand{\D}{\mathbb{D}}

\newcommand{\Mean}{\mathscr{M}}
\newcommand{\ov}{\overline}
\newcommand{\ran}{\mathrm{Ran}}
\renewcommand{\ker}{\mathrm{Ker}}
\newcommand{\dom}{\mathrm{Dom}}
\newcommand{\pt}{\partial}
\newcommand{\Cd}{\mathbb{C}^{d \times d}}
\renewcommand{\sp}{\sigma_{\mathrm{p}}}
\newcommand{\be}{\begin{equation}}
\newcommand{\ee}{\end{equation}}
\newcommand{\eps}{\varepsilon}
\newcommand{\Xu}{X_{\mathrm{u}}}
\newcommand{\Xs}{X_{\mathrm{s}}}
\newcommand{\weakto}{\rightharpoonup}
\newcommand{\eu}{\mathrm{e}}
\renewcommand{\Im}{\mathrm{Im}}
\renewcommand{\Re}{\mathrm{Re}}
\newcommand{\Ub}{\mathbf{U}}
\newcommand{\Vb}{\mathbf{V}}
\newcommand{\Wb}{\mathbf{W}}
\newcommand{\Fb}{\mathbf{F}}
\newcommand{\Gb}{\mathbf{G}}
\newcommand{\eb}{\mathbf{e}}
\newcommand{\hb}{\mathbf{h}}
\newcommand{\id}{I}
\newcommand{\Tr}{\mathrm{Tr}}
\newcommand{\Gr}{\mathsf{Gr}}
\newcommand{\Rat}{\mathcal{R}at}
\newcommand{\Xss}{\mathscr{X}}
\newcommand{\Es}{\mathscr{E}}
\newcommand{\Us}{\mathscr{U}}
\newcommand{\Ws}{\mathcal{W}}
\newcommand{\Ns}{\mathscr{N}}
\newcommand{\Tsv}{\mathcal{T}_v}
\renewcommand{\phi}{\varphi}
\newcommand{\uu}{\mathbf{u}}
\newcommand{\EE}{\mathcal{E}}
\newcommand{\dd}{\mathrm{d}}

\newcommand{\Wss}{\mathscr{W}}   
\newcommand{\Zss}{\mathscr{Z}}   
\newcommand{\gb}{\mathbf{g}}     
\newcommand{\Qb}{\mathbf{Q}}     
\newcommand{\qb}{\mathbf{q}}     
\newcommand{\Ss}{\mathscr{S}}    
\newcommand{\Qs}{\mathscr{Q}}    

\newcommand{\Ms}{\mathcal{M}}    
\newcommand{\one}{\mathds{1}_d}

\catcode`@=11
\def\section{\@startsection{section}{1}%
  \z@{1.5\linespacing\@plus\linespacing}{.5\linespacing}%
  {\normalfont\bfseries\large\centering}}
\catcode`@=12

\makeatletter
\def\@cite#1#2{[\textbf{#1\if@tempswa , #2\fi}]}
\def\@biblabel#1{[\textbf{#1}]}
\makeatother

\begin{document}

\title[HWM on $\R$: GWP in energy space and soliton resolution]{The half-wave maps equation on the real line: \\ global well-posedness in energy space and soliton resolution}

\author{Patrick G\'erard}
\address{Universit\'e Paris-Saclay, Laboratoire de Math\'ematiques d'Orsay, CNRS, UMR 8628, 91405 Orsay, France}
\email{patrick.gerard@universite-paris-saclay.fr}

\author{Enno Lenzmann}
\address{Universit\"at Basel, Departement Mathematik und Informatik, Spiegelgasse 1, CH-4051 Basel, Switzerland}
\email{enno.lenzmann@unibas.ch}

\date{\today}

\begin{abstract}
We study the energy-critical half-wave maps equation on the real line 
\begin{equation} \tag{HWM} 
\partial_t \mathbf{U} = -\frac{i}{2} [ \mathbf{U}, |D| \mathbf{U}] \quad \mbox{with} \quad (t,x) \in \mathbb{R} \times \mathbb{R} 
\end{equation} 
for maps $\mathbf{U}(t,x)$ with values in the complex Grassmannian $\mathsf{Gr}_k(\mathbb{C}^d)$ for given integers $d \geq 2$ and $0 \leq k \leq d$. In particular, our analysis includes the case with target $\mathbb{S}^2 \cong \mathsf{Gr}_1(\mathbb{C}^2)$.
  
We prove that (HWM) is globally well-posed for arbitrarily large initial data in the energy space: the flow for rational initial data obtained in \cite{GeLe-25} extends uniquely to a continuous flow on the full energy space. The key tool is a general stability principle for explicit formulae on vector-valued Hardy spaces on $\mathbb{R}$, which characterizes the unitarity of the explicit formula in terms of the strong stability of an associated contraction semigroup. This principle also applies to other completely integrable PDEs on the real line with explicit formulae.

Furthermore, we show that every finite-energy traveling solitary wave of this flow has a smooth rational profile, and we obtain energy quantization and a spectral characterization in terms of the associated Toeplitz operator. Finally, we establish soliton resolution for all initial data in the energy-type space $H^{1/2}_\bullet$, which consists of all finite-energy data for (HWM) with a limit as $|x| \to \infty$. We prove that every solution asymptotically decomposes into a sum of traveling solitary waves as $t \to \pm \infty$ and no radiation term occurs.  For nonrational initial data, the solution resolves into infinitely many traveling solitary waves.
  
The results on global well-posedness and soliton resolution were previously announced by the authors in \cite{GeLe-26, Le-26}.
\end{abstract}
  
 \maketitle

\setcounter{tocdepth}{1}
\tableofcontents

\section{Introduction and main results}

\label{sec:intro}

We consider the half-wave maps equation on the real line with target $\Gr_k(\C^d)$, which reads
\be \tag{HWM} \label{eq:HWM}
\pt_t \Ub = -\frac{i}{2} [ \Ub, |D| \Ub ] \quad \mbox{for $\Ub : \R \times \R \to \Gr_k(\C^d)$}.
\ee
Here $d \geq 2$ and $0 \leq k \leq d$ are integers, $[A,B] = AB - BA$ denotes the commutator of matrices, $D = -i \pt_x$ and $|D| = \sqrt{-\pt_x^2}$. Following \cite{GeLe-25}, we identify the complex Grassmannian of the $k$-dimensional subspaces of $\C^d$ with the set of matrices
$$
\Gr_k(\C^d) = \{ U \in \Cd \mid \mbox{$U^* = U$, $U^2 = \one$ and $\Tr(U) = d - 2k$} \} ,
$$ 
which is a compact K\"ahler manifold of (real) dimension $2k(d-k)$. Recall that $\Gr_1(\C^2) \cong \mathbb{CP}^1 \cong \mathbb{S}^2$; writing $\Ub = \mathbf{u} \cdot \boldsymbol{\sigma}$ with $\uu \in \mathbb{S}^2$ and the standard Pauli matrices $\bm{\sigma}=(\sigma_1, \sigma_2, \sigma_3)$, we can recast \eqref{eq:HWM} with target $\Gr_1(\C^2)$ into the half-wave maps equation in its original vector form with target $\mathbb{S}^2 \subset \R^3$, i.e.,
\be \label{eq:HWM_sphere}
\pt_t \mathbf{u} = \mathbf{u} \times |D| \mathbf{u} \quad \mbox{for $\mathbf{u} : \R \times \R \to \mathbb{S}^2$},
\ee
where $\times$ denotes the cross product in $\R^3$. This vectorial formulation of the half-wave maps equation arises as the continuum limit of the classical Haldane--Shastry spin chain \cite{ZhSt-15}; see also \cite{LeSc-18, GeLe-18, Le-18, BeKlLa-20} for the analysis of \eqref{eq:HWM_sphere} and its completely integrable structure. For half-wave maps from $\R^n$ into $\mathbb{S}^2$ in higher dimensions $n \geq 3$, we refer to \cite{KrSi-18, KiKr-21, Li-21, Ma-24} for global well-posedness results for small critical data.

For every target $\Gr_k(\C^d)$, we recall from \cite{GeLe-25} that \eqref{eq:HWM} features a Lax pair structure involving the Toeplitz and Hankel operators given through the matrix-valued symbol $\Ub$, namely
$$
T_{\Ub} \Fb = \Pi_+ (\Ub \Fb) \quad \mbox{and} \quad H_{\Ub}(\Fb) = (\id- \Pi_+) (\Ub \Fb),
$$
which act on the Hardy space
$$
L^2_+(\R; \C^{d \times d}) = \{ \Fb \in L^2(\R; \C^{d \times d}) \mid \mathrm{supp} \, \widehat{\Fb} \subset [0, \infty) \}.
$$
Here $\Pi_+$ denotes the Cauchy--Szeg\H{o} projection onto $L^2_+(\R; \Cd)$, i.e.,
$$
\widehat{(\Pi_+ \Fb)}(\xi) = \mathds{1}_{\{ \xi \geq 0\}} \widehat{\Fb}(\xi) \quad \mbox{for} \quad \Fb \in L^2(\R; \Cd).
$$ 
We recall that the Paley--Wiener theorem allows us to identify elements $\Fb \in L^2_+$ with holomorphic functions $\Fb : \C_+ \to \Cd$ such that $\sup_{y >0} \int_{\R} |\Fb(x+iy)|_F^2 \, dx < \infty$. Throughout this paper, we freely use this identification.

From the PDE perspective, the half-wave maps equation is quasi-linear and energy-critical with respect to the conserved energy given by\footnote{Our choice of the numerical factor $\frac{1}{4 \pi}$ yields that $d \, E(\Ub)=\Tr(K_{\Ub})$ with the trace-class operator $K_{\Ub} = \id - T_{\Ub}^2$. However, the reader should be aware of the fact that other conventions for the energy are also used, e.g., the energy for \eqref{eq:HWM} is taken to be $\frac{1}{2} \| \Ub \|_{\dot{H}^{1/2}}^2$  in \cite{GeLe-25}.}
\be \label{def:energy}
E(\Ub) := \frac{1}{4 \pi} \| \Ub \|_{\dot{H}^{1/2}}^2 = \frac{1}{8 \pi^2} \int_\R \! \int_\R \frac{ | \Ub(x) - \Ub(y) |_F^2 }{ |x-y|^2 } \, dx \, dy,
\ee
where $|A|_F = \sqrt{\Tr(A A^*)}$ denotes the Frobenius norm of a matrix. Moreover, the energy is invariant under the Cayley transform $\R \to \pt \D \setminus \{i \}$; see Subsection \ref{subsec:setup}.

In \cite{GeLe-25}, we established global well-posedness and soliton resolution for \eqref{eq:HWM} on $\R$ with \emph{rational} initial data by means of an explicit formula for the solution in the spirit of \cite{Ge-23}. More precisely, for every rational initial datum $\Ub_0 : \R \to \Gr_k(\C^d)$, there exists a unique global smooth solution. In addition, the corresponding solution decomposes into a finite sum of traveling solitary waves as $|t| \to \infty$ with no radiation, provided that the discrete spectrum of the Toeplitz operator $T_{\Ub_0}$ is simple. In the subsequent work \cite{GeLe-26}, we proved global well-posedness for \eqref{eq:HWM} on the torus $\T$ in the full energy space $H^{1/2}(\T; \Gr_k(\C^d))$ without any rationality assumption, and we also obtained almost periodicity in time of the corresponding solutions; compare \cite{GeKaTo-23} for the corresponding results on the Benjamin--Ono equation on $\T$. A central and new ingredient in \cite{GeLe-26} is a so-called \emph{stability principle for explicit formulae} for a general class of integrable equations posed on the torus.

The aim of the present paper is to extend the theory developed in \cite{GeLe-25, GeLe-26} to the real line setting and beyond rational data. First, we prove that the flow on rational maps extends uniquely to a continuous flow on the full energy space $\dot{H}^{1/2}(\R; \Gr_k(\C^d))$, as well as on the smaller energy-type space $H^{1/2}_\bullet(\R; \Gr_k(\C^d))$, which consists of all finite-energy maps with a limit as $|x| \to \infty$. This is the real-line counterpart of \cite{GeLe-26}. Second, we prove soliton resolution for \emph{every} initial datum in $H^{1/2}_\bullet(\R; \Gr_k(\C^d))$. In contrast to \cite{GeLe-25}, we assume neither rational data nor a simple discrete spectrum of $T_{\Ub_0}$. 

\subsection{Functional setup}
\label{subsec:setup}
Let $d \geq 2$ and $0 \leq k \leq d$ be fixed integers. The energy space for \eqref{eq:HWM} is given by
\begin{align}
\dot{H}^{1/2}(\R; \Gr_k(\C^d)) := \big \{ \Ub \in L^\infty(\R; \Cd) \mid \ &\mbox{$E(\Ub) < \infty$ and} \nonumber \\ 
& \mbox{$\Ub(x) \in \Gr_k(\C^d)$ for a.e.~$x \in \R$} \big \} . \label{def:Hhalf_dot}
\end{align}
For notational convenience, we shall often omit the dependence on fixed integers $k$ and $d$ and use the short-hand notation 
\be \label{def:EE}
\EE := \dot{H}^{1/2}(\R; \Gr_k(\C^d)).
\ee
As detailed in Appendix \ref{sec:spaces}, we  see that $\EE$ is a complete metric space when equipped with its natural metric $\dd_\EE$. From \cite{GeLe-25} we recall that the Cayley map $\mathcal{S} : \R \to \pt \D \setminus \{ i \}$ with $\mathcal{S}(x) = i \frac{x-i}{x+i}$ satisfies
$$
\| \Ub \|_{\dot{H}^{1/2}(\R)} = \| \Ub \circ \mathcal{S}^{-1} \|_{\dot{H}^{1/2}(\T)}
$$
for every measurable map $\Ub : \R \to \Gr_k(\C^d)$; in particular, $\Ub \in \EE$ if and only if $\Ub \circ \mathcal{S}^{-1} \in H^{1/2}(\T; \Gr_k(\C^d))$.
Note, however, that \eqref{eq:HWM} itself is {\em not} invariant under conformal transformations. In particular, the flow construction in \cite{GeLe-26} on $\T$ cannot be transferred to \eqref{eq:HWM} on $\R$ by a simple conformal mechanism. 

For our analysis below, we also introduce the following family of spaces  
\begin{align}
H^{s}_\bullet(\R; \Gr_k(\C^d)) := \big \{ \Ub = \Ub_\infty + \Vb \mid \ & \Ub_\infty \in \Gr_k(\C^d), \ \Vb \in H^{s}(\R; \Cd), \nonumber \\
& \mbox{$\Ub(x) \in \Gr_k(\C^d)$ for a.e.~$x \in \R$} \big \} \label{def:Hbullet_s}
\end{align}
for every $s \geq 1/2$. Again, we shall often use the short-hand notation $H^{s}_\bullet$. The spaces $H^s_{\bullet}$ are complete metric spaces endowed with their natural metric $\dd^s_\bullet$; see Appendix \ref{sec:spaces} for details. Likewise, we set $H^\infty_\bullet := \bigcap_{s \geq 1/2} H^s_\bullet$ equipped with its induced Fr\'echet topology.

We remark that $H^{1/2}_\bullet \subset \EE$ with a (uniformly Lipschitz) continuous embedding as metric spaces, where the inclusion is strict in the nontrivial cases $1 \leq k \leq d-1$. The reason for introducing $H^{1/2}_\bullet$ is that our analysis will provide an explicit formula for solutions in this class, which makes the discussion of soliton resolution naturally accessible.  

From \cite{GeLe-25} we recall the space of rational maps from $\R$ into $\Gr_k(\C^d)$ denoted by
$$
\mathcal{R}at(\R; \Gr_k(\C^d)) := \{ \Ub : \R \to \Gr_k(\C^d) \mid \mbox{$\Ub(x)$ is a rational function of $x \in \R$} \big \},
$$
and clearly $\mathcal{R}at(\R; \Gr_k(\C^d)) \subset H^{\infty}_\bullet(\R; \Gr_k(\C^d))$. In Appendix \ref{sec:spaces}, we show that $\mathcal{R}at(\R; \Gr_k(\C^d))$ is dense in the metric spaces $\EE$ and $H^{1/2}_\bullet$.

\subsection{Global well-posedness in the energy space}
 From \cite{GeLe-25} we first recall the following global well-posedness result for \eqref{eq:HWM} with rational initial data along with an explicit formula for the corresponding solutions. 

\begin{thm}[GWP for rational data and explicit formula \cite{GeLe-25}] \label{thm:gwp_rat}
Let $d \geq 2$ and $0 \leq k \leq d$ be integers. For every $\Ub_0 \in \mathcal{R}at(\R; \Gr_k(\C^d))$, there exists a unique global solution $\Ub \in C(\R; H^\infty_\bullet(\R; \Gr_k(\C^d)))$ of \eqref{eq:HWM} with $\Ub(0) = \Ub_0$. Moreover, the following properties hold.
\begin{enumerate}
\item[(i)] \underline{Preservation of rationality}: $\Ub(t) \in \mathcal{R}at(\R; \Gr_k(\C^d))$ for all $t \in \R$.
\item[(ii)] \underline{Explicit formula}: If $\Ub_0 = \Ub_\infty + \Vb_0$ with the constant matrix $\Ub_\infty \in \Gr_k(\C^d)$, then
$$
\Ub(t) = \Ub_\infty + \Vb(t) \quad \mbox{for all $t \in \R$}
$$ 
with $\Vb(t) = \Pi_+ \Vb(t) + (\Pi_+ \Vb(t))^*$. Moreover, we have
$$
\Pi_+ \Vb(t,z) = \frac{1}{2 \pi i} I_+ \big [ (X^* + t T_{\Ub_0} - z \id)^{-1} \Pi_+ \Vb_0 \big ] \quad \mbox{for $(t,z) \in \R \times \C_+$}.
$$
\end{enumerate}
\end{thm}

Here $X^*$ is the generator of the adjoint Lax--Beurling semigroup on $L^2_+(\R; \Cd)$, i.e., the adjoint of the multiplication by $x$, and the operator $I_+(\Fb) = \widehat{\Fb}(0^+)$ is the boundary trace on $\dom(X^*)$. Furthermore, we recall $T_{\Ub_0}$ denotes the Toeplitz operator on $L^2_+(\R; \Cd)$ with the matrix-valued symbol given by the initial datum $\Ub_0$; we refer to Section \ref{sec:prelim} for a more detailed recap of these definitions.

\begin{remark*}
Local well-posedness of \eqref{eq:HWM} in $H^s_\bullet$ for every $s > 3/2$ follows from an iterative Kato-type scheme; see \cite{GeLe-25}. However, energy conservation only controls the homogeneous $\dot{H}^{1/2}$-norm, and the known conserved quantities for \eqref{eq:HWM} do not suffice to globalize these solutions; see also the discussion for the torus case in \cite{GeLe-26} and Peller's theorem \cite{Pe-03}. For rational initial data, global existence is obtained in \cite{GeLe-25} from the explicit formula stated above, where rationality reduces the analysis to finite-dimensional subspaces. Note also that solutions $\Ub \in C(\R; H^\infty_\bullet(\R; \Gr_k(\C^d)))$ of \eqref{eq:HWM} are smooth in space-time.
\end{remark*}

In view of the above result for rational initial data and the density of rational maps in $\EE$ and $H^{1/2}_\bullet$ (see Lemmas \ref{lem:dense_E} and \ref{lem:dense_Hbullet}), it is a natural question whether global well-posedness for \eqref{eq:HWM} can be obtained by extension to all finite-energy data in the sense of constructing a unique and continuous flow map. As a starting point, we introduce  the following $t$-dependent family of maps: For every initial datum $\Ub_0 \in \EE$ and $t \in \R$, we define the linear map $\Us(t) : L^2_+(\R; \Cd) \to L^2_+(\R; \Cd)$ by the {\em explicit-type formula} through
\be \label{def:Us}
 (\Us(t) \Fb)(z) := \frac{1}{2 \pi i} I_+ \big [ (X^* + t T_{\Ub_0} - z \id)^{-1} \Fb \big ] \quad \mbox{with $z \in \C_+$}
\ee
for any $\Fb \in L^2_+(\R; \Cd)$. It is straightforward to see that $\Us(t)$ defines a contraction, i.e., we have $\| \Us(t) \Fb \|_{L^2} \leq \| \Fb \|_{L^2}$. We will show that $\Us(t)$ is in fact {\em unitary} for all $t \in \R$ for every initial datum $\Ub_0 \in \EE$. This fact will be a key step for constructing a unique and continuous flow map for initial data in $\EE$ by extension from rational smooth solutions, as stated in the following main result.

\begin{thm}[Global well-posedness in $\EE$] \label{thm:gwp_E}
Let $d \geq 2$ and $0 \leq k \leq d$ be integers. Then there exists a unique continuous map
$$
\Phi : \R \times \EE \to \EE, \quad (t, \Ub_0) \mapsto \Phi_t(\Ub_0)
$$
such that the following properties with $\Ub(t) := \Phi_t(\Ub_0)$ hold for every $\Ub_0 \in \EE$.
\begin{enumerate}
\item[(i)] \underline{Solution}: $\Ub \in C(\R; \EE)$ is a weak solution of \eqref{eq:HWM} in the sense of Definition \ref{def:weak} with $\Ub(0) = \Ub_0$.
\item[(ii)] \underline{Energy conservation}: $E(\Ub(t)) = E(\Ub_0)$ for all $t \in \R$.
\item[(iii)] \underline{Lax evolution}: The map $\Us(t)$ in \eqref{def:Us} is unitary on $L^2_+(\R; \C^{d \times d})$ and 
$$
T_{\Ub(t)} = \Us(t) T_{\Ub_0} \Us(t)^*.
$$
\item[(iv)] \underline{Continuous dependence}: For any $T> 0$ and $\Ub_{0,n} \to \Ub_0$ in $\EE$, we have
$$
\mbox{$\Phi_t(\Ub_{0,n}) \to \Phi_t(\Ub_0)$ in $\EE$ uniformly in $t \in [-T,T]$}.
$$
\item[(v)] \underline{Group property}: $\Phi_{t+s}(\Ub_0) = \Phi_t(\Phi_s(\Ub_0))$ for all $t, s \in \R$.
\item[(vi)] \underline{Rational data:} If $\Ub_0$ is rational, then $\Ub(t) = \Phi_t(\Ub_0)$ coincides with the unique solution in $C(\R; H^\infty_\bullet(\R; \Gr_k(\C^d)))$ from Theorem \ref{thm:gwp_rat}.
\end{enumerate}
\end{thm}

\begin{remark*}
We do not address the uniqueness of weak solutions for \eqref{eq:HWM} in the class $C(\R; \EE)$. Thus uniqueness here refers to the flow map $\Phi$ as the unique continuous extension of the global flow initially obtained from rational data.
\end{remark*}

Next, we obtain global well-posedness in the smaller energy-type space $H^{1/2}_\bullet \subset \EE$, which will follow from  restricting the flow map $\Phi$  to this subspace. Moreover, for initial data in $H^{1/2}_\bullet$, we can show that the dynamics of the solution itself is propagated by the unitary map $\Us(t)$ from above. In particular, this fact will enable us to prove soliton resolution below for such initial data.

\begin{thm}[Global well-posedness and explicit formula in $H^{1/2}_\bullet$] \label{thm:gwp}
Let $d \geq 2$ and $0 \leq k \leq d$ be integers. Then there exists a unique continuous map
$$
\Phi : \R \times H^{1/2}_\bullet(\R; \Gr_k(\C^d)) \to H^{1/2}_\bullet(\R; \Gr_k(\C^d)), \quad (t, \Ub_0) \mapsto \Phi_t(\Ub_0)
$$
such that all properties  in Theorem \ref{thm:gwp_E} hold with $\EE$ replaced by $H^{1/2}_\bullet(\R; \Gr_k(\C^d))$. 

Moreover, if $\Ub_0 = \Ub_\infty + \Vb_0 \in H^{1/2}_\bullet(\R; \Gr_k(\C^d))$ with $\Ub_\infty \in \Gr_k(\C^d)$, then $\Ub(t) = \Ub_\infty + \Vb(t)$ for $t\in \R$ with $\Vb(t) = \Pi_+ \Vb(t) + (\Pi_+ \Vb(t))^*$ and it holds
$$
\Pi_+ \Vb(t) = \Us(t) \Pi_+ \Vb_0 \quad \mbox{for $t \in \R$}
$$
with the unitary map $\Us(t)$ from the explicit formula \eqref{def:Us}. As a consequence, we have that $\| \Vb(t) \|_{L^2} = \| \Vb_0 \|_{L^2}$ for $t \in \R$.
\end{thm}

\subsection{Traveling solitary waves under the flow on $\EE$}
To prepare our analysis of soliton resolution for \eqref{eq:HWM}, let us first introduce the notion of its {\em traveling solitary waves} under the flow $\Phi$ given by Theorem \ref{thm:gwp_E} above.
\begin{definition} \label{def:tsw}
Let $v \in \R$ be given. We say that $\Qb_v \in \EE$ is a {\em traveling solitary wave profile} with velocity $v$ if the flow map $\Phi$ from Theorem \ref{thm:gwp_E} satisfies
$$
\boxed{\Phi_t(\Qb_v) = \Qb_v(\cdot - vt) \quad \mbox{for all $t \in \R$}.}
$$
In this case, we call $\Ub_v(t,x) := \Qb_v(x-vt)$ a {\em traveling solitary wave} under the flow $\Phi$ from Theorem \ref{thm:gwp_E}.
\end{definition}

\begin{remarks*}
1) By Theorem \ref{thm:gwp_E} (i), every traveling solitary wave $\Ub_v$ is a weak solution of \eqref{eq:HWM} in $C(\R; \EE)$. However, we remind the reader that we do not have an unconditional uniqueness result of weak solutions in $C(\R; \EE)$ at hand. Thus, we define traveling solitary waves through the flow map $\Phi$ rather than as weak solutions in $C(\R; \EE)$ of \eqref{eq:HWM} with the form $\Ub(t,x)=\Qb_v(x-vt)$. In particular, the Lax evolution in Theorem \ref{thm:gwp_E} (iii) is available for $\Ub_v(t) = \Phi_t(\Qb_v)$, which is the starting point of the proof of Theorem \ref{thm:sol} below.

2) It is easy to see that the profiles $\Qb_v \in \EE$ are weak solutions of
\be \label{eq:Qbv}
[\Qb_v, |D| \Qb_v] = 2v D \Qb_v.
\ee
For $v=0$, we note that the profiles $\Qb_{0} \in \EE$ are (weakly) {\em half-harmonic maps} from $\R$ to $\Gr_k(\C^d)$; see \cite{DaRi-11a, DaRi-11b, MiSi-15} for the theory of half-harmonic maps. 

3) Every constant map $\Qb_v \in \Gr_k(\C^d)$ is a (trivial) traveling solitary wave profile.  

4) By the scaling invariance of \eqref{eq:HWM}, which is inherited by the flow map $\Phi$ (first for rational data by the uniqueness statement in Theorem \ref{thm:gwp_rat}, and then by density), the rescaled function $\Qb_{v, \lambda}(x) := \Qb_v(\lambda x)$ with any constant $\lambda > 0$ is also a traveling solitary wave profile with velocity $v \in \R$ and the energy $E(\Qb_{v,\lambda}) = E(\Qb_v)$.
\end{remarks*}

By applying Theorem \ref{thm:gwp_E} to the initial datum given by the profile $\Qb_v \in \EE$ for a traveling solitary wave combined with further use of the underlying Lax pair structure, we deduce the following main result.

\begin{thm}[Structure of traveling solitary wave profiles] \label{thm:sol}
Let $d \geq 2$ and $0 \leq k \leq d$ be integers, and suppose that $v \in \R$. Assume that  $\Qb_v \in \EE$ is a traveling solitary wave profile in the sense of Definition \ref{def:tsw}. Then the following holds.
\begin{enumerate}
\item[(i)] \underline{Rationality and smoothness}: $\Qb_v \in \mathcal{R}at(\R; \Gr_k(\C^d)) \subset H^\infty_\bullet(\R; \Gr_k(\C^d))$.
\item[(ii)] \underline{Triviality}: If $|v| \geq 1$, then $E(\Qb_v) =0$ and hence $\Qb_v \equiv \mathrm{const}$.
\item[(iii)] \underline{Energy quantization}: If $|v| < 1$ and $\Qb_v$ is nonconstant, then 
$$
\boxed{E(\Qb_v) =  (1-v^2) \cdot m}
$$
with the integer $m= \frac{1}{d} \dim \ker (T_{\Qb_v} - v \id) \geq 1$. 
\item[(iv)] \underline{Spectral characterization}: A nonconstant map $\Qb \in \EE$ is a traveling solitary wave profile for \eqref{eq:HWM} with  velocity $v \in (-1, 1)$ if and only if the discrete spectrum of the Toeplitz operator $T_{\Qb}$ satisfies $\sigma_{\dd}(T_{\Qb}) = \{ v \}$.
\end{enumerate}
\end{thm}

\begin{remarks*}
1) Note that the Toeplitz operator $T_{\Qb_v}$ acts on the Hardy space $L^2_+(\R; \Cd)$ and it is straightforward to see that $\dim \ker (T_{\Qb}- v \id)$ must be an integer multiple of $d$. Thus the number $m \in \N$ in (iii) is indeed an integer. Alternatively, we could consider the Toeplitz operator $T_{\Qb_v}$ as acting on $L^2_+(\R; \C^d)$, where the factor $1/d$ could be discarded in (iii).

2) The rationality of the profiles $\Qb_v$ and hence their smoothness will be shown by purely operator-theoretic arguments here. Thus no (delicate) elliptic regularity for the profiles $\Qb_v \in \EE$ is needed below.

3) For target $\mathbb{S}^2 \cong \Gr_1(\C^2)$, all traveling solitary wave profiles for \eqref{eq:HWM} were completely classified by \cite{LeSc-18} in terms of finite Blaschke products along with energy quantization. We remind the reader of our choice of the prefactor in \eqref{def:energy}. For the target $\mathbb{S}^2 \cong \Gr_1(\C^2)$ written in vectorial form via $\Ub = \uu \cdot \bm{\sigma}$ with $\uu \in \mathbb{S}^2$, the quantization formula for traveling solitary wave profiles $\mathbf{u}_v : \R \to \mathbb{S}^2$ with $\Qb_v = \mathbf{u}_v \cdot \bm{\sigma}$ in (iii) becomes
$$
\frac {1}{2} \| \mathbf{u}_v \|_{\dot{H}^{1/2}}^2 = \pi (1-v^2) \cdot m, 
$$
which is in agreement with the quantization result derived in \cite{LeSc-18} for the $\mathbb{S}^2$-case. However, the analysis in \cite{LeSc-18} is specific to the target $\mathbb{S}^2$ and does not carry over to the general case $\Gr_k(\C^d)$.
\end{remarks*}

\subsection{Soliton resolution in $H^{1/2}_\bullet$}
We now turn to the final main result of this paper, where we obtain soliton resolution for the global solutions arising from initial data in $H^{1/2}_\bullet$, as provided by Theorem \ref{thm:gwp}. 

To state this result, we fix integers $d \geq 2$ and $0 \leq k \leq d$, and we consider an initial datum
$$
\Ub_0 = \Ub_\infty + \Vb_0 \in H^{1/2}_\bullet(\R; \Gr_k(\C^d))
$$
with some constant matrix $\Ub_\infty \in \Gr_k(\C^d)$. For the corresponding bounded self-adjoint Toeplitz operator 
$$
T_{\Ub_0} : L^2_+(\R; \Cd) \to L^2_+(\R; \Cd), \quad \Fb \mapsto T_{\Ub_0} \Fb := \Pi_+(\Ub_0 \Fb)
$$
we record the following key spectral facts (see Lemmas \ref{lem:trace} and \ref{lem:sr_spec}  below).
\begin{itemize}
\item[(P1)] Its discrete spectrum satisfies $\sigma_\dd(T_{\Ub_0}) \subset (-1,1)$.
\item[(P2)] $\sigma_\dd(T_{\Ub_0})$ is finite if and only if $\Ub_0 \in \mathcal{R}at(\R; \Gr_k(\C^d))$.
\item[(P3)] It holds that
$$
\Pi_+ \Vb_0 = \sum_{v \in \sigma_\dd(T_{\Ub_0})} P_v \Pi_+  \Vb_0,
$$
where $P_v$ denotes the orthogonal projection onto the finite-dimensional eigenspace $\mathcal{E}_v = \ker (T_{\Ub_0} - v \id)$ with $v \in \sigma_\dd(T_{\Ub_0})$. 
\end{itemize}
Note that (P3) states that the positive frequency part $\Pi_+ \Vb_0$ is entirely supported on the discrete spectrum of $T_{\Ub_0}$. By using the explicit formula for the evolution of $\Pi_+ \Vb(t)$ this spectral fact will imply that `no radiation'  occurs in the soliton resolution, i.e., we obtain resolution into a (possibly infinite) sum of traveling solitary waves generated by the discrete spectrum of $T_{\Ub_0}$.

We have the following main result.  
\begin{thm}[Soliton resolution in $H^{1/2}_\bullet$] \label{thm:sr}
Let $d \geq 2$ and $0 \leq k \leq d$ be integers. Suppose that $\Ub_0 = \Ub_\infty + \Vb_0 \in H^{1/2}_\bullet(\R; \Gr_k(\C^d))$ and denote by $\Ub(t) = \Phi_t(\Ub_0) \in C(\R; H^{1/2}_\bullet)$ the corresponding solution of \eqref{eq:HWM} given by Theorem \ref{thm:gwp}. Furthermore, let $(v_i)_{i=1}^M$ with $M \in \N \cup \{ \infty \}$ be an enumeration of $\sigma_\dd(T_{\Ub_0})$.

Then
$$
\lim_{N \to \infty} \limsup_{|t| \to \infty} \left \| \Ub(t) - \sum_{i=1}^N \Qb_{v_i}( \cdot - v_i t) + (N-1) \Ub_\infty \right \|_{H^{1/2}} = 0,
$$
where each $\Qb_{v_i} \in \mathcal{R}at(\R; \Gr_k(\C^d))$ is a traveling solitary wave profile for \eqref{eq:HWM} in the sense of Definition \ref{def:tsw} with velocity $v_i \in (-1,1)$ and 
$$
E(\Qb_{v_i}) = (1-v_i^2) \cdot m_{v_i}, \quad \lim_{|x| \to \infty} \Qb_{v_i}(x) = \Ub_\infty,
$$ 
with the integers $m_{v_i} = \frac{1}{d} \dim \ker (T_{\Ub_0} - v_i \id) \geq 1$. \end{thm}

\begin{remarks*}
1) For finite $M < \infty$, the sum $\sum_{i=1}^N \ldots$  is understood as the finite sum $\sum_{i=1}^M \ldots$ whenever $N \geq M$.

2) In fact, we will prove a more quantitative version of this result for passing to the limit $N \to \infty$; see Theorem \ref{thm:sr_N} below.

3) The correction by the constant matrix $(N-1) \Ub_\infty$ is needed when taking the inhomogeneous $H^{1/2}$-norm above, since each profile $\Qb_{v_i}$ contains the constant $\Ub_\infty$. The homogeneous (semi-)norm $\| \cdot \|_{\dot{H}^{1/2}}$ is insensitive to additive constants and  we thus deduce that
\be \label{eq:limit_sol}
\lim_{N \to \infty} \limsup_{|t| \to \infty} \left \| \Ub(t) - \sum_{i=1}^N \Qb_{v_i}(\cdot - v_i t) \right \|_{\dot{H}^{1/2}} = 0.
\ee
4) It is a natural question whether the limits $N \to \infty$ and $|t| \to \infty$ can be interchanged. For rational data $\Ub_0$, this is true, since $M$ is finite in this case. Thus we directly deduce that
$$
\lim_{|t| \to \infty} \left \| \Ub(t) - \sum_{i=1}^M \Qb_{v_i}(\cdot - v_i t) \right \|_{\dot{H}^{1/2}}  = 0
$$
provided that $\Ub_0 \in \mathcal{R}at(\R; \Gr_k(\C^d))$. This extends the result in \cite{GeLe-25}, where the additional spectral assumption $m_{v_i}=1$ for $i=1, \ldots, M$ was imposed. However, for nonrational data $\Ub_0 \in H^{1/2}_\bullet$, we do not expect that the limits in \eqref{eq:limit_sol} can be interchanged, unless some extra condition is imposed.
 
 5) It would be desirable to extend Theorem \ref{thm:sr} to the full energy space $\EE$. However, we face two difficulties here. First, in contrast to data in $H^{1/2}_\bullet$, we do not have an explicit formula for the solution $\Us(t)$ itself, but we only have the Lax evolution by the unitary propagator $\Us(t)$. Second, a decisive step for obtaining soliton resolution by the approach below is to show that the eigenfunctions of $T_{\Ub_0}$ in the discrete spectrum belong to $\dom (X^*)$. For symbols $\Ub_0 \in \EE$, this domain property may fail in general.
 
 6) In their recent work \cite{TT-26}, the authors also obtained global well-posedness for \eqref{eq:HWM} in $H^{1/2}_\bullet$ and soliton resolution for data in $H^{1/2}_\bullet$ with an additional spectral condition, i.e., the discrete spectrum of $T_{\Ub_0}$ is simple. Note that Theorem \ref{thm:sr} applies to {\em all} initial data in $H^{1/2}_\bullet$ and allows for traveling solitary wave profiles $\Qb_{v_i}$ with any degree $m_{v_i} \geq 1$.
\end{remarks*}

\subsection{Strategy of the proofs}

\label{subsec:strategy}

Let us briefly describe the main ideas behind the proofs of the main results in this paper.

\medskip
\noindent \emph{Constructing the flow map.} 
Our starting point is the previous global well-posedness result for \eqref{eq:HWM} with rational initial data together with the corresponding explicit formula \cite{GeLe-25}. In order to obtain the flow map $\Phi$ as stated in Theorem \ref{thm:gwp_E} for initial data $\Ub_0 \in \EE$ in the full energy space, we take a sequence of rational initial data $\Ub_{0,n} \to \Ub_0$ in $\EE$ (by density) and consider the corresponding sequence of maps $\Us_n(t)$ in \eqref{def:Us} with rational datum $\Ub_{0,n}$. From the analysis in \cite{GeLe-25} we recall the following facts.
\begin{itemize}
\item For each $t \in \R$, the map $\Us_n(t)$ is unitary on $L^2_+(\R; \Cd)$.
\item By the Lax evolution, we have the intertwining relation for all $t \in \R$:
$$
T_{\Ub_n(t)} \Us_n(t) = \Us_n(t) T_{\Ub_{0,n}}
$$
for the smooth global solution $\Ub_n \in C(\R; H^\infty_\bullet)$ with  $\Ub_n(0)=\Ub_{0,n}$.
\end{itemize}
Defining now the map $\Us(t)$ for $t \in \R$ as in \eqref{def:Us} for $\Ub_0 \in \EE$, it easily follows from $\Ub_{0,n} \to \Ub_0$ in $\EE$  that $\Us_n(t) \to \Us(t)$ {\em weakly} as operators for any $t \in \R$.

Now, the road to proving Theorem \ref{thm:gwp_E} essentially reduces to showing that $\Us(t)$ is also unitary for each $t \in \R$. Note that this is far from clear a priori, since weak operator limits (or even strong operator limits) of unitary maps may fail to be unitary. To attack this problem, we adapt the {\em stability principle} for explicit formulae developed in \cite{GeLe-26} from $\T$ to $\R$. Indeed, as shown in Section \ref{sec:stability}, we find that $\Us(t)$ is unitary for $t \in \R$ if and only if one of the following equivalent conditions hold:
\begin{itemize}
\item[(i)] {\em \underline{Nondegeneracy:}} $\ker \, \Us(t) = \{ 0 \}$.
\item[(ii)]{\em \underline{Strong stability:}} $\lim_{\eta \to +\infty} \| \eu^{-i \eta(X^* + t T_{\Ub_0})} \Fb\|_{L^2} = 0$  for any $\Fb \in L^2_+$.
\end{itemize}
By passing to the limit $n \to \infty$ in the intertwining relation above and using spectral properties of the Toeplitz operator $T_{\Ub_0}$, we finally establish the nondegeneracy property (i), which yields the desired unitarity of the limiting map $\Us(t)$ for any $t \in \R$. By contrast, in \cite{GeLe-26} with the stability principle on $\T$, we instead established the corresponding strong stability property (ii). On $\R$, it is more convenient to work with (i).

Once the unitarity of $\Us(t)$ is established for all $t \in \R$, this yields energy conservation and, in turn, the continuity of $t \mapsto \Phi_t(\Ub_0)$ in $\EE$. The remaining items in Theorem \ref{thm:gwp_E} are further straightforward consequences. 

Since elements in the full energy space $\EE$ generally do not decompose into the sum of a constant map plus some $L^2$-part, we cannot expect an explicit formula (as in the rational case in Theorem \ref{thm:gwp_rat}) for the solution itself. Hence we revisit the approach above for initial data in the subspace $H^{1/2}_\bullet$ and obtain a corresponding global well-posedness in Theorem \ref{thm:gwp} in this class, which yields an explicit formula for the dynamics itself. This setting will allow us to study the limit $|t| \to \infty$ and prove soliton resolution for data in $H^{1/2}_\bullet$ and the corresponding solutions generated by the flow map.

\medskip
\noindent \emph{Traveling solitary waves.} Let us briefly explain the strategy behind the proof of Theorem \ref{thm:sol} for traveling solitary wave profiles $\Qb_v \in \EE$ in the sense of Definition \ref{def:tsw}. The starting point is that $\Ub_v(t) := \Phi_t(\Qb_v)$ satisfies {\em two} unitary conjugation relations, namely
$$
T_{\Ub_v(t)} = \Us(t) T_{\Qb_v} \Us(t)^* \quad \mbox{and} \quad T_{\Ub_v(t)} = \Tsv(t) T_{\Qb_v} \Tsv(t)^*,
$$
where $\Us(t)$ is the unitary map (i.e.~the Lax propagator) from Theorem \ref{thm:gwp_E} and $\Tsv(t) \Fb = \Fb(\cdot - vt)$ corresponds to the unitary group of spatial translations $x \mapsto x -vt$ on $\R$. As shown in Section \ref{sec:soliton}, the two relations above will imply the operator identity
\be
\boxed{(\id - T_{\Qb_v}^2)(T_{\Qb_v} - v \id) = 0.}
\ee
This fact then implies the triviality of the profile $\Qb_v \equiv \mbox{const.}$ whenever $|v| \geq 1$. For $|v| < 1$ and nontrivial $\Qb_v$, we  conclude that the discrete spectrum reduces to
$$
\sigma_\dd(T_{\Qb_v}) = \{ v \}.
$$ 
The finiteness of this set implies that $\Qb_v \in \mathcal{R}at(\R; \Gr_k(\C^d))$ by the Kronecker-type theorem in Lemma \ref{lem:trace} (iv). Finally, the energy quantization follows by the trace formula for $E(\Qb_v)$.

\medskip
\noindent \emph{Soliton resolution.} Let $\Ub_0 = \Ub_\infty + \Vb_0 \in H^{1/2}_\bullet$ be an initial datum for \eqref{eq:HWM}. Its corresponding global solution $\Ub(t) = \Phi_t(\Ub_0)$ provided by Theorem \ref{thm:gwp} satisfies
$$
\Ub(t) = \Ub_\infty + (\Pi_+ \Vb(t)) + (\Pi_+ \Vb(t))^* \in H^{1/2}_\bullet.
$$
Here the positive frequency part 
$$
\Pi_+ \Vb(t) = \Us(t) \Pi_+ \Vb_0 
$$ 
evolves via the unitary map $\Us(t)$ given by the explicit formula \eqref{def:Us}. Inspired by recent work on soliton resolution for the Benjamin--Ono equation (BO) discussed below, we make use of this fact to study the limit $t \to \pm \infty$. But in contrast to (BO), we recall from above that the initial datum $\Pi_+ \Vb_0$ is entirely supported on the discrete spectrum of the Lax operator $T_{\Ub_0}$, which implies that no radiation term appears in the large time limit. More precisely, we find that
$$
\Pi_+ \Vb(t) = \sum_{v \in \sigma_\dd(T_{\Ub_0})} \Us(t) \Fb_{v,0} \quad \mbox{with} \quad \Fb_{v,0} = P_v (\Pi_+ \Vb_0),
$$ 
where $P_v$ denotes the orthogonal projection onto the finite-dimensional eigenspaces $\Es_v = \ker (T_{\Ub_0}- v \id)$ with $v \in \sigma_\dd(T_{\Ub_0})$. The key step towards proving Theorem \ref{thm:sr} is now to determine the long-time behavior of $\Us(t) \Fb_{v,0}$ for each $v \in \sigma_\dd(T_{\Ub_0})$. In the frame moving with velocity $v$, the explicit formula \eqref{def:Us} reads
$$
(\Us(t) \Fb)(z + vt) = \frac{1}{2 \pi i} I_+ \big [ (X^* + t (T_{\Ub_0} - v \id) - z \id)^{-1} \Fb \big ] \quad \mbox{for $z \in \C_+$},
$$
where the time-dependent perturbation $t (T_{\Ub_0} - v \id)$ vanishes on $\Es_v$. We show that $\Es_v \subset \dom(X^*)$ and that all contributions orthogonal to $\Es_v$ disperse weakly in the moving frame. This leads to
$$
\lim_{|t| \to \infty} \big \| \Us(t) \Fb_{v,0} - \qb_v(\cdot - vt) \big \|_{L^2} = 0 \quad \mbox{with} \quad \qb_v(x) := \frac{i}{2 \pi} I_+ \big [ (x - P_v X^* |_{\Es_v})^{-1} \Fb_{v,0} \big ] ,
$$
which is a finite-dimensional version of the explicit formula; here the operator $P_v X^*|_{\Es_v}$ on the finite-dimensional space $\Es_v$ has its spectrum in $\C_-$. We then show that $\Qb_v := \Ub_\infty + \qb_v + \qb_v^*$ is a traveling solitary wave profile with velocity $v$, and hence rational by Theorem \ref{thm:sol}, with energy $E(\Qb_v) = (1-v^2) \, m_v$. Finally, the convergence in $H^{1/2}$ follows from the asymptotic orthogonality of the moving frames for different velocities, combined with the conservation of $\| \Vb(t) \|_{L^2}$ and of the energy, and the identity $E(\Ub_0) = \sum_v E(\Qb_v)$, which is a consequence of the trace formula in Lemma \ref{lem:trace}. For rational data with simple discrete spectrum, this recovers the result in \cite{GeLe-25}, whereas for general data in $H^{1/2}_\bullet$ infinitely many solitons may occur.

\medskip
Our approach to soliton resolution is closely related to recent work on the Benjamin--Ono equation on $\R$, which is also based on the explicit formula in \cite{Ge-23}; see \cite{KiLaVi-24} for the sharp well-posedness theory of this equation, and \cite{Ch-25a} for an extension of the explicit formula to square-integrable initial data, which is close in spirit to our extension of \eqref{def:Us} beyond rational data. For rational initial data, we refer to \cite{BlGaGeMi-25}. Gassot, G\'erard and Miller \cite{GaGeMi-26} proved the soliton resolution conjecture for the Benjamin--Ono equation with sufficiently regular and decaying initial data, where the solution decomposes into finitely many solitons and a radiative part; their analysis combines the explicit formula with the spectral theory of the Lax operator and a distorted Fourier transform. Moreover, Gassot and G\'erard \cite{GaGe-26} constructed infinite-order multisoliton solutions of the Benjamin--Ono equation with slowly decaying initial data, which resolve into infinitely many solitons with no radiation, and where the resolution in $L^2$ is likewise formulated through finite truncations; compare Remark 4) following Theorem \ref{thm:sr}. For \eqref{eq:HWM}, the picture is more rigid: by (P3), no radiation occurs for any initial datum in $H^{1/2}_\bullet$, and the whole long-time dynamics is carried by the (possibly infinite) discrete spectrum of $T_{\Ub_0}$. Let us observe that a similar soliton--breather resolution  has been recently established for the cubic Szeg\H{o} equation in \cite{GeGr-26}, based on an explicit formula proved in \cite{GePu-24}. Finally, we mention that the explicit formula has been extended to the whole Benjamin--Ono hierarchy in \cite{GeHe-26} and has also been used to prove scattering for the defocusing Calogero--Moser derivative NLS with nonrational initial data \cite{Ch-25b}. 

\subsection*{Organization of the paper}
In Section \ref{sec:prelim}, we collect preliminaries on vector-valued Hardy spaces and Toeplitz operators. Section \ref{sec:stability} establishes the stability principle for explicit formulae on $\R$. In Section \ref{sec:gwp_bullet}, we prove Theorems \ref{thm:gwp_E} and \ref{thm:gwp} on global well-posedness in $\EE$ and $H^{1/2}_\bullet$. Section \ref{sec:soliton} is devoted to traveling solitary waves and the proof of Theorem \ref{thm:sol}, and Section \ref{sec:soliton_res} contains the proof of soliton resolution in Theorem \ref{thm:sr}. Appendix \ref{app:lax} discusses the Lax structure for smooth solutions, and Appendix \ref{sec:spaces} contains facts about the spaces $\EE$ and $H^s_\bullet$, the density of rational maps, and weak solutions.

\subsection*{Acknowledgments}
E.L.~acknowledges financial support from the Swiss National Science Foundation (SNF) via the Grant No.~204121. P.G.~was partially supported by the French Agence Nationale de la Recherche grant \url{https://doi.org/10.67599/ANR-24-CE40-3260}. The authors also thank the MFO at Oberwolfach for its kind hospitality during a stay in March 2026.  

\subsection*{Declaration of AI use}
The main results of this paper were obtained by the authors without any use of AI and the proofs were completed at the Oberwolfach workshop \emph{``Nonlinear Waves and Dispersive Equations''} in March 2026; see also the corresponding announcement of the results in \cite{GeLe-26, Le-26}. For writing the present version of this manuscript, we acknowledge the use of Claude (Anthropic) for the  purpose of editing, proofreading, mathematical checks, and literature search. The authors take full responsibility for all mathematical arguments and their presentation.

\section{Preliminaries}

\label{sec:prelim}

From \cite{GeLe-25} we recall the relevant background concerning vector-valued Hardy spaces and the Toeplitz operator $T_{\Ub_0}$ for \eqref{eq:HWM}. 

\subsection{Vector-valued Hardy spaces and the operators $X^*$ and $I_+$}
Let $E$ be a complex Hilbert space with inner product $\langle \cdot | \cdot \rangle_E$ and norm $| \cdot |_E$. We consider the $L^2$-based Hardy space of functions on $\R$ taking values in $E$ by
$$
L^2_+(\R;E) = \{ \Fb \in L^2(\R;E) : \mathrm{supp} \, \widehat{\Fb} \subset [0,\infty) \}
$$
with the conventions
$$
\langle \Fb | \Gb \rangle = \int_\R \langle \Fb(x) | \Gb(x) \rangle_E \, dx \quad \mbox{and} \quad \widehat{\Fb}(\xi) = \int_\R \Fb(x) \eu^{-i \xi x} \, dx ,
$$
so that $\| \Fb \|_{L^2}^2 = \frac{1}{2\pi} \int_0^\infty |\widehat{\Fb}(\xi)|_E^2 \, d\xi$ by Plancherel's identity. We use $\Pi_+$ to denote the Cauchy--Szeg\H{o} projection onto $L^2_+(\R; E)$, i.e., 
$$
\widehat{(\Pi_+ \Fb)}(\xi) = \widehat{\Fb}(\xi) \mathds{1}_{ \{ \xi \geq 0 \}}.
$$
As usual, we identify $\Fb \in L^2_+(\R;E)$ with its holomorphic extension $\Fb(z) = \frac{1}{2\pi} \int_0^\infty \eu^{i z \xi} \widehat{\Fb}(\xi) \, d\xi$ with $z \in \C_+$. By the Cauchy--Schwarz inequality, we have the pointwise bound
\be \label{eq:point}
| \Fb(\zeta) |_E \leq \frac{\| \Fb \|_{L^2}}{\sqrt{4 \pi \, \Im \, \zeta}} \quad \mbox{for $\Fb \in L^2_+(\R;E)$ and $\zeta \in \C_+$}.
\ee
From \cite{GeLe-25} (see also \cite{La-59}) we recall the adjoint Lax--Beurling semigroup $\{ S(\eta)^* \}_{\eta \geq 0}  = \{ \eu^{-i \eta X^*}\}_{\eta \geq 0}$ with
$$
(S(\eta)^* \Fb)(x) = \Pi_+ (\eu^{-i \eta x} \Fb(x)) ,
$$
which corresponds to the contraction semigroup of left shifts in $L^2_+(\R; E)$. Its generator $X^*$ satisfies 
$$
\widehat{(X^* \Fb)}(\xi) = i \frac{d}{d\xi} \widehat{\Fb}(\xi) \quad \mbox{for $\xi > 0$}
$$
on its domain $\dom(X^*) = \{ \Fb \in L^2_+ : \widehat{\Fb} \in H^1(0, \infty) \}$. Furthermore, we define
$$
I_+ : \dom(X^*) \to E, \quad I_+(\Fb) = \widehat{\Fb}(0^+) .
$$
We recall that $X^*$ is the adjoint of the multiplication operator $(X \Fb)(x) = x \Fb(x)$ with $\dom(X) = \{ \Fb \in \dom(X^*) : I_+(\Fb) = 0 \}$. From \cite{GeLe-25} we recall the identities
\be \label{eq:G_I}
\Im \, \langle X^* \Fb | \Fb \rangle = -\frac{1}{4\pi} | I_+(\Fb) |_E^2 \quad \mbox{for $\Fb \in \dom(X^*)$},
\ee
\be \label{eq:reproduce}
\Fb(z) = \frac{1}{2 \pi i} I_+ \big [ (X^* - z \id)^{-1} \Fb \big ] \quad \mbox{for $\Fb \in L^2_+(\R;E)$ and $z \in \C_+$}.
\ee
Finally, for $w \in \C_-$ and $\eb \in E$, an application of Cauchy's integral formula yields
\be \label{eq:kernel}
\Big \langle \Fb \, \Big | \, \frac{\eb}{x-w} \Big \rangle = 2 \pi i \, \langle \Fb(\ov{w}) | \eb \rangle_E \quad \mbox{for $\Fb \in L^2_+(\R;E)$},
\ee
and the functions $\frac{\eb}{x - w}$ are eigenfunctions of $X^*$ with
\be \label{eq:eigen_X}
X^* \frac{\eb}{x-w} = w \, \frac{\eb}{x-w} \quad \mbox{and} \quad I_+ \Big ( \frac{\eb}{x-w} \Big ) = - 2 \pi i \, \eb \quad \mbox{for $w \in \C_-$}.
\ee
In view of \eqref{eq:kernel} and \eqref{eq:point}, we observe that a bounded sequence in $L^2_+(\R;E)$ converges weakly to $\Fb$ if and only if it converges to $\Fb$ pointwise on $\C_+$.

\subsection{Toeplitz operators}
We take the Hilbert space $E = \Cd$ with integer $d \geq 2$, equipped with the Frobenius inner product
$$
\langle A|B \rangle_E = \langle A|B \rangle_F := \Tr(A B^*) \quad \mbox{for $A,B \in \Cd$}
$$
with the norm $|A|_F = \sqrt{\Tr(AA^*)}$. Likewise, we consider the Hardy space $L^2_+(\R; \Cd)$, where we shall often use the short-hand notation $L^2_+ \equiv L^2_+(\R; \Cd)$.

For $\Wb \in L^\infty(\R; \Cd)$, we define the corresponding Toeplitz operator by
$$
T_{\Wb} : L^2_+(\R; \Cd) \to L^2_+(\R; \Cd), \quad \Fb \mapsto T_{\Wb} \Fb := \Pi_+(\Wb \Fb).
$$
Clearly, we have that $T_{\Wb}$ is bounded with operator norm $\| T_{\Wb} \| \leq \| \Wb \|_{L^\infty}$. Moreover, we see that $T_{\Wb} = T_{\Wb}^*$ is self-adjoint if and only if $\Wb(x) = \Wb(x)^*$ for a.e.~$x \in \R$, i.e., the function $\Wb$ takes values in the Hermitian matrices almost everywhere.

For later use, we record the following facts, where $\EE = \dot{H}^{1/2}(\R; \Gr_k(\C^d))$ denotes the energy space for \eqref{eq:HWM} with fixed integers $d \geq 2$ and $0 \leq k \leq d$.
\begin{lem} \label{lem:toeplitz}
The following properties hold.
\begin{enumerate}
\item[(a)] Let $\Wb_n, \Wb \in L^\infty(\R; \Cd)$ with $\sup_n \| \Wb_n \|_{L^\infty} < \infty$ and $\Wb_n \to \Wb$ almost everywhere. Then $T_{\Wb_n} \to T_{\Wb}$ strongly as operators on $L^2_+$.
\item[(b)] Let $\Wb_n \in \EE$ with $\sup_n \| \Wb_n \|_{\dot{H}^{1/2}} < \infty$. Then there exist a subsequence $(\Wb_{n_j})$ and $\Wb \in \EE$ such that $\Wb_{n_j} \to \Wb$ in $L^2_{\mathrm{loc}}$ and almost everywhere, and
$$
\| \Wb \|_{\dot{H}^{1/2}} \leq \liminf_{j \to \infty} \| \Wb_{n_j} \|_{\dot{H}^{1/2}} .
$$
\item[(c)] Let $\Wb_n, \Wb \in \EE$ with $\Wb_n \to \Wb$ in $L^2_{\mathrm{loc}}$ and $\| \Wb_n \|_{\dot{H}^{1/2}} \to \| \Wb \|_{\dot{H}^{1/2}}$. Then $\| \Wb_n - \Wb \|_{\dot{H}^{1/2}} \to 0$.
\item[(d)] Let $\Wb \in L^\infty(\R; \Cd)$ with $T_{\Wb} = 0$ on $L^2_+$. Then $\Wb = 0$ almost everywhere. In particular, a bounded symbol is uniquely determined by its Toeplitz operator.
\end{enumerate}
\end{lem}

\begin{proof}
(a) This follows from $\| T_{\Wb_n} \Fb - T_{\Wb} \Fb \|_{L^2} \leq \| (\Wb_n - \Wb) \Fb \|_{L^2}$ and dominated convergence.

(b) Since $|\Wb_n(x)|_F^2 = d$ for a.e.~$x$, the sequence $(\Wb_n)$ is bounded in $H^{1/2}(I)$ for every bounded interval $I \subset \R$. The claim follows from the compactness of the embedding $H^{1/2}(I) \subset L^2(I)$, a diagonal argument, the closedness of $\Gr_k(\C^d)$ and Fatou's lemma for the Gagliardo semi-norm.

(c) Let $g_n(x,y) := \frac{\Wb_n(x) - \Wb_n(y)}{|x-y|}$ and define $g$ likewise, so that $\| g_n \|_{L^2(\R^2)}^2 = 2 \pi \| \Wb_n \|_{\dot{H}^{1/2}}^2$. Along a.e.~convergent subsequences, we have $g_n \weakto g$ in $L^2(\R^2)$, and together with $\| g_n \|_{L^2(\R^2)} \to \| g \|_{L^2(\R^2)}$ we obtain $g_n \to g$ in $L^2(\R^2)$.

(d) Let $\Fb \in L^2_+$. For every $\eta \geq 0$, we have $\eu^{i \eta x} \Fb \in L^2_+$ and thus $\Pi_+ ( \eu^{i \eta x} \Wb \Fb ) = T_{\Wb}( \eu^{i \eta x} \Fb ) = 0$. Hence the Fourier transform of $\Wb \Fb \in L^2(\R; \Cd)$ vanishes on $[-\eta, \infty)$ for every $\eta \geq 0$, which shows that $\Wb \Fb = 0$. Taking $\Fb(x) = \frac{\one}{x+i} \in L^2_+$, we conclude that $\Wb = 0$ almost everywhere.
\end{proof}

By using  \cite{GeLe-25, GeLe-26}, we obtain the following spectral properties for the Toeplitz operator with the matrix-valued symbol $\Ub \in \EE \subset L^\infty(\R; \Cd)$.

\begin{lem} \label{lem:trace}
Let $d \geq 2$ and $0 \leq k \leq d$ be integers and assume that $\Ub \in \EE$. Then $T_{\Ub} = T_{\Ub}^*$ is bounded and self-adjoint on $L^2_+(\R; \Cd)$ with the following properties.
\begin{itemize}
\item[(i)] \underline{Key identity}: It holds that
$$
T_{\Ub}^2 = \id - K_{\Ub} \quad \mbox{on $L^2_+$},
$$
where $K_{\Ub} \geq 0$ is a nonnegative trace-class operator with
$$
 \Tr (K_{\Ub}) = d \, E(\Ub) .
$$ 
\item[(ii)] \underline{Spectrum}: The spectrum $\sigma(T_{\Ub})$ is pure point with essential spectrum $\sigma_{\mathrm{e}}(T_{\Ub}) \subseteq \{ \pm 1 \}$ and the discrete spectrum satisfies $\sigma_{\dd}(T_{\Ub}) \subset (-1,1)$.
\item[(iii)] \underline{Orthogonal decomposition:} It holds that $L^2_+ = \ker(K_{\Ub}) \oplus \ov{\ran (K_{\Ub})}$.
\item[(iv)] \underline{Kronecker-type theorem:} The discrete spectrum $\sigma_\dd(T_{\Ub})$ is finite if and only if $\Ub$ belongs to $\mathcal{R}at(\R; \Gr_k(\C^d))$.
\end{itemize}

\end{lem}

\begin{remarks*}
1) The factor $d$ in (i) reflects that $K_{\Ub}$ commutes with the right multiplication by constant matrices, so that $L^2_+(\R; \Cd)$ splits into $d$ copies of $L^2_+(\R; \C^d)$ (given by the columns), each of which reduces $K_{\Ub}$ to the same operator. Other normalizations of the energy are also used in the literature (e.g.~in \cite{GeLe-25}).

2) Recall that, by definition, the discrete spectrum $\sigma_\dd(T_\Ub)$ is the set of isolated eigenvalues of $T_{\Ub}$ with finite multiplicity. From (i) and the proof of (ii) below, we directly deduce that
$$
d \, E(\Ub) = \Tr(K_{\Ub}) = \sum_{v \in \sigma_\dd(T_{\Ub})} (1-v^2) \dim \ker (T_{\Ub} - v \id) .
$$
\end{remarks*}

\begin{proof}
Since $\Ub^* = \Ub$ and $\Ub^2 = \one$ almost everywhere, the operator $T_{\Ub}$ is self-adjoint with $\| T_{\Ub} \| \leq 1$, and $T_{\Ub}^2 = \id - K_{\Ub}$ with $K_{\Ub} = H_{\Ub}^* H_{\Ub} \geq 0$ as in the proof of \cite{GeLe-25}[Lemma 4.1]. By the Cayley transform (see the proof of \cite{GeLe-25}[Lemma 4.3]), the Hankel operator $H_{\Ub}$ is unitarily equivalent to the Hankel operator $H_\Phi$ on $L^2_+(\T; \Cd)$ with symbol
\be \label{def:Hankel_Phi}
\Phi(z) := \Ub \left ( i \frac{1+z}{1-z} \right ) \quad \mbox{for $z \in \pt \D$},
\ee
where the conformal map $z \mapsto i \frac{1+z}{1-z}$ differs from $\mathcal{S}^{-1}$ by a rotation of $\pt \D$.
Using $\Phi^* = \Phi$ and the conformal invariance of the Gagliardo semi-norm (see \cite{GeLe-25}[Theorem A.1]), we find
$$
\Tr (K_{\Ub}) = \| H_\Phi \|_{\mathrm{HS}}^2 = d \sum_{p \geq 1} p \, | \widehat{\Phi}_{-p} |_F^2 = \frac{d}{4 \pi} \| \Ub \|_{\dot{H}^{1/2}}^2 = d \, E(\Ub) ,
$$
where the factor $d$ arises as explained in Remark 1) above. This proves (i).

Since $K_{\Ub}$ is compact, self-adjoint and commutes with $T_{\Ub}$, the space $L^2_+$ is the orthogonal sum of the eigenspaces $\Es_\lambda = \ker (K_{\Ub} - \lambda \id)$, which are invariant under $T_{\Ub}$ with $T_{\Ub}^2 = (1 - \lambda) \id$ on $\Es_\lambda$. Hence $T_{\Ub}$ has pure point spectrum, and its eigenvalues in $(-1,1)$ have finite multiplicity and can only accumulate at $\pm 1$. This proves (ii) and (iii). Finally, $\sigma_\dd(T_\Ub)$ is finite if and only if $K_{\Ub}$ has finite rank. By the Kronecker-type theorem \cite{GeLe-26}[Lemma 5.4], this holds if and only if $\Phi$ is rational, i.e., if and only if $\Ub \in \mathcal{R}at(\R; \Gr_k(\C^d))$. This proves (iv).
\end{proof}

The following fact replaces a commutator formula in \cite{GeLe-25}[Lemma 3.2] but now extended to bounded matrix-valued symbols.

\begin{lem} \label{lem:commute}
Let $\Wb \in L^\infty(\R; \Cd)$ and $\hb \in \dom(X) = \{ \hb \in \dom(X^*) : I_+(\hb) = 0 \}$. Then $T_{\Wb} \hb \in \dom(X^*)$ and $X^* T_{\Wb} \hb = T_{\Wb} X^* \hb$.
\end{lem}

\begin{proof}
Let $\gb := \Wb \hb \in L^2(\R; \Cd)$. Since $x \hb \in L^2$, we have $x \gb \in L^2$ and thus $\widehat{\gb} \in H^1(\R)$ with $\widehat{(x \gb)} = i \frac{d}{d \xi} \widehat{\gb}$. Hence $\widehat{(\Pi_+ \gb)} = \mathds{1}_{\xi \geq 0} \, \widehat{\gb}$ has its derivative on $(0, \infty)$ in $L^2(\R_+)$. This shows that $\Pi_+ \gb \in \dom(X^*)$ with $X^* \Pi_+ \gb = \Pi_+ (x \gb)$. Because of $X^* \hb = X \hb = x \hb$, we conclude that
$$
X^* T_{\Wb} \hb = \Pi_+ ( x \Wb \hb ) = T_{\Wb} ( x \hb ) = T_{\Wb} X^* \hb .
$$
\end{proof}

For symbols with square-integrable fluctuation, we also recall the commutator formula from \cite{GeLe-25}[Lemma 3.2]: if $\Wb = \Wb_\infty + \Vb$ with a constant matrix $\Wb_\infty$ and $\Vb \in (L^2 \cap L^\infty)(\R; \Cd)$, then
\be \label{eq:comm}
T_{\Wb} \Fb \in \dom(X^*), \quad X^* T_{\Wb} \Fb - T_{\Wb} X^* \Fb = \frac{i}{2 \pi} \, (\Pi_+ \Vb) \, I_+(\Fb) \quad \mbox{for $\Fb \in \dom(X^*)$},
\ee
where $(\Pi_+ \Vb) \, I_+(\Fb)$ denotes the product of $(\Pi_+ \Vb)(x) \in \Cd$ with the constant matrix $I_+(\Fb) \in \Cd$.

\section{Stability principle for explicit formulae on $\R$}

\label{sec:stability}

In this section, we transfer the stability principle for explicit formulae obtained in \cite{GeLe-26}[Theorem 8.1] from $\T$ to $\R$. As in the torus case, we work in a general operator-theoretic framework that goes beyond the specifics of \eqref{eq:HWM}. The role of the isometry $\Sigma$ in \cite{GeLe-26} is now played by a strongly continuous semigroup of isometries, the mean $\Mean$ is replaced by the operator $I_+$, and the constant functions $E = \ker \, S^*$ are replaced by the eigenfunctions $\frac{\eb}{x-w}$ of $X^*$ with $w \in \C_-$ and $\eb \in E$. Our presentation is self-contained. In particular, we do not assume the continuous version of the Wold decomposition (also known as Cooper's theorem \cite{Co-47} in this setting; see also \cite{SzNaFo-10}), but we rather obtain it as a by-product; see the remark following the proof of Theorem \ref{thm:abstract} below.

\subsection{Main result of this section}
Suppose that $L=L^*$ is a bounded self-adjoint operator on $L^2_+(\R;E)$, where $E$ is a complex Hilbert space. For $t \in \R$, we define the linear map $\Us(t) = \Us_L(t)$ by setting
\be \label{def:UsL}
\boxed{(\Us(t) \Fb)(z) := \frac{1}{2 \pi i} I_+ \big [ (X^* + t L - z \id)^{-1} \Fb \big ]}
\ee
with $\Fb \in L^2_+(\R;E)$ and $z \in \C_+$. By the discussion in Subsection \ref{subsec:abstract} below, the map $\Us(t) : L^2_+(\R;E) \to L^2_+(\R;E)$ is  a contraction. Note that for \eqref{eq:HWM} on $\R$, we take $E = \Cd$ and $L = T_{\Ub_0}$, so that \eqref{def:UsL} agrees with \eqref{def:Us} in this case.

\begin{thm}[Stability principle on $\R$] \label{thm:stony}
The map $\Us(t) : L^2_+(\R;E) \to L^2_+(\R;E)$ is unitary for all $t \in \R$ if and only if one of the following equivalent conditions holds.
\begin{enumerate}
\item[(i)] $\ker \, \Us(t) = \{ 0 \}$ for all $t \in \R$.
\item[(ii)] $\displaystyle \lim_{\eta \to +\infty} \big \| \eu^{-i \eta (X^* + t L)} \Fb \big \|_{L^2} = 0$ for all $\Fb \in L^2_+(\R;E)$ and $t \in \R$.
\end{enumerate}
In this case, the map $t \mapsto \Us(t) \Fb$ belongs to $C(\R; L^2_+(\R;E))$ for any $\Fb \in L^2_+(\R;E)$.
\end{thm}

\begin{remarks*}
1) Condition (ii) means that the contraction semigroup $\{ \eu^{-i \eta (X^* + tL)} \}_{\eta \geq 0}$ is {\em strongly stable} for each $t \in \R$.

2) For smooth solutions of \eqref{eq:HWM} on $\R$, the map $\Us(t)$ with $L=T_{\Ub_0}$ coincides with the unitary Lax propagator; see Lemma \ref{lem:rational} in Appendix \ref{app:lax}. The triviality of $\ker \, \Us(t)$ for finite-energy data is established in Section \ref{sec:gwp_bullet}, which is the key step in the proof of Theorem \ref{thm:gwp_E}.

3) For unbounded self-adjoint Lax operators $L$, as for the Benjamin--Ono equation \cite{Ge-23} and the Calogero--Moser derivative NLS \cite{GeLe-24, KiLaVi-25} on $\R$, the abstract result in Theorem \ref{thm:abstract} below applies once the assumptions (H1)--(H3) are verified for $G = X^* + tL$; we do not pursue this here.
\end{remarks*}

\subsection{Abstract setting}
\label{subsec:abstract}
Let $H$ and $E$ be complex Hilbert spaces. The inner product and norm on $H$ are denoted by $\langle \cdot | \cdot \rangle$ and $\| \cdot \|$, whereas $\langle \cdot | \cdot \rangle_E$ and $| \cdot |_E$ stand for the inner product and norm on $E$, respectively. We consider a linear operator $G : \dom(G) \subset H \to H$ together with a linear map $J : \dom(G) \to E$ such that the following assumptions hold.
\begin{enumerate}
\item[(H1)] $-iG$ generates a strongly continuous semigroup of contractions $\{ \eu^{-i \eta G} \}_{\eta \geq 0}$ on $H$.
\item[(H2)] For all $f \in \dom(G)$, we have
$$
\Im \, \langle G f | f \rangle = -\frac{1}{4 \pi} | J f |_E^2 ,
$$
and $J(\dom(G))$ is dense in $E$.
\item[(H3)] $G^* \subset G$, i.e., $\dom(G^*) \subset \dom(G)$ and $G^* f = G f$ for $f \in \dom(G^*)$.
\end{enumerate}

In view of \eqref{eq:G_I}, the model case is $H = L^2_+(\R;E)$ with $G = X^*$ and $J = I_+$, where $G^* = X$. Note that (H3) is equivalent to saying that $\{ \eu^{i \eta G^*} \}_{\eta \geq 0}$ is a semigroup of isometries on $H$.

We record the following simple consequences.

\begin{prop} \label{prop:basic}
Assume that {\em (H1)} and {\em (H2)} hold. Then:
\begin{enumerate}
\item[(i)] $\C_+ \subset \rho(G)$ and $\C_- \subset \rho(G^*)$ with
$$
(G - z \id)^{-1} = i \int_0^\infty \eu^{i z \eta} \eu^{-i \eta G} \, d \eta \quad \mbox{for $z \in \C_+$}.
$$
\item[(ii)] $|J f|_E^2 \leq 2 \pi ( \| f \|^2 + \| G f \|^2 )$ for all $f \in \dom(G)$, i.e., the map $J$ is bounded with respect to the graph norm of $G$.
\item[(iii)] For all $f, g \in \dom(G)$, we have
$$
\langle G f | g \rangle - \langle f | G g \rangle = -\frac{i}{2 \pi} \langle J f | J g \rangle_E .
$$
\end{enumerate}
If in addition {\em (H3)} holds, then $\dom(G^*) = \ker \, J$.
\end{prop}

\begin{proof}
Item (i) is the standard Laplace transform representation of the resolvent of the generator $-iG$ of a contraction semigroup. Item (ii) follows from (H2) and $|Jf|_E^2 \leq 4 \pi \| G f \| \| f \|$, and (iii) follows from (H2) by polarization.

Assume now that (H3) holds. If $f \in \ker \, J$, then $\langle G f | g \rangle = \langle f | G g \rangle$ for all $g \in \dom(G)$ by (iii), which shows that $f \in \dom(G^*)$. Conversely, if $f \in \dom(G^*)$, then $f \in \dom(G)$ with $G^* f = G f$ by (H3). Hence $\langle G f | g \rangle = \langle f | G g \rangle$ for all $g \in \dom(G)$, and item (iii) together with $g = f$ yields $J f = 0$.
\end{proof}

For $F \in H$ and $z \in \C_+$, we now define
\be \label{def:UsG}
\boxed{ \ (\Us_G F)(z) := \frac{1}{2 \pi i} J \big [ (G - z \id)^{-1} F \big ] \ }
\ee
which is well-defined thanks to Proposition \ref{prop:basic}. We have the following result, which is the analogue of \cite{GeLe-26}[Lemma 8.1] in the torus case.

\begin{lem} \label{lem:UsG}
Assume that {\em (H1)} and the identity in {\em (H2)} hold. Then the linear map $\Us_G : H \to L^2_+(\R;E)$ is a contraction. For all $F \in H$, the following properties hold.
\begin{enumerate}
\item[(i)] We have $\widehat{(\Us_G F)}(\xi) = J ( \eu^{-i \xi G} F )$ for $\xi \geq 0$ (in the sense of the extension in the proof below) and the identity
$$
\| \Us_G F \|_{L^2}^2 = \| F \|^2 - \lim_{\eta \to +\infty} \| \eu^{-i \eta G} F \|^2 .
$$
\item[(ii)] If $f \in \dom(G)$ satisfies $G f = w f$ with some $w \in \C_-$, then
$$
(\Us_G f)(x) = \frac{i}{2 \pi} \frac{J f}{x - w} .
$$
\item[(iii)] The following intertwining relations hold
\begin{align*}
S(\eta)^* \Us_G & = \Us_G \eu^{-i \eta G} \quad \mbox{for $\eta \geq 0$}, \\
(X^* - z \id)^{-1} \Us_G & = \Us_G (G - z \id)^{-1} \quad \mbox{for $z \in \C_+$}.
\end{align*}
\end{enumerate}
\end{lem}

\begin{remark*}
Since $\{ \eu^{-i \eta G} \}_{\eta \geq 0}$ is a semigroup of contractions, the function $\eta \mapsto \| \eu^{-i \eta G} F \|$ is monotone decreasing. Hence the limit in (i) always exists. The density of $J(\dom(G))$ in $E$ is not used in this lemma; this will be relevant in Section \ref{sec:soliton_res}, where the lemma is applied on finite-dimensional spaces.
\end{remark*}

\begin{proof}
Let $F \in \dom(G)$ and write $F_\xi := \eu^{-i \xi G} F \in \dom(G)$ for $\xi \geq 0$. From (H2) we obtain
$$
\frac{d}{d \xi} \| F_\xi \|^2 = 2 \, \Re \, \langle -i G F_\xi | F_\xi \rangle = 2 \, \Im \, \langle G F_\xi | F_\xi \rangle = -\frac{1}{2 \pi} | J F_\xi |_E^2 .
$$
We define
$$
(\Wss F)(\xi) := J ( \eu^{-i \xi G} F ) \quad \mbox{for $\xi \geq 0$}.
$$
Since $\xi \mapsto \eu^{-i \xi G} F$ is continuous with respect to the graph norm of $G$, the function $\Wss F : [0, \infty) \to E$ is continuous by Proposition \ref{prop:basic} (ii). By integration, we find
\be \label{eq:telescope}
\frac{1}{2 \pi} \int_0^R | (\Wss F)(\xi) |_E^2 \, d \xi = \| F \|^2 - \| \eu^{-i R G} F \|^2 \quad \mbox{for $R > 0$},
\ee
which is the continuous analogue of the telescopic sum in the proof of \cite{GeLe-26}[Lemma 8.1]. Hence $\Wss$ extends by density to a contraction from $H$ into $L^2(\R_+; E; \frac{d \xi}{2 \pi})$, and \eqref{eq:telescope} holds for all $F \in H$. Passing to the limit $R \to +\infty$, we get
\be \label{eq:W_norm}
\frac{1}{2 \pi} \int_0^\infty | (\Wss F)(\xi) |_E^2 \, d \xi = \| F \|^2 - \lim_{R \to +\infty} \| \eu^{-i R G} F \|^2 \quad \mbox{for all $F \in H$}.
\ee

Next, we claim that
\be \label{eq:U_W}
(\Us_G F)(z) = \frac{1}{2 \pi} \int_0^\infty \eu^{i z \xi} (\Wss F)(\xi) \, d \xi \quad \mbox{for all $F \in H$ and $z \in \C_+$}.
\ee
Indeed, for $F \in \dom(G)$, this follows from Proposition \ref{prop:basic} (i) and (ii), since the integral in (i) converges with respect to the graph norm of $G$. The general case follows by density, since both sides of \eqref{eq:U_W} depend continuously on $F \in H$ for fixed $z \in \C_+$.

From \eqref{eq:U_W} we see that $\Us_G F \in L^2_+(\R;E)$ with $\widehat{(\Us_G F)}(\xi) = (\Wss F)(\xi)$ for $\xi \geq 0$. By Plancherel's identity and \eqref{eq:W_norm}, we conclude that (i) holds. In particular, $\Us_G$ is a contraction.

Item (ii) follows from $(G - z \id)^{-1} f = (w - z)^{-1} f$ for $z \in \C_+$ and the definition \eqref{def:UsG}.

Finally, we note that $(\Wss \eu^{-i \eta G} F)(\xi) = (\Wss F)(\xi + \eta)$ for $\xi, \eta \geq 0$, first for $F \in \dom(G)$ and then for all $F \in H$ by density. Since $S(\eta)^*$ acts as the left shift $\widehat{\Fb}(\xi) \mapsto \widehat{\Fb}(\xi + \eta)$ on the Fourier side, this shows that $S(\eta)^* \Us_G = \Us_G \eu^{-i \eta G}$. The intertwining relation for the resolvents follows from Proposition \ref{prop:basic} (i) applied to $G$ and to $X^*$. This proves (iii).
\end{proof}

We are now ready to state the main result in the abstract setting, which is the analogue of \cite{GeLe-26}[Lemma 8.2].

\begin{thm} \label{thm:abstract}
Assume that {\em (H1)--(H3)} hold, and set
$$
\Xss := \ov{\mathrm{lin}}\,\{ \ker(G-w\id):w\in\C_- \}\subset H.
$$
Then $\Us_G:H\to L^2_+(\R;E)$ satisfies
$$
\Us_G\Us_G^*=\id,\qquad
\Us_G^*\Us_G=P_{\Xss},\qquad
\ker\,\Us_G=\Xss^\perp,
$$
where $P_{\Xss}$ denotes the orthogonal projection onto $\Xss$.
Moreover, $\Us_G$ is unitary if and only if one of the following equivalent conditions holds.
\begin{enumerate}
\item[(i)] $\ker \, \Us_G = \{ 0 \}$.
\item[(ii)] $\displaystyle \lim_{\eta \to +\infty} \| \eu^{-i \eta G} F \| = 0$ for all $F \in H$.
\end{enumerate}
In this case, we have the unitary equivalence
$$
\Us_G \, \eu^{-i \eta G} \, \Us_G^* = S(\eta)^* \quad \mbox{for $\eta \geq 0$}.
$$
\end{thm}

\begin{remark*}
The identity $\Us_G \Us_G^* = \id$ means that $\Us_G$ is a coisometry. Thus $\Us_G$ is unitary if and only if $\Xss^\perp = \{ 0 \}$ is trivial.
\end{remark*}

\begin{proof}
\textbf{Step 1.} We claim that $\Us_G$ is an isometry on $\Xss$, i.e.,
\be \label{eq:isom}
\| \Us_G F \|_{L^2} = \| F \| \quad \mbox{for all $F \in \Xss$}.
\ee
Indeed, if $F = \sum_{j=1}^m f_j$ with $G f_j = w_j f_j$ and $w_j \in \C_-$, then $\eu^{-i \eta G} F = \sum_{j=1}^m \eu^{-i \eta w_j} f_j \to 0$ as $\eta \to +\infty$. By Lemma \ref{lem:UsG} (i) and density, we deduce \eqref{eq:isom}.

\medskip
\textbf{Step 2.} We claim that
\be \label{eq:J_onto}
J ( \ker ( G - w \id ) ) = J ( \dom(G) ) \quad \mbox{for every $w \in \C_-$}.
\ee
Let $w \in \C_-$ and $f \in \dom(G)$. Since $w \in \rho(G^*)$ by Proposition \ref{prop:basic} (i), we can define $g := (G^* - w \id)^{-1} (G - w \id) f \in \dom(G^*)$. By (H3), we have $(G - w \id) g = (G - w \id) f$, so that $f - g \in \ker (G - w \id)$, and $J g = 0$ by Proposition \ref{prop:basic}. This proves \eqref{eq:J_onto}.

\medskip
\textbf{Step 3.} We claim that
\be \label{eq:onto}
\Us_G ( \Xss ) = L^2_+(\R;E) .
\ee
Since $\Us_G(\Xss)$ is closed by Step 1, it suffices to show that it is dense. By Lemma \ref{lem:UsG} (ii) and \eqref{eq:J_onto}, we have $\frac{\eb}{x - w} \in \Us_G ( \Xss )$ for all $w \in \C_-$ and $\eb \in J(\dom(G))$. If $\Fb \in L^2_+(\R;E)$ is orthogonal to all these functions, then $\langle \Fb(z) | \eb \rangle_E = 0$ for all $z \in \C_+$ and $\eb \in J(\dom(G))$ by \eqref{eq:kernel}, and hence $\Fb = 0$ by the density of $J(\dom(G))$ in $E$.

\medskip
\textbf{Step 4.} Since $\Us_G$ is a contraction which is isometric on $\Xss$, we have $\Us_G^* \Us_G F = F$ for all $F \in \Xss$. Hence, for $F' \in \Xss^\perp$, we find $\langle \Us_G F' | \Us_G F \rangle = \langle F' | F \rangle = 0$ for all $F \in \Xss$, and thus $\Us_G F' = 0$ by \eqref{eq:onto}. Together with Steps 1 and 3, this shows that $\Us_G$ maps $\Xss$ unitarily onto $L^2_+(\R;E)$ and vanishes on $\Xss^\perp$, which proves $\ker \, \Us_G = \Xss^\perp$ and the coisometry assertions.

In particular, $\Us_G$ is unitary if and only if (i) holds. By Lemma \ref{lem:UsG} (i), the map $\Us_G$ is an isometry if and only if (ii) holds, and an isometric coisometry is unitary. Finally, the unitary equivalence follows from Lemma \ref{lem:UsG} (iii).
\end{proof}

\begin{remark*}
The previous proof yields a continuous version of the {\em Wold decomposition} (also known as Cooper's theorem \cite{Co-47}) for the semigroup of isometries $\{ \eu^{i \eta G^*} \}_{\eta \geq 0}$. More precisely, we obtain the orthogonal decomposition $H = \Xu \oplus \Xs$ with
\begin{itemize}
\item $\Xu = \ker \, \Us_G = \{ F \in H : \mbox{$\| \eu^{-i \eta G} F \| = \| F \|$ for $\eta \geq 0$} \}$,
\item $\Xs = \ov{\mathrm{lin}} \, \{ \ker (G - w \id) : w \in \C_- \} = \{ F \in H : \lim_{\eta \to +\infty} \| \eu^{-i \eta G} F \| = 0 \}$,
\end{itemize}
and $\Us_G : \Xs \to L^2_+(\R;E)$ is unitary with $\Us_G \eu^{-i \eta G} \Us_G^* = S(\eta)^*$. The characterizations of $\Xu$ and $\Xs$ follow from $\| \Us_G F \|^2 = \| F_{\mathrm{s}} \|^2 = \| F \|^2 - \| F_{\mathrm{u}} \|^2$ for $F = F_{\mathrm{u}} + F_{\mathrm{s}}$ and Lemma \ref{lem:UsG} (i).
\end{remark*}

For later use, we also derive the following convergence result, which is the analogue of \cite{GeLe-26}[Lemma 8.3] in the concrete setting of \eqref{def:UsL}. Here, in the notation of \eqref{def:UsG}, we have $\Us_L(t) = \Us_G$ with $G = X^* + tL$.

\begin{lem} \label{lem:conv}
Let $L$ and $L_n$ with $n \in \N$ be bounded self-adjoint operators on $L^2_+(\R;E)$ such that $L_n \to L$ strongly, and let $t_n \to t$ in $\R$. Consider the operators
$$
G_n := X^* + t_n L_n \quad \mbox{and} \quad G := X^* + t L
$$
with $\dom(G_n) = \dom(G) = \dom(X^*)$ for all $n \in \N$. Correspondingly, let the maps $\Us_{G_n} = \Us_{L_n}(t_n)$ and $\Us_G = \Us_L(t)$ given by \eqref{def:UsG}. Then
$$
\Us_{G_n} \to \Us_G \quad \mbox{weakly as $n \to \infty$}.
$$
\end{lem}

\begin{proof}
By the uniform boundedness principle, we have $\sup_{n} \| L_n \| < \infty$. Let $\Fb \in L^2_+ = L^2_+(\R;E)$ and $z \in \C_+$ be given. We define
$$
\hb_n := (G_n - z \id)^{-1} \Fb - (G - z \id)^{-1} \Fb = (G_n - z \id)^{-1} ( t L - t_n L_n ) (G - z \id)^{-1} \Fb .
$$
Since $\| (G_n - z \id)^{-1} \| \leq (\Im \, z)^{-1}$ and $t_n L_n \to t L$ strongly, we see that $\hb_n \to 0$ in $L^2_+$. Since $X^* \hb_n = z \hb_n - t_n L_n (G_n - z \id)^{-1} \Fb + t L (G - z \id)^{-1} \Fb$, we also have $X^* \hb_n \to 0$ in $L^2_+$. Hence $I_+(\hb_n) \to 0$ in $E$ by Proposition \ref{prop:basic} (ii), which shows that
\be \label{eq:pointwise}
(\Us_{G_n} \Fb)(z) \to (\Us_G \Fb)(z) \quad \mbox{in $E$ for every $z \in \C_+$}.
\ee
Since $\| \Us_{G_n} \Fb \|_{L^2} \leq \| \Fb \|_{L^2}$ by Lemma \ref{lem:UsG}, we can assume that $\Us_{G_n} \Fb \weakto \Gb$ in $L^2_+$ after passing to a subsequence. By \eqref{eq:kernel} and \eqref{eq:pointwise}, the weak limit satisfies $\Gb(z) = (\Us_G \Fb)(z)$ for all $z \in \C_+$. Since the limit is independent of the chosen subsequence, we conclude that $\Us_{G_n} \Fb \weakto \Us_G \Fb$ in $L^2_+$.
\end{proof}

\subsection{Proof of Theorem \ref{thm:stony}}
Let $L = L^*$ be a bounded operator on $H = L^2_+(\R;E)$ and let $t \in \R$ be given. We consider
$$
G := X^* + t L \quad \mbox{with} \quad \dom(G) = \dom(X^*) \quad \mbox{and} \quad J := I_+ .
$$
Since $t L$ is bounded and self-adjoint, the operator $-i G$ generates a strongly continuous semigroup on $H$, and we have $G^* = X + t L$ with $\dom(G^*) = \dom(X) \subset \dom(X^*)$, where $X \Fb = X^* \Fb$ for $\Fb \in \dom(X)$. Moreover, \eqref{eq:G_I} yields
$$
\Im \, \langle G \Fb | \Fb \rangle = \Im \, \langle X^* \Fb | \Fb \rangle = -\frac{1}{4 \pi} | I_+(\Fb) |_E^2 \quad \mbox{for $\Fb \in \dom(X^*)$},
$$
so that the semigroup is contractive, and $I_+ : \dom(X^*) \to E$ is surjective by \eqref{eq:eigen_X}. Thus the assumptions (H1)--(H3) hold, and Theorem \ref{thm:abstract} shows that $\Us(t) = \Us_G$ is unitary if and only if one of the equivalent conditions (i) and (ii) in Theorem \ref{thm:stony} holds.

Suppose now that $\Us(t)$ is unitary for all $t \in \R$. Let $\Fb \in L^2_+(\R;E)$ be given and assume that $t_n \to t$. By Lemma \ref{lem:conv} applied to $L_n = L$, we have $\Us(t_n) \Fb \weakto \Us(t) \Fb$ in $L^2_+(\R;E)$. Since $\| \Us(t_n) \Fb \|_{L^2} = \| \Fb \|_{L^2} = \| \Us(t) \Fb \|_{L^2}$, we deduce that $\Us(t_n) \Fb \to \Us(t) \Fb$ in $L^2_+(\R;E)$. Hence the map $t \mapsto \Us(t) \Fb$ belongs to $C(\R; L^2_+(\R;E))$.

The proof of Theorem \ref{thm:stony} is now complete. \hfill $\Box$

\section{Global well-posedness in $\EE$ and $H^{1/2}_\bullet$}

\label{sec:gwp_bullet}

In this section, we prove Theorems \ref{thm:gwp_E} and \ref{thm:gwp}. Throughout, $\Us(t)$ denotes the map defined in \eqref{def:Us}, which is \eqref{def:UsL} with the bounded self-adjoint operator $L = T_{\Ub_0}$ acting on $L^2_+ = L^2_+(\R; \Cd)$. In particular, $\Us(t)$ is a contraction on $L^2_+$ by Lemma \ref{lem:UsG}.

\subsection{Triviality of the kernel}
We first show that an intertwining relation for $\Us(t)$ implies the triviality of $\ker \, \Us(t)$.

\begin{prop} \label{prop:kernel}
Let $\Ub_0 \in \dot{H}^{1/2}(\R; \Gr_k(\C^d))$ and $t \in \R$. Suppose that there exists a bounded operator $T$ on $L^2_+$ such that
$$
T \, \Us(t) = \Us(t) \, T_{\Ub_0} .
$$
Then $\ker \, \Us(t) = \{ 0 \}$ and hence $\Us(t)$ is unitary by Theorem \ref{thm:abstract}.
\end{prop}

\begin{proof}
The closed subspace $\Zss := \ker \, \Us(t)$ is invariant under $T_{\Ub_0}$, since $\Us(t) T_{\Ub_0} \Fb = T \Us(t) \Fb = 0$ for $\Fb \in \Zss$. Because $T_{\Ub_0}$ is self-adjoint with pure point spectrum by Lemma \ref{lem:trace}, the reducing subspace $\Zss$ is spanned by eigenvectors of $T_{\Ub_0}$. Suppose that $\Zss \neq \{ 0 \}$. Then there exist $\mu \in \R$ and $\Fb \in \Zss$ with $\Fb \neq 0$ such that $T_{\Ub_0} \Fb = \mu \Fb$. Let $z \in \C_+$ and define
$$
\hb := (X^* + t T_{\Ub_0} - z \id)^{-1} \Fb \in \dom(X^*) .
$$
Since $\Us(t) \Fb = 0$, we have $I_+(\hb) = 0$ and thus $\hb \in \dom(X)$. By Lemma \ref{lem:commute}, we get $T_{\Ub_0} \hb \in \dom(X^*)$ and
$$
(X^* + t T_{\Ub_0} - z \id) T_{\Ub_0} \hb = T_{\Ub_0} (X^* + t T_{\Ub_0} - z \id) \hb = T_{\Ub_0} \Fb = \mu \Fb .
$$
Since $z$ belongs to the resolvent set of $X^* + t T_{\Ub_0}$, this shows that $T_{\Ub_0} \hb = \mu \hb$. Therefore,
$$
( X^* - (z - t \mu) \id ) \hb = \Fb \quad \mbox{with} \quad z - t \mu \in \C_+ .
$$
By \eqref{eq:reproduce}, we conclude
$$
\Fb(z - t \mu) = \frac{1}{2 \pi i} I_+ \big [ (X^* - (z - t \mu) \id)^{-1} \Fb \big ] = \frac{1}{2 \pi i} I_+(\hb) = 0 .
$$
Since $z \in \C_+$ is arbitrary and $t \mu \in \R$, we find that $\Fb \equiv 0$ on $\C_+$. This is a contradiction. Hence $\ker \, \Us(t) = \{ 0 \}$, and $\Us(t)$ is unitary by Theorem \ref{thm:abstract} applied to $G = X^* + t T_{\Ub_0}$; see the proof of Theorem \ref{thm:stony}.
\end{proof}

\subsection{Proof of Theorem \ref{thm:gwp_E}: GWP in $\EE$}

\label{subsec:gwp_E}

For a general initial datum $\Ub_0 \in \EE$, there need not be a constant matrix $\Ub_\infty$ with $\Ub_0 - \Ub_\infty \in L^2$ (see the remark following Lemma \ref{lem:spaces}), and hence we cannot expect an explicit formula for the solution itself. Instead, we characterize $\Phi_t(\Ub_0)$ through its Toeplitz operator: by Proposition \ref{prop:lax} below, $\Phi_t(\Ub_0)$ is the unique bounded symbol whose Toeplitz operator equals $\Us(t) T_{\Ub_0} \Us(t)^*$. Whenever the dependence on the initial datum matters, we write $\Us_{\Ub_0}(t)$ instead of $\Us(t)$.

We shall use the facts on convergence in $(\EE, \dd_\EE)$ collected in Lemma \ref{lem:conv_E}, the fact that a bounded symbol is uniquely determined by its Toeplitz operator (see Lemma \ref{lem:toeplitz} (d)), and the notion of weak solutions introduced in Definition \ref{def:weak}; see Appendix \ref{sec:spaces} for these preliminaries.

\medskip
\noindent \textbf{Lax evolution for finite-energy data.} We are now ready to show that $\Us(t)$ is unitary for every $\Ub_0 \in \EE$.

\begin{prop} \label{prop:lax}
Let $\Ub_0 \in \EE$ and $t \in \R$. Then $\Us(t)$ is unitary on $L^2_+$, and there exists a unique $\Ub(t) \in L^\infty(\R; \Cd)$ such that
\be \label{eq:lax}
T_{\Ub(t)} = \Us(t) \, T_{\Ub_0} \, \Us(t)^* .
\ee
Moreover, we have $\Ub(t) \in \EE$ with $E(\Ub(t)) = E(\Ub_0)$, and $\Ub(0) = \Ub_0$.
\end{prop}

\begin{proof}
By Lemma \ref{lem:dense_E}, there exist $\Ub_{0,n} \in \Rat(\R; \Gr_k(\C^d))$ with $\dd_\EE(\Ub_{0,n}, \Ub_0) \to 0$. Let $\Ub_n \in C(\R; H^\infty_\bullet(\R; \Gr_k(\C^d)))$ be the corresponding solutions of \eqref{eq:HWM} given by Theorem \ref{thm:gwp_rat}, and write $\Us_n(t) := \Us_{\Ub_{0,n}}(t)$. By Lemma \ref{lem:rational} in Appendix \ref{app:lax}, the maps $\Us_n(t)$ are unitary with
\be \label{eq:lax_n}
T_{\Ub_n(t)} \, \Us_n(t) = \Us_n(t) \, T_{\Ub_{0,n}} \quad \mbox{and} \quad \| \Ub_n(t) \|_{\dot{H}^{1/2}} = \| \Ub_{0,n} \|_{\dot{H}^{1/2}} .
\ee
By Lemma \ref{lem:conv_E} (b), we have $T_{\Ub_{0,n}} \to T_{\Ub_0}$ strongly. Hence Lemma \ref{lem:conv} yields that $\Us_n(t) \to \Us(t)$ weakly, and thus also $\Us_n(t)^* \to \Us(t)^*$ weakly.

Since $\sup_n \| \Ub_n(t) \|_{\dot{H}^{1/2}} = \sup_n \| \Ub_{0,n} \|_{\dot{H}^{1/2}} < \infty$ by \eqref{eq:lax_n} and Lemma \ref{lem:conv_E} (a), we infer from Lemma \ref{lem:toeplitz} (b) that there exist a subsequence $(n_j)$ and some $\Wb \in \EE$ such that $\Ub_{n_j}(t) \to \Wb$ in $L^2_{\mathrm{loc}}$ and almost everywhere. By Lemma \ref{lem:toeplitz} (a), we have $T_{\Ub_{n_j}(t)} \to T_{\Wb}$ strongly. Let $\Fb, \Gb \in L^2_+$. From \eqref{eq:lax_n} and the self-adjointness of Toeplitz operators with Hermitian symbols, we get
$$
\big \langle \Us_{n_j}(t) \Fb \, \big | \, T_{\Ub_{n_j}(t)} \Gb \big \rangle = \big \langle T_{\Ub_{0,n_j}} \Fb \, \big | \, \Us_{n_j}(t)^* \Gb \big \rangle .
$$
On both sides, one factor converges strongly and the other one converges weakly. Passing to the limit $j \to \infty$, we obtain $\langle \Us(t) \Fb | T_{\Wb} \Gb \rangle = \langle T_{\Ub_0} \Fb | \Us(t)^* \Gb \rangle$. Since $\Fb$ and $\Gb$ are arbitrary, this shows that
$$
T_{\Wb} \, \Us(t) = \Us(t) \, T_{\Ub_0} .
$$
By Proposition \ref{prop:kernel}, the map $\Us(t)$ is unitary, and therefore $T_{\Wb} = \Us(t) T_{\Ub_0} \Us(t)^*$. If $\Wb' \in L^\infty(\R; \Cd)$ also satisfies \eqref{eq:lax}, then $T_{\Wb - \Wb'} = 0$, and hence $\Wb' = \Wb$ by Lemma \ref{lem:toeplitz} (d). We set $\Ub(t) := \Wb \in \EE$.

By \eqref{eq:lax} and the unitarity of $\Us(t)$, we have $K_{\Ub(t)} = \id - T_{\Ub(t)}^2 = \Us(t) K_{\Ub_0} \Us(t)^*$. Since $\Ub(t), \Ub_0 \in \EE$, Lemma \ref{lem:trace} yields
$$
d \, E(\Ub(t)) = \Tr (K_{\Ub(t)}) = \Tr (K_{\Ub_0}) = d \, E(\Ub_0) .
$$
Finally, we have $\Us(0) = \id$ by \eqref{eq:reproduce}, so that $\Ub(0) = \Ub_0$ by uniqueness.
\end{proof}

\begin{lem} \label{lem:strong}
Let $\Ub_{0,n}, \Ub_0 \in \EE$ with $\dd_\EE(\Ub_{0,n}, \Ub_0) \to 0$, and let $t_n \to t$ in $\R$. Then
$$
\Us_{\Ub_{0,n}}(t_n) \to \Us_{\Ub_0}(t) \quad \mbox{and} \quad \Us_{\Ub_{0,n}}(t_n)^* \to \Us_{\Ub_0}(t)^* \quad \mbox{strongly on $L^2_+$}.
$$
\end{lem}

\begin{proof}
By Lemma \ref{lem:conv_E} (b) and Lemma \ref{lem:conv}, we have weak convergence. Since all these maps are unitary by Proposition \ref{prop:lax}, weak convergence and convergence of norms yield strong convergence.
\end{proof}

\medskip
\noindent \textbf{Proof of Theorem \ref{thm:gwp_E}.} For $\Ub_0 \in \EE$ and $t \in \R$, we define
$$
\Phi_t(\Ub_0) := \Ub(t) \in \EE
$$
with $\Ub(t)$ given by Proposition \ref{prop:lax}. Then properties (ii) and (iii) hold by Proposition \ref{prop:lax}, and $\Phi_0(\Ub_0) = \Ub_0$. We divide the remaining proof into the following steps.

\medskip
\textbf{Step 1 (Rational data).} Let $\Ub_0 \in \Rat(\R; \Gr_k(\C^d))$ and let $\Ub^{\mathrm{cl}} \in C(\R; H^\infty_\bullet(\R; \Gr_k(\C^d)))$ be the corresponding solution of \eqref{eq:HWM} given by Theorem \ref{thm:gwp_rat}. By Lemma \ref{lem:rational} in Appendix \ref{app:lax}, the map $\Us(t)$ is unitary with $T_{\Ub^{\mathrm{cl}}(t)} \Us(t) = \Us(t) T_{\Ub_0}$, i.e., $T_{\Ub^{\mathrm{cl}}(t)} = \Us(t) T_{\Ub_0} \Us(t)^*$. Since $\Ub^{\mathrm{cl}}(t) \in L^\infty(\R; \Cd)$, the uniqueness statement in Proposition \ref{prop:lax} shows that $\Phi_t(\Ub_0) = \Ub^{\mathrm{cl}}(t)$ for all $t \in \R$. This proves (vi). We recall from Theorem \ref{thm:gwp_rat} (i) that $\Ub^{\mathrm{cl}}(t) \in \Rat(\R; \Gr_k(\C^d))$ for all $t \in \R$.

\medskip
\textbf{Step 2 (Joint continuity).} Let $\Ub_{0,n}, \Ub_0 \in \EE$ with $\dd_\EE(\Ub_{0,n}, \Ub_0) \to 0$, and let $t_n \to t$ in $\R$. We claim that
\be \label{eq:joint}
\dd_\EE \big ( \Phi_{t_n}(\Ub_{0,n}), \Phi_t(\Ub_0) \big ) \to 0 .
\ee
We write $\Us_n := \Us_{\Ub_{0,n}}$ and $\Us := \Us_{\Ub_0}$, as well as $\Wb_n := \Phi_{t_n}(\Ub_{0,n})$.

First, by Lemma \ref{lem:conv_E} (b) and Lemma \ref{lem:strong}, we have $T_{\Ub_{0,n}} \to T_{\Ub_0}$, $\Us_n(t_n) \to \Us(t)$ and $\Us_n(t_n)^* \to \Us(t)^*$ strongly. Since products of uniformly bounded and strongly convergent sequences of operators converge strongly, we deduce from \eqref{eq:lax} that
\be \label{eq:T_strong}
T_{\Wb_n} = \Us_n(t_n) \, T_{\Ub_{0,n}} \, \Us_n(t_n)^* \to \Us(t) \, T_{\Ub_0} \, \Us(t)^* = T_{\Phi_t(\Ub_0)} \quad \mbox{strongly}.
\ee

Second, we have $\| \Wb_n \|_{\dot{H}^{1/2}} = \| \Ub_{0,n} \|_{\dot{H}^{1/2}}$ by (ii), which is bounded by Lemma \ref{lem:conv_E} (a). By Lemma \ref{lem:toeplitz} (b), every subsequence of $(\Wb_n)$ has a further subsequence converging in $L^2_{\mathrm{loc}}$ and almost everywhere to some $\Wb \in \EE$. Along this subsequence, $T_{\Wb_n} \to T_{\Wb}$ strongly by Lemma \ref{lem:toeplitz} (a), so that $T_{\Wb} = T_{\Phi_t(\Ub_0)}$ by \eqref{eq:T_strong}, and hence $\Wb = \Phi_t(\Ub_0)$ by Lemma \ref{lem:toeplitz} (d). Since the limit does not depend on the subsequence, we conclude that $\Wb_n \to \Phi_t(\Ub_0)$ in $L^2_{\mathrm{loc}}$.

Third, by Lemma \ref{lem:conv_E} (a), we have $\| \Ub_{0,n} \|_{\dot{H}^{1/2}} \to \| \Ub_0 \|_{\dot{H}^{1/2}}$, and therefore
$$
\| \Wb_n \|_{\dot{H}^{1/2}} = \| \Ub_{0,n} \|_{\dot{H}^{1/2}} \to \| \Ub_0 \|_{\dot{H}^{1/2}} = \| \Phi_t(\Ub_0) \|_{\dot{H}^{1/2}}
$$
by (ii). Together with the $L^2_{\mathrm{loc}}$-convergence shown above, Lemma \ref{lem:toeplitz} (c) yields $\| \Wb_n - \Phi_t(\Ub_0) \|_{\dot{H}^{1/2}} \to 0$. By Lemma \ref{lem:conv_E} (a), this proves \eqref{eq:joint}.

Since $\R \times \EE$ is a metric space, \eqref{eq:joint} shows that $\Phi : \R \times \EE \to \EE$ is continuous. In particular, we have $\Ub = \Phi_\cdot(\Ub_0) \in C(\R; \EE)$ for every $\Ub_0 \in \EE$.

\medskip
\textbf{Step 3 (Proof of (iv)).} The uniform continuous dependence on $[-T,T]$ follows from \eqref{eq:joint} by a standard compactness argument.

\medskip
\textbf{Step 4 (Uniqueness of $\Phi$ and group property).} Any continuous map $\tilde{\Phi} : \R \times \EE \to \EE$ with property (vi) coincides with $\Phi$ on $\R \times \Rat(\R; \Gr_k(\C^d))$ by Step 1, and hence on $\R \times \EE$ by Lemma \ref{lem:dense_E}. For rational data, the group property follows from Step 1 and the uniqueness in Theorem \ref{thm:gwp_rat}, since $\Ub^{\mathrm{cl}}(s)$ is again rational. By density and continuity, this proves (v).

\medskip
\textbf{Step 5 (Weak solution).} Let $\Ub_0 \in \EE$ and choose $\Ub_{0,n} \in \Rat(\R; \Gr_k(\C^d))$ with $\dd_\EE(\Ub_{0,n}, \Ub_0) \to 0$. We write $\Ub_n(t) := \Phi_t(\Ub_{0,n})$ and $\Ub(t) := \Phi_t(\Ub_0)$. Let $\phi \in H^{1/2}(\R; \Cd)$ have compact support. By Step 1, $\Ub_n$ is the smooth solution from Theorem \ref{thm:gwp_rat}, and hence a weak solution by the discussion following Definition \ref{def:weak}. Thus
\be \label{eq:weak_n}
\langle \Ub_n(t) | \phi \rangle_{L^2} = \langle \Ub_{0,n} | \phi \rangle_{L^2} - \frac{i}{2} \int_0^t \Ns(\Ub_n(s); \phi) \, ds \quad \mbox{for all $t \in \R$}.
\ee
By \eqref{eq:joint}, Lemma \ref{lem:conv_E} (a), Lemma \ref{lem:N} (a), (b) and the conservation of energy, we can pass to the limit in \eqref{eq:weak_n} by dominated convergence. Since $s \mapsto \Ns(\Ub(s); \phi)$ is continuous by Step 2 and Lemma \ref{lem:N} (b), this proves (i).

\medskip
The proof of Theorem \ref{thm:gwp_E} is now complete. \hfill $\Box$

\subsection{Proof of Theorem \ref{thm:gwp}: GWP in $H^{1/2}_\bullet$}

\label{subsec:gwp_bullet}

We show that the flow map $\Phi$ from Theorem \ref{thm:gwp_E} leaves $H^{1/2}_\bullet = H^{1/2}_\bullet(\R; \Gr_k(\C^d))$ invariant and that its restriction has all the properties claimed in Theorem \ref{thm:gwp}. Recall from Lemma \ref{lem:spaces} (ii) that $H^{1/2}_\bullet \subset \EE$ and that $\dd_\bullet(\Ub_{0,n}, \Ub_0) \to 0$ implies $\dd_\EE(\Ub_{0,n}, \Ub_0) \to 0$.

Let $\Ub = \Ub_\infty + \Vb \in H^{1/2}_\bullet$. Since $\Ub(x)$ and $\Ub_\infty$ are Hermitian, we have $\Vb^* = \Vb$ almost everywhere. Because of $\widehat{\Fb^*}(\xi) = \widehat{\Fb}(-\xi)^*$ for $\Fb \in L^2(\R; \Cd)$, we have $\Pi_+(\Fb^*) = (\Pi_- \Fb)^*$, where $\Pi_- = \id - \Pi_+$. Applied to $\Fb = \Vb$, this yields
\be \label{eq:V_herm}
\Vb = \Pi_+ \Vb + (\Pi_+ \Vb)^* \quad \mbox{and} \quad \| \Vb \|_{L^2}^2 = 2 \, \| \Pi_+ \Vb \|_{L^2}^2 .
\ee
Moreover, if $\gb \in L^2_+$, then $\gb^* \in L^2_- = (L^2_+)^\perp$, so that $\Pi_+ (\gb + \gb^*) = \gb$.

Let $\Ub_{0,n} = \Ub_{\infty,n} + \Vb_{0,n}$ and $\Ub_0 = \Ub_\infty + \Vb_0$ belong to $H^{1/2}_\bullet$ with $\dd_\bullet(\Ub_{0,n}, \Ub_0) \to 0$, and let $t_n \to t$ in $\R$. Then $\dd_\EE(\Ub_{0,n}, \Ub_0) \to 0$ by Lemma \ref{lem:spaces} (ii), and Lemma \ref{lem:strong} together with $\Pi_+ \Vb_{0,n} \to \Pi_+ \Vb_0$ in $L^2$ yields
\be \label{eq:g_conv}
\Us_{\Ub_{0,n}}(t_n) \Pi_+ \Vb_{0,n} \to \Us_{\Ub_0}(t) \Pi_+ \Vb_0 \quad \mbox{in $L^2$}.
\ee
We divide the proof of Theorem \ref{thm:gwp} into the following steps.

\medskip
\textbf{Step 1 (Invariance and explicit formula).} Let $\Ub_0 = \Ub_\infty + \Vb_0 \in H^{1/2}_\bullet$ and $t \in \R$. We set
$$
\gb(t) := \Us(t) \Pi_+ \Vb_0 \in L^2_+ \quad \mbox{and} \quad \Vb(t) := \gb(t) + \gb(t)^* \in L^2(\R; \Cd) .
$$
We claim that
\be \label{eq:bullet_id}
\Phi_t(\Ub_0) = \Ub_\infty + \Vb(t) .
\ee
By Lemma \ref{lem:dense_Hbullet}, there exist $\Ub_{0,n} = \Ub_{\infty,n} + \Vb_{0,n} \in \Rat(\R; \Gr_k(\C^d))$ with $\dd_\bullet(\Ub_{0,n}, \Ub_0) \to 0$. By Theorem \ref{thm:gwp_E} (vi) and Theorem \ref{thm:gwp_rat} (ii) (see also Lemma \ref{lem:explicit_smooth}), we have
$$
\Phi_t(\Ub_{0,n}) = \Ub_{\infty,n} + \Vb_n(t) \quad \mbox{with} \quad \Pi_+ \Vb_n(t) = \Us_{\Ub_{0,n}}(t) \Pi_+ \Vb_{0,n} 
$$
and $\Vb_n(t) = \Pi_+ \Vb_n(t) + (\Pi_+ \Vb_n(t))^*$. By \eqref{eq:g_conv} with $t_n = t$, we get $\Vb_n(t) \to \Vb(t)$ in $L^2$, and hence $\Phi_t(\Ub_{0,n}) \to \Ub_\infty + \Vb(t)$ in $L^2_{\mathrm{loc}}$. On the other hand, \eqref{eq:joint} and Lemma \ref{lem:conv_E} (a) yield $\Phi_t(\Ub_{0,n}) \to \Phi_t(\Ub_0)$ in $L^2_{\mathrm{loc}}$, which proves \eqref{eq:bullet_id}.

Since $\Phi_t(\Ub_0) \in \EE$ and $\Vb(t) = \Phi_t(\Ub_0) - \Ub_\infty \in L^2$, we have $\Vb(t) \in H^{1/2}$ and thus $\Phi_t(\Ub_0) \in H^{1/2}_\bullet$ with the same constant matrix $\Ub_\infty$ for all $t \in \R$. By the remark following \eqref{eq:V_herm}, we have $\Pi_+ \Vb(t) = \gb(t)$, i.e.,
$$
\Pi_+ \Vb(t) = \Us(t) \Pi_+ \Vb_0 \quad \mbox{and} \quad \Vb(t) = \Pi_+ \Vb(t) + (\Pi_+ \Vb(t))^* ,
$$
which is the explicit formula claimed in Theorem \ref{thm:gwp}. Finally, \eqref{eq:V_herm} and the unitarity of $\Us(t)$ give $\| \Vb(t) \|_{L^2} = \| \Vb_0 \|_{L^2}$.

\medskip
\textbf{Step 2 (Continuity with respect to $\dd_\bullet$).} Let $\Ub_{0,n}$, $\Ub_0$ and $t_n$ be as above. We claim that
\be \label{eq:Phi_cont}
\dd_\bullet \big ( \Phi_{t_n}(\Ub_{0,n}), \Phi_t(\Ub_0) \big ) \to 0 .
\ee
By Step 1, we have $\Phi_{t_n}(\Ub_{0,n}) = \Ub_{\infty,n} + \Vb_n(t_n)$ and $\Phi_t(\Ub_0) = \Ub_\infty + \Vb(t)$ with $\Pi_+ \Vb_n(t_n) = \Us_{\Ub_{0,n}}(t_n) \Pi_+ \Vb_{0,n}$ and $\Pi_+ \Vb(t) = \Us_{\Ub_0}(t) \Pi_+ \Vb_0$. Hence $\Vb_n(t_n) \to \Vb(t)$ in $L^2$ by \eqref{eq:g_conv} and \eqref{eq:V_herm}. Moreover, \eqref{eq:joint} yields $\| \Vb_n(t_n) - \Vb(t) \|_{\dot{H}^{1/2}} \to 0$. Together with $\Ub_{\infty,n} \to \Ub_\infty$, this proves \eqref{eq:Phi_cont}. In particular, the restriction $\Phi : \R \times H^{1/2}_\bullet \to H^{1/2}_\bullet$ is continuous, and the uniform continuous dependence on $[-T,T]$ with respect to $\dd_\bullet$ follows as in Step 3 of the proof of Theorem \ref{thm:gwp_E}.

\medskip
\textbf{Step 3 (Remaining properties and uniqueness).} The energy conservation, the Lax evolution and the property for rational data are inherited from Theorem \ref{thm:gwp_E} (ii), (iii) and (vi), respectively, since $\Phi$ on $H^{1/2}_\bullet$ is the restriction of the flow map on $\EE$. Since $\Phi_s$ maps $H^{1/2}_\bullet$ into itself by Step 1, the group property is a consequence of Theorem \ref{thm:gwp_E} (v).

Let $\tilde{\Phi} : \R \times H^{1/2}_\bullet \to H^{1/2}_\bullet$ be any continuous map (with respect to $\dd_\bullet$) which coincides with the flow of Theorem \ref{thm:gwp_rat} on $\R \times \Rat(\R; \Gr_k(\C^d))$. Then $\tilde{\Phi} = \Phi$ on $\R \times \Rat(\R; \Gr_k(\C^d))$ by Theorem \ref{thm:gwp_E} (vi), and hence on $\R \times H^{1/2}_\bullet$ by the density of $\Rat(\R; \Gr_k(\C^d))$ in $(H^{1/2}_\bullet, \dd_\bullet)$; see Lemma \ref{lem:dense_Hbullet}. This proves the uniqueness of $\Phi$ on $\R \times H^{1/2}_\bullet$.

\medskip
\textbf{Step 4 (Weak solution).} Let $\Ub_0 = \Ub_\infty + \Vb_0 \in H^{1/2}_\bullet$ and $\Ub(t) = \Phi_t(\Ub_0) = \Ub_\infty + \Vb(t)$. By Step 2 and Lemma \ref{lem:spaces} (ii), we have $\Ub \in C(\R; H^{1/2}_\bullet) \subset C(\R; \EE)$, and $\Ub$ is a weak solution of \eqref{eq:HWM} in the sense of Definition \ref{def:weak} by Theorem \ref{thm:gwp_E} (i).

\medskip
The proof of Theorem \ref{thm:gwp} is now complete. \hfill $\Box$

\section{Structure of traveling solitary waves}

\label{sec:soliton}

This section is devoted to the proof of Theorem \ref{thm:sol}. Throughout the following discussion, we assume that $d \geq 2 $ and $0 \leq k \leq d$ are fixed integers, $v \in \R$ is given and we suppose that 
$$
\mbox{$\Qb_v \in \EE$ is a traveling solitary wave profile for \eqref{eq:HWM} with velocity $v$}.  
$$
By Definition \ref{def:tsw}, the traveling solitary wave
\be \label{eq:sol_prop}
\Ub_v(t) := \Phi_t(\Qb_v) = \Qb_v(\cdot - vt)
\ee
is the solution of \eqref{eq:HWM} with initial datum $\Qb_v$ given by Theorem \ref{thm:gwp_E}. Hence Theorem \ref{thm:gwp_E} (iii) yields that the map $\Us(t)$ defined in \eqref{def:Us} with $\Ub_0 = \Qb_v$ is unitary on $L^2_+(\R; \Cd)$ and that
\be \label{eq:T_unit1}
T_{\Ub_v(t)} = \Us(t) T_{\Qb_v} \Us(t)^* \quad \mbox{for all $t \in \R$}.
\ee
We emphasize that \eqref{eq:T_unit1} relies on the fact that $\Ub_v(t)$ is given by the flow map $\Phi$; see Remark 1) following Definition \ref{def:tsw}.

On the other hand, from \eqref{eq:sol_prop} we also deduce the unitary conjugation
\be \label{eq:T_unit2}
T_{\Ub_v(t)} = \Tsv(t) T_{\Qb_v} \Tsv(t)^* \quad \mbox{for all $t \in \R$},
\ee
where $\Tsv(t)$ is the unitary map on $L^2_+(\R; \Cd)$ corresponding to the spatial translation $x \mapsto x-vt$ in $\R$. That is, we have $(\Tsv(t) \Fb)(x) := \Fb(x-vt)$ or equivalently 
$$ 
\widehat{(\Tsv(t) \Fb)}(\eta) = \eu^{-iv \eta t} \widehat{\Fb}(\eta) \quad \mbox{for $\Fb \in L^2_+(\R; \Cd)$}
$$
in Fourier space. Indeed, since $\Tsv(t)$ commutes with $\Pi_+$, we obtain \eqref{eq:T_unit2} from \eqref{eq:sol_prop} as claimed.

Our strategy towards the proof of Theorem \ref{thm:sol} is now to use that \eqref{eq:T_unit1} and \eqref{eq:T_unit2} both hold true. To this end, we define the family of unitary maps on $L^2_+(\R; \Cd)$ given by the composition
\be
\Ws_v(t) := \Tsv(t)^* \Us(t) \quad \mbox{for all $t \in \R$}.
\ee
We record the following identity.

\begin{prop} \label{prop:inter_sol}
For $t \in \R$ and $z \in \C_+$, it holds that
$$
\Ws_v(t)^* \left (X^* - z \id \right )^{-1} \Ws_v(t) = \left (X^* + t (T_{\Qb_v} - v \id) - z \id \right )^{-1}.
$$
\end{prop}

\begin{proof}
Let $z \in \C_+$ and $t \in \R$ be given. First, we claim that
\be \label{eq:res_trans}
\Tsv(t) (X^* -z \id)^{-1} \Tsv(t)^* = \left ( X^* - (z+vt) \id \right )^{-1}.
\ee
Indeed, this follows from Proposition \ref{prop:basic} (i) and the identity $\Tsv(t) S(\eta)^* \Tsv(t)^* = \eu^{ivt\eta} S(\eta)^*$, which is evident in Fourier space. 

Next, from the intertwining identity in Lemma \ref{lem:UsG} (iii) for the unitary map $\Us(t) = \Us_G$ with $G = X^* + t T_{\Qb_v}$ we obtain that
\be
\Us(t)^* (X^* - \zeta \id)^{-1} \Us(t) = (X^* + t T_{\Qb_v} - \zeta \id)^{-1} \quad \mbox{for $\zeta \in \C_+$}.
\ee
Using this identity for $\zeta = z + vt \in \C_+$ together with \eqref{eq:res_trans}, we deduce 
\begin{align*}
\Ws_v(t)^* (X^*- z \id)^{-1} \Ws_v(t) & = \Us(t)^* \Tsv(t) ( X^*- z \id)^{-1} \Tsv(t)^* \Us(t) \\ 
& = \Us(t)^* (X^*- (z+ vt) \id)^{-1} \Us(t) \\
& = (X^*+ t (T_{\Qb_v} - v\id) - z \id)^{-1},
\end{align*}
which is the claimed identity.
\end{proof}

As a next step, we derive the following key fact.

\begin{lem} \label{lem:magic}
For any solitary wave profile $\Qb_v \in \EE$ with velocity $v \in \R$, the corresponding Toeplitz operator $T_{\Qb_v}$ satisfies the identity
$$
\boxed{ (\id - T_{\Qb_v}^2) (T_{\Qb_v} - v \id) = 0.}
$$
\end{lem}

\begin{remarks*}
1) For stationary profiles $\Qb_0$ in the sense of Definition \ref{def:tsw}, which are weakly half-harmonic maps from $\R$ to $\Gr_k(\C^d)$ (see \cite{DaRi-11a, DaRi-11b, MiSi-15}), the operator identity above becomes $T_{\Qb_0}^3 = T_{\Qb_0}$. By standard functional calculus, this implies that $\sigma(T_{\Qb_0}) \subseteq \{\pm 1, 0 \}$ in this case.

2) The proof below works with resolvents and trace-class properties, since for $\Qb_v \in \EE$ we do not know that the eigenspaces of $T_{\Qb_v}$ are contained in $\dom(X^*)$; compare Lemma \ref{lem:sr_eigen} for data in $H^{1/2}_\bullet$.
\end{remarks*}

\begin{proof}
We divide the proof into the following steps.

\medskip
\textbf{Step 1.} We consider the set of commuting and bounded self-adjoint operators given by
$$
T := T_{\Qb_v}, \quad B := T_{\Qb_v} -v \id, \quad K:= \id - T_{\Qb_v}^2.
$$
By using \eqref{eq:T_unit1} and \eqref{eq:T_unit2} in succession, we find
$$
\Ws_v(t) T \Ws_v(t)^* = \Tsv(t)^* \Us(t) T_{\Qb_v} \Us(t)^* \Tsv(t) = \Tsv(t)^* T_{\Ub_v(t)} \Tsv(t) = T.
$$
Since $B= T-v \id$ and $K = \id-T^2$, we likewise deduce the identities $B = \Ws_v(t) B \Ws_v(t)^*$ and $K=\Ws_v(t) K \Ws_v(t)^*$.

\medskip
\textbf{Step 2.} Recall from Section \ref{sec:prelim} that $K$ is trace-class. We now consider the trace-class operator
$$
C := K B,
$$
where we note that
\be \label{eq:C_W}
C = \Ws_v(t) C \Ws_v(t)^*
\ee
by the discussion in Step 1 above. Note that $CB$ is also trace-class and we claim 
\be \label{eq:trace_zero}
\Tr(CB) = 0.
\ee
To show this, we use the identity in Proposition \ref{prop:inter_sol} together with the following argument using resolvents. For $y > 0$, let us define the operators
$$
R_y := (X^* - i y \id)^{-1} \quad \mbox{and} \quad G_y := -iy R_y 
$$
on $L^2_+(\R; \Cd)$. By Proposition \ref{prop:basic} (i), we have $\| G_y \| \leq 1$ and $G_y \to \id$ strongly as $y \to +\infty$.

Now, for any $t \in \R$, we invoke  Proposition \ref{prop:inter_sol} to deduce that
\begin{align*}
\Tr \left (C (X^* + t B - i y \id)^{-1} \right )  & = \Tr \left ( C \Ws_v(t)^* R_y \Ws_v(t) \right ) \\ 
& = \Tr \left ( \Ws_v(t)C \Ws_v(t)^* R_y \right ) = \Tr(C R_y),
\end{align*}
where we also used the cyclicity of the trace and \eqref{eq:C_W}. On the other hand, since $B$ is a bounded operator the standard resolvent identity shows that left-hand side above is differentiable at $t=0$ in the operator-norm topology with
$$
\frac{d}{dt} (X^* + tB -i y \id)^{-1} \Big |_{t=0} = -R_y B R_y.
$$
Since the trace pairing with $C$ and a bounded operator is norm-continuous, we can differentiate at $t=0$ and multiply with $(-iy)^2$ to conclude that
$$
\Tr(C G_y B G_y) = 0 \quad \mbox{for all $y >0$}.
$$
Since $G_y B G_y \to B$ strongly as $y \to +\infty$ and $C$ is trace-class, we deduce \eqref{eq:trace_zero} by letting $y \to +\infty$.

\medskip
\textbf{Step 3.}  Since the bounded self-adjoint operator $B= T- v \id$ commutes with the nonnegative operator $K \geq 0$, the previous step implies that
$$
0 = \Tr(CB) = \Tr(K B^2) = \Tr(K^{1/2} B^2 K^{1/2}) = \left \| K^{1/2} B \right \|_{\mathrm{HS}}^2.
$$
Thus $K^{1/2} B =0$ holds and therefore $K B = 0$. Recalling that $K=\id-T_{\Qb_v}^2$ and $B= T_{\Qb_v} - v \id$, we complete the proof of Lemma \ref{lem:magic}. 
\end{proof}

\subsection*{Proof of Theorem \ref{thm:sol}}
Let $d \geq 2$ and $0 \leq k \leq d$ be fixed integers. Assume that $\Qb_v \in \EE$ is a traveling solitary wave profile for \eqref{eq:HWM} with given velocity $v \in\R$.

\medskip
\textbf{Proof of (i) and (ii).}  Let us write  $T = T_{\Qb_v}$ and $K = \id-T_{\Qb_v}^2$.  By Lemma \ref{lem:magic} and since $K$ and $T$ commute, we conclude that $TK = vK$ and therefore $T^2 K = v^2 K$. Hence, we deduce
\be \label{eq:K_v}
K^2 = (\id-T^2) K = K - v^2 K = (1-v^2) K.
\ee

Suppose now that $|v| \geq 1$ holds. Then, for any $\Fb \in L^2_+(\R; \Cd)$, we find
$$
\| K \Fb \|_{L^2}^2 = \langle K^2 \Fb | \Fb \rangle = (1-v^2) \langle K \Fb | \Fb \rangle \leq 0,
$$
using that $K \geq 0$ is a nonnegative operator. Therefore $K=0$ and $E(\Qb_v) = \frac{1}{d} \Tr (K)=0$. Hence $\Qb_v \equiv \Qb_\infty$ with some constant matrix $\Qb_\infty \in \Gr_k(\C^d)$, which in particular implies that $\Qb_v \in \mathcal{R}at(\R; \Gr_k(\C^d))$.

It remains to discuss the case when $\Qb_v \in \EE$ is nonconstant and $|v| < 1$. We claim that
\be \label{eq:T_disc_Qbv}
\sigma_\dd(T_{\Qb_v}) = \{ v \}.
\ee
To show this, we recall from Section \ref{sec:prelim} that the discrete spectrum of $T=T_{\Qb_v}$ belongs to $(-1,1)$. Suppose now that $\mu \in (-1,1)$ with $\mu \neq v$ is an eigenvalue of $T$ and let $\Fb \in L^2_+(\R; \Cd)$ be a corresponding eigenfunction. Since $K = \id - T^2$, we conclude that $(T-v \id)K \Fb = (\mu-v) (1-\mu^2) \Fb \neq 0$ in contradiction to Lemma \ref{lem:magic}. Therefore, we must have the inclusion $\sigma_\dd(T) \subseteq \{ v \}$. On the other hand, we see that $v$ must belong to the spectrum of $T$, for otherwise the identity in Lemma \ref{lem:magic} yields that $K = (T-v \id)^{-1} 0 =0$, which implies that $E(\Qb_v) = \frac{1}{d} \Tr(K)=0$ and hence $\Qb_v$ is constant. But this is a contradiction. This proves \eqref{eq:T_disc_Qbv}.

Now, by \eqref{eq:T_disc_Qbv} and \eqref{eq:K_v}, we deduce that the compact self-adjoint operator $K$ is given by
\be \label{eq:K_Pv}
K = (1-v^2) P_v,
\ee
where $P_v$ denote the orthogonal projection onto the finite-dimensional eigenspace $\ker (T- v \id)$. Hence $K = K_{\Qb_v}$ has finite rank and, by the Kronecker-type theorem, we deduce that $\Qb_v \in \mathcal{R}at(\R; \Gr_k(\C^d))$ holds.

\medskip
\textbf{Proof of (iii).} Let $\Qb_v \in \EE$ be nonconstant with $|v| < 1$. From \eqref{eq:K_Pv} it follows with $K = K_{\Qb_v}$ that
$$
E(\Qb_v) = \frac{1}{d} \Tr(K_{\Qb_v}) = (1-v^2) \cdot  m,
$$
where we set
$$
m :=\frac{1}{d} \Tr(P_v) = \frac{1}{d} \dim \ker (T_{\Qb_v} - v \id).
$$
Here $m \in \N$ by Remark 1) following Theorem \ref{thm:sol} and \eqref{eq:T_disc_Qbv}.

\medskip
\textbf{Proof of (iv).} If $\Qb \in \EE$ is a nonconstant solitary wave profile with $v \in (-1,1)$, the proof of item (i) above shows that $\sigma_\dd(T_{\Qb}) = \{ v \}$; see \eqref{eq:T_disc_Qbv}.

Suppose now that $\Qb \in \EE$ is nonconstant such that $\sigma_\dd(T_{\Qb}) = \{ v \}$ with some $v \in (-1,1)$. By Lemma \ref{lem:trace} and its proof, we have $K_{\Qb} = (1-v^2) P_v$, where $P_v$ denotes the orthogonal projection onto the finite-dimensional eigenspace $\Es_v := \ker(T_{\Qb} - v \id)$, and $L^2_+ = \ker K_{\Qb} \oplus \Es_v$. Hence $K_{\Qb}$ has finite rank, and $\Qb \in \Rat(\R; \Gr_k(\C^d))$ by Lemma \ref{lem:trace} (iv). In particular, we can write $\Qb = \Qb_\infty + \Vb_0 \in H^{1/2}_\bullet(\R; \Gr_k(\C^d))$ with a constant matrix $\Qb_\infty \in \Gr_k(\C^d)$, and we set $\gb_0 := \Pi_+ \Vb_0$.

We now use Lemmas \ref{lem:sr_spec} and \ref{lem:sr_eigen} from Section \ref{sec:soliton_res}, whose proofs only require that the initial datum belongs to $H^{1/2}_\bullet(\R; \Gr_k(\C^d))$. First, by Lemma \ref{lem:sr_spec} (c) applied to $\Ub_0 = \Qb$, we have $\gb_0 \perp \ker K_{\Qb}$ and hence $\gb_0 = P_v \gb_0 \in \Es_v$. Second, by Lemma \ref{lem:sr_eigen} (a), we have $\Es_v \subset \dom(X^*)$ and
$$
(T_{\Qb} - v \id) X^* \phi = -\frac{i}{2\pi} \, \gb_0 \, I_+(\phi) \quad \mbox{for $\phi \in \Es_v$}.
$$
Since $T_{\Qb}$ commutes with the right multiplication by constant matrices and $\gb_0 \in \Es_v$, the right-hand side belongs to $\Es_v$, whereas the left-hand side belongs to $\ran(T_{\Qb} - v \id) \subset \Es_v^\perp$. Hence both sides vanish, which shows that $X^* (\Es_v) \subset \Es_v$. Thus the restriction of $X^*$ to $\Es_v$ is the operator $C_v$ from \eqref{def:CI} with $\Ub_0 = \Qb$, which has its spectrum in $\C_-$ by Lemma \ref{lem:sr_eigen} (c).

Now let $t \in \R$ and $z \in \C_+$. Since $z - tv \in \C_+$, there exists a unique $\hb \in \Es_v$ with $(X^* - (z - tv) \id) \hb = \gb_0$. Because of $T_{\Qb} \hb = v \hb$, we have $(X^* + t T_{\Qb} - z \id) \hb = \gb_0$ as well, and therefore
$$
(X^* + t T_{\Qb} - z \id)^{-1} \gb_0 = \hb = (X^* - (z - tv) \id)^{-1} \gb_0 .
$$
By the explicit formula in Theorem \ref{thm:gwp} and the reproducing formula \eqref{eq:reproduce}, the solution $\Phi_t(\Qb) = \Qb_\infty + \Vb(t)$ satisfies
$$
\Pi_+ \Vb(t)(z) = \frac{1}{2 \pi i} I_+ \big [ (X^* - (z - tv) \id)^{-1} \gb_0 \big ] = \gb_0(z - tv) \quad \mbox{for $z \in \C_+$}.
$$
Thus $\Pi_+ \Vb(t) = \gb_0(\cdot - vt)$, and since $\Vb(t) = \Pi_+ \Vb(t) + (\Pi_+ \Vb(t))^*$ and $\Vb_0 = \gb_0 + \gb_0^*$, we conclude that $\Phi_t(\Qb) = \Qb(\cdot - vt)$ for all $t \in \R$. Hence $\Qb$ is a traveling solitary wave profile with velocity $v$.

This completes the proof of Theorem \ref{thm:sol}. \hfill $\Box$

\section{Soliton resolution in $H^{1/2}_\bullet$}

\label{sec:soliton_res}

In this section, we prove Theorem \ref{thm:sr}. The strategy is to determine the long-time behavior of $\Us(t)$ on each eigenspace of $T_{\Ub_0}$ with eigenvalue $v \in (-1,1)$. No assumption on the multiplicities of the eigenvalues is made. We first introduce the necessary notation and state Theorem \ref{thm:sr_N} below, which is a more quantitative version of Theorem \ref{thm:sr} and which also provides an explicit formula for the profiles.

\subsection{Setting and main result of this section}
Throughout this section, we fix $\Ub_0 = \Ub_\infty + \Vb_0 \in H^{1/2}_\bullet(\R; \Gr_k(\C^d))$ and we write
$$
T := T_{\Ub_0}, \quad K := K_{\Ub_0} = \id - T^2, \quad \gb_0 := \Pi_+ \Vb_0 \in L^2_+ = L^2_+(\R; \Cd) .
$$
By Lemma \ref{lem:trace}, the self-adjoint operator $T$ has pure point spectrum, and its eigenvalues in $(-1,1)$ are isolated and of finite multiplicity. We define the set of {\em velocities}
$$
\Sigma := \sigma_\dd(T) = \sp(T) \cap (-1,1) ,
$$
and for $v \in \Sigma$ we write
$$
\Es_v := \ker (T - v \id), \quad m_v := \frac{1}{d} \dim \Es_v, \quad B_v := v \one - \Ub_\infty ,
$$
and we let $P_v$ denote the orthogonal projection onto $\Es_v$. Since $T$ commutes with the right multiplication by constant matrices in $\Cd$, the number $m_v \in \N$ is the multiplicity of $v$ as an eigenvalue of $T$ acting on $L^2_+(\R; \C^d)$. Note that $B_v$ is Hermitian and invertible, because $\Ub_\infty \in \Gr_k(\C^d)$ has its eigenvalues in $\{ \pm 1 \}$. By Lemma \ref{lem:trace} (iv), the set $\Sigma$ is finite if and only if $\Ub_0$ is rational. For $g \in L^2_+$ with $g + g^* \in \dot{H}^{1/2}$, we use the notation
\be \label{def:Qs}
\Qs(g) := \langle g | D g \rangle = \frac{1}{2 \pi} \int_0^\infty \xi \, | \widehat{g}(\xi) |_F^2 \, d \xi , \quad \mbox{so that} \quad \| g + g^* \|_{\dot{H}^{1/2}}^2 = 2 \, \Qs(g) .
\ee

Let $\Ub(t) = \Phi_t(\Ub_0) = \Ub_\infty + \Vb(t)$ be the solution given by Theorem \ref{thm:gwp}, so that
\be \label{eq:sr_explicit}
\Pi_+ \Vb(t) = \Us(t) \gb_0 \quad \mbox{and} \quad \Vb(t) = \Pi_+ \Vb(t) + (\Pi_+ \Vb(t))^*
\ee
with the unitary maps $\Us(t)$ from \eqref{def:Us}. Moreover, the commutator formula \eqref{eq:comm} reads in the present notation
\be \label{eq:sr_comm}
T \Fb \in \dom(X^*) \quad \mbox{and} \quad X^* T \Fb - T X^* \Fb = \frac{i}{2 \pi} \, \gb_0 \, I_+(\Fb) \quad \mbox{for $\Fb \in \dom(X^*)$}.
\ee

We shall see in Lemma \ref{lem:sr_eigen} below that $\Es_v \subset \dom(X^*)$ for every $v \in \Sigma$. Hence we can define the linear maps
\be \label{def:CI}
C_v := P_v X^* |_{\Es_v} : \Es_v \to \Es_v \quad \mbox{and} \quad I_v := I_+ |_{\Es_v} : \Es_v \to \Cd
\ee
on the finite-dimensional space $\Es_v$, and we let $I_v^* : \Cd \to \Es_v$ denote the adjoint of $I_v$ with respect to $\langle \cdot | \cdot \rangle_F$ on $\Cd$. We will show that $\sigma(C_v) \subset \C_-$, so that the following {\em profiles} are well-defined:
\be \label{def:q}
\boxed{ \ \qb_v(x) := \frac{i}{2 \pi} \, I_v \big [ (x - C_v)^{-1} I_v^* B_v \big ] \quad \mbox{and} \quad \Qb_v := \Ub_\infty + \qb_v + \qb_v^* \ }
\ee
where $I_v^* B_v \in \Es_v$ is the image of the matrix $B_v \in \Cd$. For $s \in \R$, we denote $(\tau_s f)(x) = f(x-s)$.

\begin{thm}[Soliton resolution, quantitative version] \label{thm:sr_N}
Let $\Ub_0 = \Ub_\infty + \Vb_0 \in H^{1/2}_\bullet(\R; \Gr_k(\C^d))$ and let $\Ub(t) = \Phi_t(\Ub_0) = \Ub_\infty + \Vb(t)$ be the solution given by Theorem \ref{thm:gwp}. Then the following properties hold.
\begin{enumerate}
\item[(i)] \underline{Profiles}: For every $v \in \Sigma$, the spectrum of $C_v$ is contained in $\C_-$. The function $\qb_v$ is rational with $\qb_v \in L^2_+$, its poles belong to $\sigma(C_v) \subset \C_-$, and
$$
\| \qb_v \|_{L^2} = \| P_v \gb_0 \|_{L^2}, \qquad \| \qb_v + \qb_v^* \|_{\dot{H}^{1/2}}^2 = 4 \pi \, m_v (1 - v^2) .
$$
Moreover, we have $\Qb_v \in \Rat(\R; \Gr_k(\C^d))$ and $E(\Qb_v) = m_v (1 - v^2)$.
\item[(ii)] \underline{Resolution}: For every finite subset $F \subset \Sigma$, we have
\begin{align*}
\lim_{|t| \to \infty} \Big \| \Vb(t) - \sum_{v \in F} (\qb_v + \qb_v^*)(\cdot - v t) \Big \|_{L^2}^2 & = 2 \sum_{v \in \Sigma \setminus F} \| P_v \gb_0 \|_{L^2}^2 , \\
\lim_{|t| \to \infty} \Big \| \Vb(t) - \sum_{v \in F} (\qb_v + \qb_v^*)(\cdot - v t) \Big \|_{\dot{H}^{1/2}}^2 & = 4 \pi \sum_{v \in \Sigma \setminus F} m_v (1 - v^2) .
\end{align*}
Both right-hand sides are remainders of convergent series with
$$
2 \sum_{v \in \Sigma} \| P_v \gb_0 \|_{L^2}^2 = \| \Vb_0 \|_{L^2}^2 \quad \mbox{and} \quad 4 \pi \sum_{v \in \Sigma} m_v (1 - v^2) = \| \Ub_0 \|_{\dot{H}^{1/2}}^2 .
$$
\item[(iii)] \underline{Local convergence}: For every $v \in \Sigma$, we have
$$
\Ub(t, \cdot + v t) \to \Qb_v \quad \mbox{in $L^2_{\mathrm{loc}}(\R; \Cd)$ as $|t| \to \infty$}.
$$
\item[(iv)] \underline{Traveling solitary waves}: For every $v \in \Sigma$, the profile $\Qb_v$ is a traveling solitary wave profile with velocity $v$ in the sense of Definition \ref{def:tsw}, i.e.,
$$
\Phi_s(\Qb_v) = \Qb_v(\cdot - v s) \quad \mbox{for all $s \in \R$},
$$
and $\sigma_\dd(T_{\Qb_v}) = \{ v \}$ with multiplicity $m_v$ on $L^2_+(\R; \C^d)$.
\end{enumerate}
\end{thm}

\subsection{Proof of Theorem \ref{thm:sr}}
We deduce Theorem \ref{thm:sr} from Theorem \ref{thm:sr_N}, whose proof occupies the remainder of this section. Let $(v_i)_{i=1}^M$ be an enumeration of $\Sigma = \sigma_\dd(T_{\Ub_0})$, and let the profiles $\Qb_{v_i}$ be given by \eqref{def:q}. By Theorem \ref{thm:sr_N} (i) and (iv), each $\Qb_{v_i} \in \Rat(\R; \Gr_k(\C^d))$ is a traveling solitary wave profile with velocity $v_i \in (-1,1)$ and energy $E(\Qb_{v_i}) = (1 - v_i^2) \, m_{v_i}$. Since $\qb_{v_i}$ is rational and square-integrable, we have $\qb_{v_i}(x) \to 0$ as $|x| \to \infty$, so that $\lim_{|x| \to \infty} \Qb_{v_i}(x) = \Ub_\infty$.

Let $N \in \N$ and set $F_N := \{ v_i : 1 \leq i \leq \min\{N,M\} \}$, so that $|F_N| = \min\{N,M\}$. Since $\Qb_v = \Ub_\infty + \qb_v + \qb_v^*$, we have
$$
\Ub(t) - \sum_{v \in F_N} \Qb_v(\cdot - vt) + (|F_N| - 1) \Ub_\infty = \Vb(t) - \sum_{v \in F_N} (\qb_v + \qb_v^*)(\cdot - vt) .
$$
Using $\| \Fb \|_{H^{1/2}} \leq \| \Fb \|_{L^2} + \| \Fb \|_{\dot{H}^{1/2}}$ and Theorem \ref{thm:sr_N} (ii), we obtain
\begin{align*}
& \limsup_{|t| \to \infty} \Big \| \Ub(t) - \sum_{v \in F_N} \Qb_v(\cdot - vt) + (|F_N| - 1) \Ub_\infty \Big \|_{H^{1/2}} \\
& \qquad \leq \Big ( 2 \sum_{v \in \Sigma \setminus F_N} \| P_v \gb_0 \|_{L^2}^2 \Big )^{1/2} + \Big ( 4 \pi \sum_{v \in \Sigma \setminus F_N} m_v (1 - v^2) \Big )^{1/2} .
\end{align*}
The right-hand side tends to zero as $N \to \infty$, since both sums are remainders of convergent series; if $M < \infty$, it vanishes for $N \geq M$. This proves Theorem \ref{thm:sr}. \hfill $\Box$

\subsection{Spectral preliminaries}

\begin{lem} \label{lem:sr_spec}
The following properties hold.
\begin{enumerate}
\item[(a)] Every $v \in \Sigma$ is an isolated point of $\sigma(T)$ and $\dim \Es_v < \infty$. Consequently, $\ran (T - v \id) = \Es_v^\perp$ and there exists a bounded operator $R_v$ on $L^2_+$ with $R_v (T - v \id) = \id - P_v$.
\item[(b)] $L^2_+ = \ker \, K \oplus \bigoplus_{v \in \Sigma} \Es_v$ and $4 \pi \sum_{v \in \Sigma} m_v (1 - v^2) = \| \Ub_0 \|_{\dot{H}^{1/2}}^2$.
\item[(c)] $\gb_0 \perp \ker \, K$. Hence $\gb_0 = \sum_{v \in \Sigma} P_v \gb_0$ with convergence in $L^2_+$.
\item[(d)] For $v \in \Sigma$ and $\phi \in \Es_v$, we have $\Vb_0 \phi \in L^1(\R; \Cd)$, the function $\widehat{\phi}$ is bounded and continuous on $(0,\infty)$, and
$$
\widehat{\phi}(0^+) = B_v^{-1} \int_\R \Vb_0 \phi \, dx .
$$
\end{enumerate}
\end{lem}

\begin{proof}
(a) and (b) follow from Lemma \ref{lem:trace}, its proof and Remark 2) following it; for (a), note that $T - v \id$ is injective with closed range on $\Es_v^\perp$ since $v$ is isolated in $\sigma(T)$, so that $R_v$ can be taken to be the inverse of $(T - v\id)|_{\Es_v^\perp}$ composed with $\id - P_v$.

(c) Let $\Fb \in \ker \, K = \ker \, H_{\Ub_0}$. Then $\Pi_-(\Vb_0 \Fb) = \Pi_-(\Ub_0 \Fb) = 0$ and hence $\Vb_0 \Fb \in L^1 \cap L^2_+$. Thus the Fourier transform of $\Vb_0 \Fb$ is continuous and vanishes on $(-\infty, 0)$, whence $\int_\R \Vb_0 \Fb \, dx = 0$. Using $\Fb \in L^2_+$, $\Vb_0^* = \Vb_0$ and the cyclicity of the trace, we conclude
$$
\langle \gb_0 | \Fb \rangle = \int_\R \Tr ( \Vb_0 \Fb^* ) \, dx = \ov{ \Tr \int_\R \Vb_0 \Fb \, dx } = 0 .
$$

(d) We have $\Vb_0 \phi \in L^1$ by the Cauchy--Schwarz inequality. The equation $T \phi = v \phi$ reads $B_v \phi = \Pi_+(\Vb_0 \phi)$, that is, $\widehat{\phi}(\xi) = B_v^{-1} \widehat{(\Vb_0 \phi)}(\xi)$ for $\xi > 0$, and the Fourier transform of $\Vb_0 \phi \in L^1$ is bounded and continuous.
\end{proof}

\subsection{Eigenfunctions and the operator $X^*$}
The following lemma is the key structural fact.

\begin{lem} \label{lem:sr_eigen}
Let $v \in \Sigma$. Then the following properties hold.
\begin{enumerate}
\item[(a)] $\Es_v \subset \dom(X^*)$. For every $\phi \in \Es_v$, we have $I_+(\phi) = B_v^{-1} \int_\R \Vb_0 \phi \, dx$ and
\be \label{eq:sr_TX}
(T - v \id) X^* \phi = - \frac{i}{2 \pi} \, \gb_0 \, I_+(\phi) .
\ee
\item[(b)] For all $\phi, \phi' \in \Es_v$ and $A \in \Cd$, we have
$$
\langle \gb_0 A | \phi \rangle = \langle A | B_v I_+(\phi) \rangle_F \quad \mbox{and} \quad \langle I_+(\phi) | B_v I_+(\phi') \rangle_F = 0 .
$$
In particular, $P_v \gb_0 = I_v^* B_v$.
\item[(c)] For all $\phi \in \Es_v$, we have
\be \label{eq:sr_GI}
\Im \, \langle C_v \phi | \phi \rangle = \Im \, \langle X^* \phi | \phi \rangle = - \frac{1}{4 \pi} | I_+(\phi) |_F^2 .
\ee
If $\phi \in \Es_v$ satisfies $I_+(\phi) = 0$, then $X^* \phi = x \phi \in \Es_v$. Moreover, $\sigma(C_v) \subset \C_-$.
\end{enumerate}
\end{lem}

\begin{proof}
(a) Let $\phi \in \Es_v$ and set $a := \widehat{\phi}(0^+) \in \Cd$, which exists by Lemma \ref{lem:sr_spec} (d). Recall that $S(\eta)^* = \eu^{-i \eta X^*}$ acts as $S(\eta)^* \Fb = \Pi_+ ( \eu^{-i \eta x} \Fb )$. Thus we have to show that the difference quotients
$$
u_\eta := \frac{1}{\eta} \big ( S(\eta)^* \phi - \phi \big ) \in L^2_+ \quad \mbox{with $\eta > 0$}
$$
converge in $L^2_+$ as $\eta \to 0^+$. We divide the proof into three steps.

\smallskip
\emph{Step 1.} We claim that
\be \label{eq:sr_TS}
(T - v \id) \, S(\eta)^* \phi = - \Pi_+ ( \Vb_0 \, \omega_\eta ) \quad \mbox{with} \quad \omega_\eta := \Pi_- ( \eu^{-i \eta x} \phi ) .
\ee
Indeed, let $\psi := \Pi_-(\Ub_0 \phi) \in L^2_-$, so that $\Ub_0 \phi = v \phi + \psi$. Since $\eu^{-i \eta x} \psi \in L^2_-$ and $\Pi_+ ( \Ub_\infty \omega_\eta ) = 0$, we find
\begin{align*}
T S(\eta)^* \phi & = \Pi_+ \big ( \Ub_0 ( \eu^{-i \eta x} \phi - \omega_\eta ) \big ) = \Pi_+ \big ( \eu^{-i \eta x} ( v \phi + \psi ) \big ) - \Pi_+ ( \Ub_0 \, \omega_\eta ) \\
& = v \, S(\eta)^* \phi - \Pi_+ ( \Vb_0 \, \omega_\eta ) .
\end{align*}

\smallskip
\emph{Step 2.} We claim that
\be \label{eq:sr_Tu}
(T - v \id) u_\eta \to - \frac{1}{2 \pi} \, \gb_0 \, a \quad \mbox{in $L^2_+$ as $\eta \to 0^+$}.
\ee
Note that $\widehat{\omega_\eta}(\xi) = \widehat{\phi}(\xi + \eta) \mathds{1}_{(-\eta, 0)}(\xi)$. Since $\Vb_0, \omega_\eta \in L^2$, the Fourier transform of $\Vb_0 \omega_\eta \in L^1$ is given by the convolution of the Fourier transforms, where $\widehat{\Vb_0}(\xi) = \widehat{\gb_0}(\xi)$ for $\xi > 0$. Hence, by \eqref{eq:sr_TS} and $(T - v \id) \phi = 0$,
$$
\widehat{ \big ( (T - v \id) u_\eta \big ) }(\xi) = - \frac{1}{2 \pi} \cdot \frac{1}{\eta} \int_0^\eta \widehat{\gb_0}(\xi + s) \, \widehat{\phi}(\eta - s) \, ds \quad \mbox{for $\xi > 0$}.
$$
By Lemma \ref{lem:sr_spec} (d), we have $\sup_{0 < s < \eta} | \widehat{\phi}(\eta - s) - a |_F \to 0$ as $\eta \to 0^+$. Together with Minkowski's inequality and the strong continuity of translations on $L^2(\R_+)$, which yields $\frac{1}{\eta} \int_0^\eta \widehat{\gb_0}(\cdot + s) \, ds \to \widehat{\gb_0}$ in $L^2(\R_+)$, we deduce \eqref{eq:sr_Tu}.

\smallskip
\emph{Step 3.} By \eqref{eq:sr_Tu} and Lemma \ref{lem:sr_spec} (a), we get
$$
(\id - P_v) u_\eta = R_v (T - v \id) u_\eta \to - \frac{1}{2 \pi} R_v ( \gb_0 \, a ) \quad \mbox{in $L^2_+$ as $\eta \to 0^+$}.
$$
It remains to show that $P_v u_\eta$ converges in the finite-dimensional space $\Es_v$. Let $f \in \dom(X)$. Since $S(\eta) f = \eu^{i \eta x} f$ and $x f \in L^2$, we have
$$
\langle u_\eta | f \rangle = \Big \langle \phi \, \Big | \, \frac{1}{\eta} ( S(\eta) f - f ) \Big \rangle \to \langle \phi | i x f \rangle \quad \mbox{as $\eta \to 0^+$}.
$$
Hence $\langle P_v u_\eta | f \rangle$ converges for every $f$ in the dense subspace $\dom(X)$. Since the restrictions of these functionals to the finite-dimensional space $\Es_v$ span its dual space, the vectors $P_v u_\eta$ converge in $\Es_v$. Thus $u_\eta$ converges in $L^2_+$ as $\eta \to 0^+$, which shows that $\phi \in \dom(X^*)$.

Now $I_+(\phi) = \widehat{\phi}(0^+) = a$ and the formula for $I_+(\phi)$ is Lemma \ref{lem:sr_spec} (d). Finally, applying \eqref{eq:sr_comm} to $\Fb = \phi$ gives $v X^* \phi - T X^* \phi = \frac{i}{2 \pi} \gb_0 I_+(\phi)$, which is \eqref{eq:sr_TX}.

\medskip
(b) Let $A \in \Cd$ and $\phi \in \Es_v$. Since $\phi \in L^2_+$, $\Vb_0^* = \Vb_0$ and $\int_\R \Vb_0 \phi \, dx = B_v I_+(\phi)$ by (a), we find
$$
\langle \gb_0 A | \phi \rangle = \int_\R \Tr ( \Vb_0 A \phi^* ) \, dx = \Tr \Big ( A \Big ( \int_\R \Vb_0 \phi \, dx \Big )^* \Big ) = \langle A | B_v I_+(\phi) \rangle_F .
$$
Next, let $\phi, \phi' \in \Es_v$. Taking the inner product of \eqref{eq:sr_TX} with $\phi'$ and using that $T$ is self-adjoint with $(T - v \id) \phi' = 0$, we get $0 = \langle \gb_0 I_+(\phi) | \phi' \rangle = \langle I_+(\phi) | B_v I_+(\phi') \rangle_F$. Finally, taking $A = \one$ and using $B_v^* = B_v$, we obtain $\langle \gb_0 | \phi \rangle = \langle B_v | I_v \phi \rangle_F = \langle I_v^* B_v | \phi \rangle$ for all $\phi \in \Es_v$, i.e., $P_v \gb_0 = I_v^* B_v$.

\medskip
(c) The identity \eqref{eq:sr_GI} follows from $\langle C_v \phi | \phi \rangle = \langle X^* \phi | \phi \rangle$ for $\phi \in \Es_v$ and \eqref{eq:G_I}. Let $\phi \in \Es_v$ with $I_+(\phi) = 0$. Then $\phi \in \dom(X)$ with $X^* \phi = x \phi$, and \eqref{eq:sr_TX} shows that $X^* \phi \in \Es_v$. Next, by \eqref{eq:sr_GI}, the numerical range of $C_v$ lies in the closed lower half-plane, and so does $\sigma(C_v)$. Suppose that $C_v \phi = \lambda \phi$ with $\lambda \in \R$ and $\phi \in \Es_v$. Then \eqref{eq:sr_GI} implies $I_+(\phi) = 0$. By the first part, we get $x \phi = X^* \phi = C_v \phi = \lambda \phi$ and hence $\phi = 0$. This shows that $\sigma(C_v) \subset \C_-$.
\end{proof}

\subsection{The asymptotic isometries $\Ss_v$}
For $v \in \Sigma$, we define the linear map
\be \label{def:sr_S}
\Ss_v : \Es_v \to L^2_+, \quad (\Ss_v \chi)(x) := \frac{i}{2 \pi} \, I_v \big [ (x - C_v)^{-1} \chi \big ] ,
\ee
which is well-defined by Lemma \ref{lem:sr_eigen} (c). Note that $\qb_v = \Ss_v P_v \gb_0$ by \eqref{def:q} and Lemma \ref{lem:sr_eigen} (b).

\begin{lem} \label{lem:sr_S}
Let $v \in \Sigma$. Then the following properties hold.
\begin{enumerate}
\item[(a)] $\Ss_v$ is an isometry, and $\widehat{(\Ss_v \chi)}(\xi) = I_v \big ( \eu^{-i \xi C_v} \chi \big )$ for $\xi > 0$ and $\chi \in \Es_v$.
\item[(b)] $\| \qb_v \|_{L^2} = \| P_v \gb_0 \|_{L^2}$ and $\Qs(\qb_v) = 2 \pi \, m_v (1 - v^2)$.
\end{enumerate}
\end{lem}

\begin{proof}
(a) We apply Lemma \ref{lem:UsG} to $H = \Es_v$, $G = C_v$ and $J = I_v$. Indeed, the identity in (H2) is \eqref{eq:sr_GI}, and (H1) follows from $\Re \, \langle -i C_v \chi | \chi \rangle = \Im \, \langle C_v \chi | \chi \rangle \leq 0$; the density of the range of $J$ is not used in Lemma \ref{lem:UsG}. Since $\Ss_v = \Us_{C_v}$ in the notation of \eqref{def:UsG}, we obtain the claimed formula for the Fourier transform together with
$$
\| \Ss_v \chi \|_{L^2}^2 = \| \chi \|_{L^2}^2 - \lim_{\eta \to + \infty} \| \eu^{-i \eta C_v} \chi \|_{L^2}^2 = \| \chi \|_{L^2}^2 ,
$$
because $\sigma(C_v) \subset \C_-$ and $\dim \Es_v < \infty$.

\medskip
(b) The first identity follows from (a). For the second one, let $\chi := P_v \gb_0 = I_v^* B_v$ and $\chi_\xi := \eu^{-i \xi C_v} \chi$, which decays exponentially as $\xi \to + \infty$. By \eqref{eq:sr_GI}, we have $\frac{d}{d \xi} \| \chi_\xi \|_{L^2}^2 = - \frac{1}{2 \pi} | I_v \chi_\xi |_F^2$. By (a) and an integration by parts,
$$
\Qs(\qb_v) = \frac{1}{2 \pi} \int_0^\infty \xi \, | I_v \chi_\xi |_F^2 \, d \xi = \int_0^\infty \| \chi_\xi \|_{L^2}^2 \, d \xi = \langle Y \chi | \chi \rangle
$$
with the positive operator $Y := \int_0^\infty \eu^{i \xi C_v^*} \eu^{-i \xi C_v} \, d \xi$ on $\Es_v$.
Integrating $\frac{d}{d \xi} ( \eu^{i \xi C_v^*} \eu^{-i \xi C_v} ) = i C_v^* \eu^{i \xi C_v^*} \eu^{-i \xi C_v} - i \eu^{i \xi C_v^*} \eu^{-i \xi C_v} C_v$ over $(0,\infty)$, we get the Lyapunov equation
\be \label{eq:sr_lyap}
Y C_v - C_v^* Y = - i \, \id_{\Es_v} .
\ee
Moreover, polarizing \eqref{eq:sr_GI}, we find
\be \label{eq:sr_CC}
C_v - C_v^* = - \frac{i}{2 \pi} I_v^* I_v .
\ee
Let $L_A$ denote the left multiplication by $A \in \Cd$ on $\Cd$. Since $C_v$, $Y$, $I_v$ and $I_v^*$ commute with the right multiplication by constant matrices, and since $\chi E_{kl} = I_v^* L_{B_v} E_{kl}$ for the matrix units $E_{kl} \in \Cd$, summation over $k,l$ yields
$$
d \, \langle Y \chi | \chi \rangle = \sum_{k,l=1}^d \langle Y ( \chi E_{kl} ) | \chi E_{kl} \rangle = \Tr_{\Es_v} \big ( Y I_v^* L_{B_v^2} I_v \big ) .
$$ Since $\Ub_\infty^2 = \one$, we have $B_v^2 = (1 - v^2) \one + 2 v B_v$, and $I_v^* L_{B_v} I_v = 0$ by Lemma \ref{lem:sr_eigen} (b). Using \eqref{eq:sr_CC} and \eqref{eq:sr_lyap}, we conclude
$$
d \, \langle Y \chi | \chi \rangle = (1 - v^2) \, \Tr ( Y I_v^* I_v ) = 2 \pi i (1 - v^2) \, \Tr ( Y C_v - C_v^* Y ) = 2 \pi (1 - v^2) \dim \Es_v ,
$$
which is $\Qs(\qb_v) = 2 \pi m_v (1 - v^2)$.
\end{proof}

\subsection{Long-time behavior of $\Us(t)$ on eigenspaces}
We first show that, in the frame moving with velocity $v$, everything orthogonal to $\Es_v$ disperses weakly.

\begin{lem} \label{lem:sr_weak}
Let $v \in \Sigma$ and $\rho \in \Es_v^\perp$. Then
$$
\tau_{-vt} \, \Us(t) \rho \weakto 0 \quad \mbox{weakly in $L^2_+$ as $|t| \to \infty$}.
$$
\end{lem}

\begin{proof}
Since $\| \tau_{-vt} \Us(t) \| = 1$ for all $t$, it suffices to prove the claim for $\rho$ in a dense subset of $\Es_v^\perp$. By Lemma \ref{lem:sr_spec} (a) and since $\dom(X^*)$ is dense in $L^2_+$, the set $\{ (T - v \id) \sigma : \sigma \in \dom(X^*) \}$ is dense in $\ran (T - v \id) = \Es_v^\perp$. Thus let $\rho = (T - v \id) \sigma$ with $\sigma \in \dom(X^*)$. For $t \neq 0$ and $\zeta \in \C_+$, we consider
$$
\Lambda_t := X^* + t (T - v \id) \quad \mbox{with} \quad \dom(\Lambda_t) = \dom(X^*) ,
$$
so that $\C_+ \subset \rho(\Lambda_t)$ and, by \eqref{def:Us},
\be \label{eq:sr_moving}
(\Us(t) \Fb)(\zeta + v t) = \frac{1}{2 \pi i} I_+ \big [ (\Lambda_t - \zeta \id)^{-1} \Fb \big ] \quad \mbox{for $\Fb \in L^2_+$}.
\ee
From $(\Lambda_t - \zeta \id) \sigma = (X^* - \zeta \id) \sigma + t \rho$ we obtain
$$
(\Lambda_t - \zeta \id)^{-1} \rho = \frac{1}{t} \Big ( \sigma - (\Lambda_t - \zeta \id)^{-1} (X^* - \zeta \id) \sigma \Big ) .
$$
Applying $\frac{1}{2 \pi i} I_+$ and using \eqref{eq:sr_moving}, \eqref{eq:point} and $\| \Us(t) \| = 1$, we deduce
$$
\big | ( \tau_{-vt} \Us(t) \rho )(\zeta) \big |_F = \big | (\Us(t) \rho)(\zeta + v t) \big |_F \leq \frac{1}{|t|} \Big ( \frac{ | I_+(\sigma) |_F }{2 \pi} + \frac{ \| (X^* - \zeta \id) \sigma \|_{L^2} }{ \sqrt{4 \pi \, \Im \, \zeta} } \Big ) \to 0
$$
as $|t| \to \infty$ for every $\zeta \in \C_+$. Since pointwise convergence on $\C_+$ of a bounded family in $L^2_+$ implies weak convergence, this completes the proof.
\end{proof}

\begin{prop} \label{prop:sr_asym}
Let $v \in \Sigma$ and $\chi \in \Es_v$. Then
$$
\lim_{|t| \to \infty} \big \| \Us(t) \chi - ( \Ss_v \chi )(\cdot - v t) \big \|_{L^2} = 0 .
$$
\end{prop}

\begin{proof}
Let $\zeta \in \C_+$ and let $\Lambda_t$ be as in the proof of Lemma \ref{lem:sr_weak}. By Lemma \ref{lem:sr_eigen} (a), we have $\Es_v \subset \dom(X^*)$ and we can define the linear map $\mathcal{B} := (\id - P_v) X^* |_{\Es_v} : \Es_v \to \Es_v^\perp$. Since $(T - v \id) \chi' = 0$ for $\chi' \in \Es_v$, we have
$$
(\Lambda_t - \zeta \id) \chi' = X^* \chi' - \zeta \chi' = (C_v - \zeta) \chi' + \mathcal{B} \chi' \quad \mbox{for $\chi' \in \Es_v$}.
$$
Recall that $\zeta \notin \sigma(C_v)$ by Lemma \ref{lem:sr_eigen} (c). Taking $\chi' = (C_v - \zeta)^{-1} \chi$, we find
$$
(\Lambda_t - \zeta \id)^{-1} \chi = (C_v - \zeta)^{-1} \chi - (\Lambda_t - \zeta \id)^{-1} \rho_\zeta \quad \mbox{with} \quad \rho_\zeta := \mathcal{B} (C_v - \zeta)^{-1} \chi \in \Es_v^\perp .
$$
Note that $\rho_\zeta$ does not depend on $t$. Applying $\frac{1}{2 \pi i} I_+$ and using \eqref{eq:sr_moving} and \eqref{def:sr_S}, we get
$$
( \tau_{-vt} \Us(t) \chi )(\zeta) = ( \Ss_v \chi )(\zeta) - ( \tau_{-vt} \Us(t) \rho_\zeta )(\zeta) \to ( \Ss_v \chi )(\zeta) \quad \mbox{as $|t| \to \infty$}
$$
by Lemma \ref{lem:sr_weak}. Hence $\tau_{-vt} \Us(t) \chi \weakto \Ss_v \chi$ weakly in $L^2_+$. Since $\| \tau_{-vt} \Us(t) \chi \|_{L^2} = \| \chi \|_{L^2} = \| \Ss_v \chi \|_{L^2}$ by the unitarity of $\Us(t)$ and Lemma \ref{lem:sr_S} (a), the convergence is strong.
\end{proof}

\subsection{Proof of Theorem \ref{thm:sr_N}, items (i)--(iii)}
We write $g(t) := \Pi_+ \Vb(t) = \Us(t) \gb_0$ by \eqref{eq:sr_explicit}. We divide the proof into the following steps.

\medskip
\textbf{Step 1 (Weak limits in moving frames).} Let $v \in \Sigma$. We claim that
\be \label{eq:sr_weaklim}
\tau_{-vt} \, g(t) \weakto \qb_v \quad \mbox{weakly in $L^2_+$ as $|t| \to \infty$}.
\ee
Indeed, we write $\gb_0 = P_v \gb_0 + \rho$ with $\rho \in \Es_v^\perp$. Then $\tau_{-vt} \Us(t) P_v \gb_0 \to \Ss_v P_v \gb_0 = \qb_v$ strongly by Proposition \ref{prop:sr_asym}, and $\tau_{-vt} \Us(t) \rho \weakto 0$ by Lemma \ref{lem:sr_weak}. Moreover, for $f, h \in L^2(\R; \Cd)$ and $v \neq v'$, we recall that
\be \label{eq:sr_orth}
\langle \tau_{vt} f | \tau_{v't} h \rangle = \frac{1}{2 \pi} \int_\R \eu^{-i (v - v') t \xi} \, \Tr \big ( \widehat{f}(\xi) \widehat{h}(\xi)^* \big ) \, d \xi \to 0 \quad \mbox{as $|t| \to \infty$}
\ee
by the Riemann--Lebesgue lemma.

\medskip
\textbf{Step 2 (Proof of (ii)).} Let $F \subset \Sigma$ be finite and set $s(t) := \sum_{v \in F} \tau_{vt} \qb_v$, so that
$$
\Vb(t) - \sum_{v \in F} ( \qb_v + \qb_v^* )(\cdot - v t) = ( g(t) - s(t) ) + ( g(t) - s(t) )^* \quad \mbox{with} \quad g(t) - s(t) \in L^2_+ .
$$
Hence the squared $L^2$-norm of the left-hand side equals $2 \| g(t) - s(t) \|_{L^2}^2$ and its squared $\dot{H}^{1/2}$-norm equals $2 \Qs(g(t) - s(t))$. By the unitarity of $\Us(t)$, \eqref{eq:sr_weaklim}, \eqref{eq:sr_orth} and Lemma \ref{lem:sr_S} (b), we obtain
\begin{align*}
\| g(t) - s(t) \|_{L^2}^2 & = \| \gb_0 \|_{L^2}^2 - 2 \, \Re \sum_{v \in F} \langle \tau_{-vt} g(t) | \qb_v \rangle + \sum_{v, v' \in F} \langle \tau_{vt} \qb_v | \tau_{v't} \qb_{v'} \rangle \\
& \to \| \gb_0 \|_{L^2}^2 - \sum_{v \in F} \| \qb_v \|_{L^2}^2 = \sum_{v \in \Sigma \setminus F} \| P_v \gb_0 \|_{L^2}^2 ,
\end{align*}
where the last step uses Lemma \ref{lem:sr_spec} (c). Since $\| \Vb_0 \|_{L^2}^2 = 2 \| \gb_0 \|_{L^2}^2$, this proves the statements about the $L^2$-norm. Likewise, since $D \qb_v \in L^2_+$, expanding $\Qs(g(t) - s(t))$ in the same way and using $2 \Qs(g(t)) = \| \Ub_0 \|_{\dot{H}^{1/2}}^2$ by Theorem \ref{thm:gwp_E} (ii), Lemma \ref{lem:sr_S} (b) and Lemma \ref{lem:sr_spec} (b), we obtain
$$
\Qs( g(t) - s(t) ) \to \frac{1}{2} \| \Ub_0 \|_{\dot{H}^{1/2}}^2 - \sum_{v \in F} \Qs(\qb_v) = 2 \pi \sum_{v \in \Sigma \setminus F} m_v (1 - v^2) .
$$
This completes the proof of (ii).

\medskip
\textbf{Step 3 (Proof of (iii) and (i)).} Let $v \in \Sigma$ and $\Wb_t := \Ub(t, \cdot + v t) = \Ub_\infty + \tau_{-vt} \Vb(t)$. By \eqref{eq:sr_weaklim}, we have $\tau_{-vt} \Vb(t) \weakto \qb_v + \qb_v^*$ weakly in $L^2(\R; \Cd)$. On the other hand, $\Wb_t \in \dot{H}^{1/2}(\R; \Gr_k(\C^d))$ with $\| \Wb_t \|_{\dot{H}^{1/2}} = \| \Ub_0 \|_{\dot{H}^{1/2}}$. By Lemma \ref{lem:toeplitz} (b), every sequence $|t_n| \to \infty$ has a subsequence such that $\Wb_{t_n} \to \Wb$ in $L^2_{\mathrm{loc}}$ and almost everywhere with some $\Wb \in \dot{H}^{1/2}(\R; \Gr_k(\C^d))$. Necessarily, $\Wb = \Ub_\infty + \qb_v + \qb_v^* = \Qb_v$. This proves (iii), and it shows that $\Qb_v \in \dot{H}^{1/2}(\R; \Gr_k(\C^d))$. Since $\qb_v + \qb_v^* \in L^2$, we conclude that $\Qb_v \in H^{1/2}_\bullet(\R; \Gr_k(\C^d))$. The remaining statements in (i) are Lemma \ref{lem:sr_eigen} (c), Lemma \ref{lem:sr_S} (b), and the fact that $x \mapsto (x - C_v)^{-1}$ is a rational function with poles in $\sigma(C_v)$ which is $O(|x|^{-1})$ as $|x| \to \infty$; in particular, $\Qb_v$ is rational. \hfill $\Box$

\subsection{The profiles are traveling solitary waves}
We now prove item (iv) of Theorem \ref{thm:sr_N}. Fix $v \in \Sigma$ and put $\Ms_v := \Ss_v \Es_v$. By Lemma \ref{lem:sr_S}, this is a closed subspace of $L^2_+$ of dimension $d m_v$, and $\qb_v = \Ss_v P_v \gb_0 \in \Ms_v$.

\begin{prop} \label{prop:sr_travel}
Let $v \in \Sigma$ and let $P_{\Ms_v}$ denote the orthogonal projection onto $\Ms_v$. Then
$$
K_{\Qb_v}=(1-v^2)P_{\Ms_v},\qquad
\ker(T_{\Qb_v}-v\id)=\Ms_v,\qquad
\sigma_\dd(T_{\Qb_v})=\{v\} ,
$$
and the multiplicity of $v$ as an eigenvalue of $T_{\Qb_v}$ on $L^2_+(\R;\C^d)$ is $m_v$. Consequently, $\Qb_v$ is a traveling solitary wave profile for \eqref{eq:HWM} with velocity $v$, i.e.,
$$
\Phi_s(\Qb_v) = \Qb_v(\cdot - v s) \quad \mbox{for all $s \in \R$}.
$$
\end{prop}

\begin{proof}
Set $\mathcal{A}_t := \tau_{-vt}\Us(t)$ and $\Wb_t := \Ub(t,\cdot+vt)$, so that $T_{\Wb_t} = \tau_{-vt}T_{\Ub(t)}\tau_{vt}$. By Theorem \ref{thm:gwp_E} (iii), we have
$$
T_{\Wb_t} \mathcal{A}_t\chi
= \tau_{-vt}T_{\Ub(t)}\Us(t)\chi
= v \mathcal{A}_t\chi \quad \mbox{for $\chi \in \Es_v$}.
$$
By Proposition \ref{prop:sr_asym}, we have $\mathcal{A}_t\chi \to \Ss_v\chi$ strongly in $L^2_+$ as $|t|\to\infty$. Moreover, $\Wb_t \to \Qb_v$ in $L^2_{\mathrm{loc}}$ by Theorem \ref{thm:sr_N} (iii), and hence $T_{\Wb_t}\to T_{\Qb_v}$ strongly by Lemma \ref{lem:toeplitz} (a) applied along subsequences. Passing to the limit yields
\be \label{eq:sr_profile_eigenspace}
T_{\Qb_v}\Ss_v\chi = v\Ss_v\chi
\quad\mbox{for all $\chi\in\Es_v$}.
\ee
Thus the self-adjoint operator $T_{\Qb_v}$ equals $v\id$ on $\Ms_v$, which is therefore a reducing subspace, and $K_{\Qb_v}=\id-T_{\Qb_v}^2$ equals $(1-v^2)\id$ there. On the other hand, Lemma \ref{lem:trace} (i) and Theorem \ref{thm:sr_N} (i) give
$$
\Tr (K_{\Qb_v})
= d \, E(\Qb_v)
=d \, m_v(1-v^2)
=(1-v^2)\dim\Ms_v.
$$
Hence the restriction of the nonnegative trace-class operator $K_{\Qb_v}$ to $\Ms_v^\perp$ has zero trace and thus vanishes, which proves the first identity. Consequently, $T_{\Qb_v}^2=\id$ on $\Ms_v^\perp$, so that $T_{\Qb_v}$ has no eigenvalue in $(-1,1)$ there. This shows the remaining identities and the claim about the multiplicity, since $\dim \Ms_v = d \, m_v$.

Finally, $\Qb_v$ is nonconstant because of $E(\Qb_v) > 0$. Hence $\Qb_v$ is a traveling solitary wave profile with velocity $v$ by Theorem \ref{thm:sol} (iv).
\end{proof}

This proves item (iv) and completes the proof of Theorem \ref{thm:sr_N}. \hfill $\Box$

\appendix
\section{Lax structure for smooth solutions}

\label{app:lax}

In this appendix, we discuss the Lax structure for smooth solutions $\Ub \in C(I; H^\infty_\bullet(\R; \Gr_k(\C^d)))$ of \eqref{eq:HWM} on a time interval $I$. The main results are Lemma \ref{lem:rational}, which shows that the map $\Us(t)$ defined by the explicit formula \eqref{def:Us} coincides with the unitary Lax propagator $\tilde{\Us}(t)$, and Lemma \ref{lem:explicit_smooth}, which yields the explicit formula for the solution; compare \cite{GeLe-25}[Lemma 5.2]. Moreover, we give a rigorous proof of the identity $\tilde{\Us}(t)^* X^* \tilde{\Us}(t) = X^* + t T_{\Ub_0}$ on $\dom(X^*)$ from \cite{GeLe-25}, which was obtained there by a formal differentiation in $t$. To this end, we replace $X^*$ by bounded Yosida-type approximations $A_y$, which are polynomials in the resolvent of $X^*$, and pass to the limit $y \to +\infty$ afterwards.

Throughout this appendix, $I \subset \R$ denotes an interval with $0 \in I$, and derivatives with respect to $t$ at endpoints of $I$ which belong to $I$ are understood as one-sided derivatives. The case $I = \R$ is admissible, so that all results below apply in particular to the global solutions with rational initial data given by Theorem \ref{thm:gwp_rat}.

\subsection{A resolvent identity}
We use the following notation. Let $H^\sigma_+ = \{ f \in H^\sigma(\R; \Cd) : \mathrm{supp} \, \widehat{f} \subset [0, \infty) \}$ for $\sigma \in \{ -1, 0, 1 \}$ and $D = -i \pt_x$. For $\Ub = \Ub_\infty + \Vb$ with $\Vb \in H^2(\R; \Cd)$, we recall from \cite{GeLe-25}[Section 5] the operator\footnote{We use the sign convention of \cite{GeLe-25}[Sections 3 and 5], which is the one consistent with $\pt_t \Ub = -\frac{i}{2} [\Ub, |D| \Ub]$. The display for $B^+_{\Ub}$ in \cite{GeLe-25}[Appendix D] carries the opposite sign.}
$$
B^+_{\Ub} = -\frac{i}{2} ( T_{\Ub} D + D T_{\Ub} ) + \frac{i}{2} T_{|D| \Ub} ,
$$
which is bounded from $H^1_+$ to $L^2_+$ and from $L^2_+$ to $H^{-1}_+$. For $z \in \C_+$, we write 
\be
r_z := (X^* - z \id)^{-1},
\ee
so that
\be \label{eq:rz}
\widehat{(r_z f)}(\xi) = i \int_0^\infty \eu^{i z \eta} \widehat{f}(\xi + \eta) \, d \eta \quad \mbox{for $\xi > 0$}
\ee
by Proposition \ref{prop:basic} (i). By \eqref{eq:rz}, the operator $r_z$ is bounded on $H^\sigma_+$ for $\sigma \in \{-1,0,1\}$. Likewise, $T_{\Ub}$ extends to a bounded operator on $H^{-1}_+$, since $\Ub \in W^{1,\infty}$.

\begin{lem} \label{lem:resolvent}
Let $\Ub = \Ub_\infty + \Vb$ with $\Vb \in H^2(\R; \Cd)$ and $z \in \C_+$. Then
\be \label{eq:resolvent}
r_z B^+_{\Ub} \, g - B^+_{\Ub} \, r_z g = - r_z T_{\Ub} \, r_z g \quad \mbox{for all $g \in L^2_+$},
\ee
as an identity in $H^{-1}_+$.
\end{lem}

\begin{proof}
By density, it suffices to consider $g \in H^1_+$. We write $r = r_z$ and $[r, A] = r A - A r$, and we use the following two facts. First, from \eqref{eq:rz} we find
$$
[r, D] g = -i r^2 g \quad \mbox{for $g \in H^1_+$}.
$$
Second, if $\Wb = \Wb_\infty + \Wb_0$ with a constant matrix $\Wb_\infty$ and $\Wb_0 \in (L^2 \cap L^\infty)(\R; \Cd)$, then \eqref{eq:comm} applied to $r f \in \dom(X^*)$ yields
$$
[r, T_{\Wb}] f = - \frac{i}{2 \pi} \, r \big ( \Pi_+ \Wb_0 \, . \, I_+(r f) \big ) \quad \mbox{for $f \in L^2_+$}.
$$
Using these two identities with $\Wb = \Ub$ and $\Wb = |D| \Ub$, together with $\Pi_+ |D| \Vb = D \Pi_+ \Vb$ and $I_+(r D g) = -i I_+(r^2 g)$, a direct calculation gives
$$
[r, B^+_{\Ub}] g = - \frac{1}{2} T_{\Ub} r^2 g - \frac{1}{2} r^2 T_{\Ub} g + \frac{i}{4 \pi} r \big ( \Pi_+ \Vb . I_+(r^2 g) \big ) - \frac{i}{4 \pi} r^2 \big ( \Pi_+ \Vb . I_+(r g) \big ) .
$$
On the other hand, the second identity above yields the two expressions
$$
r T_{\Ub} r g = T_{\Ub} r^2 g - \frac{i}{2 \pi} r \big ( \Pi_+ \Vb . I_+(r^2 g) \big ) = r^2 T_{\Ub} g + \frac{i}{2 \pi} r^2 \big ( \Pi_+ \Vb . I_+(r g) \big ) .
$$
Taking the arithmetic mean of these, we conclude that $[r, B^+_{\Ub}] g = - r T_{\Ub} r g$.
\end{proof}

For $y > 0$, we now set $r := r_{iy}$, $G_y := -iy \, r$ and
\be \label{def:Ay}
A_y := G_y X^* G_y = -y^2 r - i y^3 r^2 ,
\ee
where we used $X^* r = \id + iy \, r$. Thus $A_y$ is a bounded operator on $L^2_+$, which maps $H^1_+$ into itself. Moreover, the operators $G_y$ commute with $X^*$ on $\dom(X^*)$, and from \eqref{eq:rz} we see that $\| G_y \| \leq 1$ and $G_y \to \id$ strongly as $y \to +\infty$. Hence
\be \label{eq:Ay_conv}
A_y f = X^* G_y^2 f \quad \mbox{for $f \in L^2_+$} \quad \mbox{and} \quad A_y f = G_y^2 X^* f \to X^* f \quad \mbox{for $f \in \dom(X^*)$} .
\ee

\begin{cor} \label{cor:Ay}
Let $\Ub = \Ub_\infty + \Vb$ with $\Vb \in H^2(\R; \Cd)$ and $y > 0$. Then
$$
A_y B^+_{\Ub} \, g - B^+_{\Ub} A_y g = \Theta_y(T_{\Ub}) g \quad \mbox{for all $g \in L^2_+$},
$$
as an identity in $H^{-1}_+$, where $\Theta_y(T) := G_y^2 T G_y + G_y T G_y^2 - G_y T G_y$. In particular, $\| \Theta_y(T_{\Ub}) \| \leq 3$ and $\Theta_y(T_{\Ub}) \to T_{\Ub}$ strongly as $y \to +\infty$.
\end{cor}

\begin{proof}
By Lemma \ref{lem:resolvent}, we have $[r, B^+_{\Ub}] = - r T_{\Ub} r$ and hence $[r^2, B^+_{\Ub}] = - r^2 T_{\Ub} r - r T_{\Ub} r^2$. Using \eqref{def:Ay}, we obtain
$$
[A_y, B^+_{\Ub}] = - y^2 [r, B^+_{\Ub}] - i y^3 [r^2, B^+_{\Ub}] = y^2 \, r T_{\Ub} r + i y^3 \big ( r^2 T_{\Ub} r + r T_{\Ub} r^2 \big ) .
$$
Inserting $r = \frac{i}{y} G_y$ gives the claimed identity, which is a rigorous version of the formal identity $[X^*, B^+_{\Ub}] = T_{\Ub}$.
\end{proof}

\subsection{The Lax propagator}
Let now $\Ub = \Ub_\infty + \Vb \in C(I; H^\infty_\bullet(\R; \Gr_k(\C^d)))$ be a solution of \eqref{eq:HWM} on $I$ with $\Ub(0) = \Ub_0$. By the equation, we have $\pt_t \Ub = \pt_t \Vb \in C(I; H^s)$ for all $s \geq 0$, and we write $B(t) := B^+_{\Ub(t)}$ for $t \in I$. We say that $F$ is a {\em weak solution} of $\pt_t F = B(t) F + f$ on $I$ with given $f \in C(I; L^2_+)$ if
$$
F \in C(I; L^2_+) \cap C^1(I; H^{-1}_+) \quad \mbox{and} \quad \pt_t F(t) = B(t) F(t) + f(t) \ \ \mbox{in $H^{-1}_+$ for all $t \in I$} .
$$
From \cite{GeLe-25}[Lemma D.2 and its proof]\footnote{The statements in \cite{GeLe-25}[Lemma D.2] are formulated on $[0,T]$, but the proof applies to any compact time interval and any initial time.} we recall that there are unitary maps $\tilde{\Us}(t)$ on $L^2_+$, strongly continuous in $t \in I$, such that $F(t) = \tilde{\Us}(t) \phi$ is a weak solution of $\pt_t F = B(t) F$ on $I$ with $F(0) = \phi \in L^2_+$. (On non-compact $I$, the propagators on compact subintervals are glued together by the uniqueness in Lemma \ref{lem:lax_unique} below.) We also record the following uniqueness property, which is contained in \cite{GeLe-25}[Lemma D.2].

\begin{lem}[Uniqueness of weak solutions of the Lax flow] \label{lem:lax_unique}
Let $F\in C(I;L^2_+)\cap C^1(I;H^{-1}_+)$ be a weak solution of $\pt_tF=B(t)F$ on $I$. Then $\|F(t)\|_{L^2}=\|F(s)\|_{L^2}$ for all $s, t \in I$. In particular, a weak solution of $\pt_t F = B(t) F + f$ on $I$ with given $f \in C(I; L^2_+)$ is uniquely determined by its value at one time $t_0 \in I$.
\end{lem}

\begin{proof}
The conservation of the $L^2$-norm is shown in the proof of \cite{GeLe-25}[Lemma D.2] by an argument which applies to every weak solution; see also Lemma \ref{lem:bilinear} (a) below. Uniqueness follows by applying this to the difference of two weak solutions.
\end{proof}

The following identities are our main tool.

\begin{lem} \label{lem:bilinear}
Let $F$ and $G$ be weak solutions of $\pt_t F = B(t) F + f$ and $\pt_t G = B(t) G + g$ on $I$ with $f, g \in C(I; L^2_+)$. Then the following properties hold.
\begin{enumerate}
\item[(a)] The function $t \mapsto \langle F(t) | G(t) \rangle$ is continuously differentiable on $I$ with
$$
\frac{d}{dt} \langle F | G \rangle = \langle f | G \rangle + \langle F | g \rangle .
$$
\item[(b)] For every $y > 0$, the function $t \mapsto \langle A_y F(t) | G(t) \rangle$ is continuously differentiable on $I$ with
$$
\frac{d}{dt} \langle A_y F | G \rangle = \langle \Theta_y(T_{\Ub(t)}) F | G \rangle + \langle A_y f | G \rangle + \langle A_y F | g \rangle .
$$
\end{enumerate}
\end{lem}

\begin{proof}
Let $J_\eps = (\id + \eps D)^{-1}$ with $\eps \in (0,1]$. As in the proof of \cite{GeLe-25}[Lemma D.2], the commutators $c_\eps(t) := [J_\eps, B(t)]$ are bounded on $L^2_+$, locally uniformly in $t$ and uniformly in $\eps$, and $c_\eps(t) \to 0$ strongly as $\eps \to 0$. Hence $F_\eps := J_\eps F \in C(I; H^1_+) \cap C^1(I; L^2_+)$ satisfies $\pt_t F_\eps = B(t) F_\eps + c_\eps(t) F + J_\eps f$, and likewise for $G_\eps := J_\eps G$. Let $Y = \id$ or $Y = A_y$, so that $Y$ maps $H^1_+$ into itself. Since $B(t)$ is skew-symmetric on $H^1_+$, we find
\begin{align*}
\frac{d}{dt} \langle Y F_\eps | G_\eps \rangle & = \big \langle [Y, B(t)] F_\eps \, \big | \, G_\eps \big \rangle + \langle Y c_\eps(t) F | G_\eps \rangle + \langle Y F_\eps | c_\eps(t) G \rangle \\
& \quad + \langle Y J_\eps f | G_\eps \rangle + \langle Y F_\eps | J_\eps g \rangle ,
\end{align*}
where $[\id, B(t)] = 0$ and $[A_y, B(t)] = \Theta_y(T_{\Ub(t)})$ by Corollary \ref{cor:Ay}. Integrating in time and letting $\eps \to 0$ by dominated convergence yields (a) and (b).
\end{proof}

\begin{lem} \label{lem:propagator}
Let $\Ub$ and $\tilde{\Us}(t)$ be as above. Then the following properties hold for all $t \in I$.
\begin{enumerate}
\item[(a)] $T_{\Ub(t)} \, \tilde{\Us}(t) = \tilde{\Us}(t) \, T_{\Ub_0}$.
\item[(b)] $\tilde{\Us}(t)$ maps $\dom(X^*)$ onto itself, and
$$
\tilde{\Us}(t)^* X^* \tilde{\Us}(t) = X^* + t T_{\Ub_0} \quad \mbox{on $\dom(X^*)$} .
$$
Equivalently, $(X^* - z \id)^{-1} \tilde{\Us}(t) = \tilde{\Us}(t) (X^* + t T_{\Ub_0} - z \id)^{-1}$ for all $z \in \C_+$.
\item[(c)] $\displaystyle \lim_{\eps \to 0} \| \tilde{\Us}(t)^* ( \eb \chi_\eps ) - \eb \chi_\eps \|_{L^2} = 0$ for every $\eb \in \Cd$, where $\chi_\eps(x) = \frac{1}{1 - i \eps x}$.
\end{enumerate}
\end{lem}

\begin{proof}
(a) From \cite{GeLe-25}[Corollary 3.1] we recall the Lax equation
\be \label{eq:lax_eq}
T_{\pt_t \Ub(t)} g = B(t) T_{\Ub(t)} g - T_{\Ub(t)} B(t) g ,
\ee
which holds in $H^{-1}_+$ for all $g \in L^2_+$ by density. Let $\phi \in L^2_+$ and $F(t) := \tilde{\Us}(t) \phi$. By \eqref{eq:lax_eq}, the function $G(t) := T_{\Ub(t)} F(t)$ is a weak solution of $\pt_t G = B(t) G$ on $I$. By Lemma \ref{lem:lax_unique}, we conclude that $G(t) = \tilde{\Us}(t) G(0) = \tilde{\Us}(t) T_{\Ub_0} \phi$.

\medskip
(b) By Lemma \ref{lem:bilinear} (b) applied to $\tilde{\Us}(t) \phi$ and $\tilde{\Us}(t) \psi$ with $\phi, \psi \in L^2_+$, and by the unitarity of $\tilde{\Us}(t)$, we obtain
\be \label{eq:Ay_int}
\tilde{\Us}(t)^* A_y \tilde{\Us}(t) \phi = A_y \phi + \int_0^t \tilde{\Us}(s)^* \, \Theta_y(T_{\Ub(s)}) \, \tilde{\Us}(s) \phi \, ds \quad \mbox{for $y > 0$}.
\ee
Let $\phi \in \dom(X^*)$. As $y \to +\infty$, we have $A_y \phi \to X^* \phi$ by \eqref{eq:Ay_conv}, and the integrand converges to $\tilde{\Us}(s)^* T_{\Ub(s)} \tilde{\Us}(s) \phi = T_{\Ub_0} \phi$ by Corollary \ref{cor:Ay} and (a), with the uniform bound $3 \| \phi \|_{L^2}$. Hence, by \eqref{eq:Ay_conv} and dominated convergence,
$$
X^* G_y^2 \, \tilde{\Us}(t) \phi = A_y \tilde{\Us}(t) \phi \to \tilde{\Us}(t) ( X^* + t T_{\Ub_0} ) \phi .
$$
Since $G_y^2 \tilde{\Us}(t) \phi \to \tilde{\Us}(t) \phi$ and $X^*$ is closed, we get $\tilde{\Us}(t) \phi \in \dom(X^*)$ with $X^* \tilde{\Us}(t) \phi = \tilde{\Us}(t) (X^* + t T_{\Ub_0}) \phi$. Thus $\tilde{\Us}(t)^* X^* \tilde{\Us}(t)$ extends $X^* + t T_{\Ub_0}$, and both operators coincide, since $\C_+$ belongs to their resolvent sets; note that the first one is unitarily equivalent to $X^*$, and see Proposition \ref{prop:basic} (i) and the proof of Theorem \ref{thm:stony} for the second one. The resolvent identity is an immediate consequence.

\medskip
(c) Let $\eb \in \Cd$ and $g_\eps := \eb \chi_\eps \in H^1_+$. Then $F(t) := \tilde{\Us}(t) g_\eps - g_\eps$ is a weak solution of $\pt_t F = B(t) F + B(t) g_\eps$ on $I$ with $F(0) = 0$. By Lemma \ref{lem:bilinear} (a) with $G = F$, we have $\frac{d}{dt} \| F \|_{L^2}^2 = 2 \, \Re \, \langle B(t) g_\eps | F \rangle \leq 2 \| B(t) g_\eps \|_{L^2} \| F \|_{L^2}$. Together with the unitarity of $\tilde{\Us}(t)$, this yields
$$
\| \tilde{\Us}(t)^* g_\eps - g_\eps \|_{L^2} = \| F(t) \|_{L^2} \leq \Big | \int_0^t \| B(s) g_\eps \|_{L^2} \, ds \Big | .
$$
Using $|D| \Vb - D \Vb = - 2 D \Pi_- \Vb$ and $\Pi_+ ( D \Pi_- \Vb ) = 0$, we find
$$
B^+_{\Ub} g_\eps = - i T_{\Ub} ( \eb D \chi_\eps ) - i \Pi_+ \big ( ( D \Pi_- \Vb ) ( \chi_\eps - 1 ) \big ) \eb .
$$
Since $\| D \chi_\eps \|_{L^2} \to 0$ and $\chi_\eps \to 1$ pointwise with $| \chi_\eps - 1 | \leq 1$, we deduce that $\| B(s) g_\eps \|_{L^2} \to 0$ as $\eps \to 0$, uniformly in $s$ between $0$ and $t$. This proves (c).
\end{proof}

\subsection{Identification with the explicit formula}
\begin{lem} \label{lem:rational}
Let $\Ub \in C(I; H^\infty_\bullet(\R; \Gr_k(\C^d)))$ be a solution of \eqref{eq:HWM} on $I$ with $\Ub(0) = \Ub_0$. Then, for every $t \in I$, the map $\Us(t)$ defined in \eqref{def:Us} coincides with the Lax propagator $\tilde{\Us}(t)$. In particular, $\Us(t)$ is unitary and
$$
T_{\Ub(t)} \, \Us(t) = \Us(t) \, T_{\Ub_0} \quad \mbox{and} \quad \| \Ub(t) \|_{\dot{H}^{1/2}} = \| \Ub_0 \|_{\dot{H}^{1/2}} .
$$
\end{lem}

\begin{proof}
Let $\Fb \in L^2_+$, $z \in \C_+$ and $\eb \in \Cd$. We recall from \cite{GeLe-25}[Section 2] that $\langle I_+(\hb) | \eb \rangle_E = \lim_{\eps \to 0} \langle \hb | \eb \chi_\eps \rangle$ for $\hb \in \dom(X^*)$. By \eqref{eq:reproduce} and Lemma \ref{lem:propagator} (b) and (c), we obtain
\begin{align*}
\langle (\tilde{\Us}(t) \Fb)(z) | \eb \rangle_E & = \frac{1}{2 \pi i} \lim_{\eps \to 0} \big \langle (X^* - z \id)^{-1} \tilde{\Us}(t) \Fb \, \big | \, \eb \chi_\eps \big \rangle \\
& = \frac{1}{2 \pi i} \lim_{\eps \to 0} \big \langle (X^* + t T_{\Ub_0} - z \id)^{-1} \Fb \, \big | \, \tilde{\Us}(t)^* ( \eb \chi_\eps ) \big \rangle \\
& = \langle (\Us(t) \Fb)(z) | \eb \rangle_E .
\end{align*}
Hence $\Us(t) = \tilde{\Us}(t)$ is unitary, and the intertwining relation is Lemma \ref{lem:propagator} (a). The conservation of $\| \Ub(t) \|_{\dot{H}^{1/2}}$ follows from $K_{\Ub(t)} = \Us(t) K_{\Ub_0} \Us(t)^*$ and Lemma \ref{lem:trace}.
\end{proof}

We also record the explicit formula for smooth solutions as a consequence of Lemma \ref{lem:propagator}.

\begin{lem} \label{lem:explicit_smooth}
Let $\Ub = \Ub_\infty + \Vb \in C(I; H^\infty_\bullet(\R; \Gr_k(\C^d)))$ be a solution of \eqref{eq:HWM} on $I$ with $\Ub(0) = \Ub_0 = \Ub_\infty + \Vb_0$, and let $\Us(t)$ be given by \eqref{def:Us}. Then $\Pi_+ \Vb(t) = \Us(t) \Pi_+ \Vb_0$ for all $t \in I$.
\end{lem}

\begin{proof}
By Lemma \ref{lem:rational}, we can apply Lemma \ref{lem:propagator} to $\Us(t) = \tilde{\Us}(t)$. Let $g_\eps := \one \chi_\eps$. By Lemma \ref{lem:propagator} (c) and unitarity, we have $\Us(t) ( \eb \chi_\eps ) = \eb \chi_\eps + o(1)$ in $L^2$ as $\eps \to 0$ for every $\eb \in \Cd$. Applying the identity $T_{\Ub(t)} \Us(t) = \Us(t) T_{\Ub_0}$ from Lemma \ref{lem:propagator} (a) to $g_\eps$, we thus find
$$
\Ub_\infty \chi_\eps + \Pi_+ ( \Vb(t) \chi_\eps ) + o(1) = \Ub_\infty \chi_\eps + \Us(t) \Pi_+ ( \Vb_0 \chi_\eps ) + o(1) .
$$
Since $\Vb(t) \chi_\eps \to \Vb(t)$ and $\Vb_0 \chi_\eps \to \Vb_0$ in $L^2$ by dominated convergence, we conclude that $\Pi_+ \Vb(t) = \Us(t) \Pi_+ \Vb_0$.
\end{proof}

\section{The spaces $\EE$ and $H^{s}_\bullet$, and weak solutions}

\label{sec:spaces}

\subsection{The metric spaces $\EE$ and $H^s_\bullet$}

Let $d \geq 2$ and $0 \leq k \leq d$ be fixed integers. We equip the energy space $\EE = \dot{H}^{1/2}(\R; \Gr_k(\C^d))$ defined in \eqref{def:Hhalf_dot} with the metric $\dd_\EE$, whose square is given by
\be
\dd_\EE(\Ub, \widetilde{\Ub})^2 := \| \Ub - \widetilde{\Ub} \|_{\dot{H}^{1/2}}^2 + \int_\R \frac{|\Ub(x)- \widetilde{\Ub}(x)|_F^2}{1+x^2} \, dx,
\ee
where we recall that $|A|_F = \sqrt{\Tr (A A^*)}$ denotes the Frobenius norm of a matrix $A \in \Cd$. Note that the semi-norm $\| \cdot \|_{\dot{H}^{1/2}}$ annihilates constants, which forces us to add a suitable term as above to obtain definiteness of $\dd_\EE$. Observe that the second term in $\dd_\EE$ is also well-defined, since $\EE \subset L^\infty$.

The spaces $H^s_\bullet = H^s_\bullet(\R; \Gr_k(\C^d))$ with $s \geq 1/2$ defined in \eqref{def:Hbullet_s} are equipped with the metric given by
\be
\dd_\bullet^s(\Ub, \widetilde{\Ub}) = \| \Vb - \widetilde{\Vb} \|_{H^s} + | \Ub_\infty - \widetilde{\Ub}_\infty |_F
\ee 
for $\Ub = \Ub_\infty + \Vb \in H^s_\bullet$ and $\widetilde{\Ub} = \widetilde{\Ub}_\infty + \widetilde{\Vb} \in H^s_\bullet$ with the corresponding constant matrices $\Ub_\infty, \widetilde{\Ub}_\infty \in \Gr_k(\C^d)$. The decomposition $\Ub = \Ub_\infty + \Vb$ is unique, since a constant matrix in $L^2(\R; \Cd)$ vanishes. For notational convenience, we use the short-hand notation $\dd_\bullet \equiv \dd_\bullet^{1/2}$ in this paper.

\begin{lem} \label{lem:spaces}
For all integers $d \geq 2$ and $0 \leq k \leq d$,  the following holds.
\begin{enumerate}
\item[(i)] $(\EE, \dd_\EE)$ and $(H^s_\bullet, \dd^{s}_\bullet)$ are complete metric spaces for all $s \geq 1/2$.
\item[(ii)] $(H^{1/2}_\bullet, \dd_\bullet)$ is uniformly Lipschitz embedded in $\EE$, i.e., it holds $H^{1/2}_\bullet \subseteq \EE$ and there exists a constant $L>0$ such that
$$
\dd_\EE(\Ub, \widetilde{\Ub}) \leq L \cdot \dd_\bullet(\Ub, \widetilde{\Ub}) \quad \mbox{for all $\Ub, \tilde{\Ub} \in H^{1/2}_\bullet$}.
$$ 
\end{enumerate}
\end{lem}

\begin{remark*}
In the nontrivial cases when $1 \leq k \leq d-1$, we have the strict inclusion $H^{1/2}_\bullet \subsetneq \EE$ in (ii). For example, consider the map $\Ub : \R \to \Gr_1(\C^2)$ with
$$ 
\Ub(x) := \begin{pmatrix} 0 & \eu^{i \phi(x)} \\ \eu^{-i \phi(x)} & 0 \end{pmatrix} \quad \mbox{with} \quad \phi(x) := \log \log \left (|x|+\eu \right ).
$$
It is straightforward to check that $\| \Ub \|_{\dot{H}^{1/2}} \leq 2 \| \phi \|_{\dot{H}^{1/2}} < \infty$ and thus $\Ub \in \EE$. However, we see that $\Ub \not \in H^{1/2}_\bullet$. Indeed, if we assume that $\Ub-\Ub_\infty \in H^{1/2}$ for some constant matrix $\Ub_\infty \in \Gr_1(\C^2)$, then $\eu^{i \phi} - a \in L^2(\R)$ with some constant $a \in \C$. But it is not hard to check that $\int_\R |e^{i \phi} - a|^2 \, dx =\infty$, which is a contradiction.
\end{remark*}

\begin{proof}
Item (i) follows from standard arguments, using the completeness of the weighted space $L^2(\R, \frac{dx}{1+x^2})$ and of $H^s$, Fatou's lemma for the Gagliardo semi-norm $\| \cdot \|_{\dot{H}^{1/2}}$, and the fact that $\Gr_k(\C^d)$ is closed. We omit the details.

To show (ii), let $\Ub = \Ub_\infty + \Vb$ and $\tilde{\Ub} = \tilde{\Ub}_\infty + \tilde{\Vb}$ belong to $H^{1/2}_\bullet$. Since $\| \cdot \|_{\dot{H}^{1/2}}$ annihilates constants, we have $\| \Ub \|_{\dot{H}^{1/2}} = \| \Vb \|_{\dot{H}^{1/2}} \leq \| \Vb \|_{H^{1/2}}$ and thus $\Ub \in \EE$. Moreover, using $\int_\R \frac{dx}{1+x^2} = \pi$, we find
$$
\dd_\EE(\Ub, \tilde{\Ub})^2 \leq \| \Vb - \tilde{\Vb} \|_{\dot{H}^{1/2}}^2 + 2 \| \Vb - \tilde{\Vb} \|_{L^2}^2 + 2 \pi | \Ub_\infty - \tilde{\Ub}_\infty |_F^2 \leq 2 \pi \, \dd_\bullet(\Ub, \tilde{\Ub})^2 ,
$$
which proves (ii) with $L = \sqrt{2 \pi}$.
\end{proof}

Next, we characterize convergence in $(\EE, \dd_\EE)$ and record its effect on Toeplitz operators.

\begin{lem} \label{lem:conv_E}
Let $\Ub_n, \Ub \in \EE$. Then the following properties hold.
\begin{enumerate}
\item[(a)] $\dd_\EE(\Ub_n, \Ub) \to 0$ if and only if $\| \Ub_n - \Ub \|_{\dot{H}^{1/2}} \to 0$ and $\Ub_n \to \Ub$ in $L^2_{\mathrm{loc}}$.
\item[(b)] If $\dd_\EE(\Ub_n, \Ub) \to 0$, then $T_{\Ub_n} \to T_{\Ub}$ strongly on $L^2_+$.
\end{enumerate}
\end{lem}

\begin{proof}
(a) This follows from $| \Ub_n(x) - \Ub(x) |_F \leq 2 \sqrt{d}$ for a.e.~$x \in \R$ and the integrability of $(1+x^2)^{-1}$.

(b) By (a), every subsequence of $(\Ub_n)$ has a further subsequence that converges to $\Ub$ almost everywhere, and along this subsequence $T_{\Ub_n} \to T_{\Ub}$ strongly by Lemma \ref{lem:toeplitz} (a). Hence the whole sequence $(T_{\Ub_n})$ converges strongly to $T_{\Ub}$.
\end{proof}

\subsection{Density of rational maps}

\begin{lem}[Density of rational maps in $\EE$] \label{lem:dense_E}
For all integers $d \geq 2$ and $0 \leq k \leq d$, the set of rational maps $\mathcal{R}at(\R; \Gr_k(\C^d))$ is dense in $(\EE, \dd_\EE)$.
\end{lem}

\begin{proof}
This result essentially follows from \cite{GeLe-25}[Lemma A.2], where density of rational maps in $H^{1/2}(\T; \Gr_k(\C^d))$ was proven. Let $\mathcal{S}(x) = i \frac{x-i}{x+i}$ denote the Cayley map from $\R$ to $\pt \D \setminus \{ i \}$. For $\Ub, \Wb \in \EE$, we define the maps $\tilde{\Ub} = \Ub \circ \mathcal{S}^{-1}$ and $\tilde{\Wb} = \Wb \circ \mathcal{S}^{-1}$ on $\T \cong \pt \D$. Following the calculations in \cite{GeLe-25}, we find that 
\be \label{eq:cayley_metric}
\begin{aligned}
\dd_\EE(\Ub, \Wb)^2 & = \frac{1}{2\pi} \int_\T \! \int_\T \frac{ |\Fb(\theta) - \Fb(\theta')|_F^2 }{ 2 - 2\cos(\theta - \theta') } \, d\theta \, d\theta' + \frac{1}{2} \int_\T |\Fb(\theta)|_F^2 \, d\theta \\
& = \pi \sum_{n \in \Z} (1 + 2|n|) \, |\widehat{\Fb}(n)|_F^2 \lesssim \| \Fb \|_{H^{1/2}(\T)}^2 
\end{aligned}
\ee
with $\Fb := \tilde{\Ub} - \tilde{\Wb}$ and $\widehat{\Fb}(n) = \frac{1}{2\pi} \int_\T \Fb(\theta) \eu^{-in\theta} \, d\theta$, where the last identity follows from $\int_{-\pi}^{\pi} \frac{1 - \cos nh}{1 - \cos h} \, dh = 2 \pi |n|$. By \cite{GeLe-25}[Lemma A.2], there exists a sequence of rational maps $\tilde{\Wb}_n \in  H^{1/2}(\T; \Gr_k(\C^d))$ such that $\tilde{\Wb}_n \to \tilde{\Ub}$ in $H^{1/2}(\T)$. Hence we conclude that $\dd_\EE(\Ub, \Wb_n) \to 0$ with the rational maps $\Wb_n := \tilde{\Wb}_n \circ \mathcal{S} \in \mathcal{R}at(\R; \Gr_k(\C^d))$. 
\end{proof}

The next result establishes density of rational maps in $H^{1/2}_\bullet$. Its proof needs a careful extension of the previous arguments.

\begin{lem}[Density of rational maps in $H^{1/2}_\bullet$] \label{lem:dense_Hbullet}
For all integers $d \geq 2$ and $0 \leq k \leq d$, the set $\mathcal{R}at(\R; \Gr_k(\C^d))$ is dense in $(H^{1/2}_\bullet, \dd_{\bullet})$.
\end{lem}

\begin{proof}
Let $\mathrm{Herm}_d \subset \Cd$ denote the real vector space of Hermitian matrices, and let
\begin{align*}
\mathcal{O} & := \{ A \in \mathrm{Herm}_d : \mathrm{dist}(A, \Gr_k(\C^d)) < \tfrac{1}{2} \} , \\
\mathcal{K} & := \{ A \in \mathrm{Herm}_d : \mathrm{dist}(A, \Gr_k(\C^d)) \leq \tfrac{1}{4} \} ,
\end{align*}
where the distance refers to $|\cdot|_F$. By Weyl's inequality, every $A \in \mathcal{O}$ has exactly $k$ eigenvalues in $(-\frac{3}{2}, -\frac{1}{2})$ and $d-k$ eigenvalues in $(\frac{1}{2}, \frac{3}{2})$. Hence the map
$$
\pi : \mathcal{O} \to \Gr_k(\C^d), \quad \pi(A) := A \, (A^2)^{-1/2} ,
$$
is smooth with $\pi(A) = A$ for $A \in \Gr_k(\C^d)$. Since $\mathcal{K}$ is compact, there is a constant $L > 0$ with
\be \label{eq:pi_lip}
| \pi(A) - \pi(B) |_F \leq L \, |A - B|_F \quad \mbox{for all $A, B \in \mathcal{K}$} .
\ee

\medskip
\textbf{Step 1 (Reduction to smooth maps that are constant near infinity).} 
Let $\Ub = \Ub_\infty + \Vb \in H^{1/2}_\bullet$ be given. We construct maps $\Wb_\eps : \R \to \Gr_k(\C^d)$ with
$$
\mbox{$\Wb_\eps = \Ub_\infty + \tilde{\Vb}_\eps$ with $\tilde{\Vb}_\eps \in C^\infty_c(\R; \Cd)$ and $\| \tilde{\Vb}_\eps - \Vb \|_{H^{1/2}} \to 0$ as $\eps \to 0$}.
$$ 
Let $\rho \in C^\infty_c((-1,1))$ with $\rho \geq 0$ and $\int \rho = 1$, let $\rho_\eps(x) = \eps^{-1} \rho(x/\eps)$, and set $\Ub_\eps := \rho_\eps * \Ub = \Ub_\infty + \Vb_\eps$ with $\Vb_\eps := \rho_\eps * \Vb \in H^\infty$. By Jensen's inequality, we have for every $x \in \R$ that
\begin{align*}
\mathrm{dist}(\Ub_\eps(x), \Gr_k(\C^d))^2 & \leq \int_\R \! \int_\R \rho_\eps(x-y) \rho_\eps(x-y') \, | \Ub(y) - \Ub(y') |_F^2 \, dy \, dy' \\
& \leq 4 \| \rho \|_{L^\infty}^2 \iint_{I_{x,\eps} \times I_{x,\eps}} \frac{ | \Ub(y) - \Ub(y') |_F^2 }{ |y - y'|^2 } \, dy \, dy' 
\end{align*}
with $I_{x,\eps} := (x - \eps, x + \eps)$. Since the integrand belongs to $L^1(\R^2)$, we deduce that
$$
\sup_{x \in \R} \mathrm{dist}(\Ub_\eps(x), \Gr_k(\C^d)) \to 0 \quad \mbox{as} \quad \eps \to 0.
$$
This argument goes back to Brezis and Nirenberg \cite{BrNi-95}, and it is the only place where the critical regularity enters: we only have $H^{1/2}(\R) \subset \mathrm{VMO}$, whereas $H^{1/2}(\R) \not \subset C(\R)$.

Next, let $\chi \in C^\infty_c((-2,2))$ with $0 \leq \chi \leq 1$ and $\chi = 1$ on $[-1,1]$, and set $\chi_R := \chi(\cdot/R)$. Since $\Vb_\eps \in H^1(\R) \subset C_0(\R)$, we can choose $R = R(\eps)$ so large that
$$
\sup_{|y| \geq R} | \Vb_\eps(y) |_F \leq \eps \quad \mbox{and} \quad \| (1 - \chi_R) \Vb_\eps \|_{H^1} \leq \eps .
$$
Then $\mathbf{A}_\eps := \Ub_\infty + \chi_R \Vb_\eps \in C^\infty(\R; \mathrm{Herm}_d)$ satisfies $\mathbf{A}_\eps(\R) \subset \mathcal{K}$ for $\eps > 0$ sufficiently small, $\mathbf{A}_\eps = \Ub_\infty$ for $|x| \geq 2R$, and $\| \mathbf{A}_\eps - \Ub \|_{H^{1/2}} \to 0$ as $\eps \to 0$. We now put
$$
\Wb_\eps := \pi(\mathbf{A}_\eps) \in C^\infty(\R; \Gr_k(\C^d)) \quad \mbox{and} \quad \tilde{\Vb}_\eps := \Wb_\eps - \Ub_\infty .
$$
Since $\pi(\Ub) = \Ub$ a.e., we have $\tilde{\Vb}_\eps - \Vb = \pi(\mathbf{A}_\eps) - \pi(\Ub)$, and \eqref{eq:pi_lip} gives $\| \tilde{\Vb}_\eps - \Vb \|_{L^2} \to 0$. Likewise, the difference quotients of $\pi(\mathbf{A}_\eps)$ are pointwise bounded by $L$ times those of $\mathbf{A}_\eps$, which converge in $L^2(\R^2)$. Passing to subsequences with $\mathbf{A}_{\eps_n} \to \Ub$ a.e., we deduce $\| \tilde{\Vb}_{\eps_n} - \Vb \|_{\dot{H}^{1/2}} \to 0$ from the dominated convergence theorem.

\medskip
\textbf{Step 2 (Rational approximation via the Cayley map).} Suppose that $\Wb : \R \to \Gr_k(\C^d)$ satisfies
$$
\mbox{$\Wb = \Ub_\infty + \Vb$ with $\Vb \in C^\infty_c(\R; \Cd)$.}
$$
We show that there exists a sequence $\Ub_N = \Ub_{\infty,N} + \Vb_N \in \Rat(\R; \Gr_k(\C^d))$ with $\Ub_{\infty,N} \to \Ub_\infty$ and $\| \Vb_N - \Vb \|_{H^{1/2}} \to 0$.

We define $\tilde{\Wb} = \Wb \circ \mathcal{S}^{-1}$ on $\T$ with the Cayley map $\mathcal{S}(x) = i \frac{x-i}{x+i}$ from $\R$ to $\pt \D \setminus \{ i \}$. Since $\tilde{\Wb}$ is constant near $i$ with $\tilde{\Wb}(i) = \Ub_\infty$, we have $\tilde{\Wb} \in C^\infty(\T; \Gr_k(\C^d))$. By \cite{GeLe-25}[Lemma A.2] and its proof, there exists a sequence $\tilde{\Wb}_N \in \Rat(\T; \Gr_k(\C^d))$ with
\be \label{eq:H1T}
\| \tilde{\Wb}_N - \tilde{\Wb} \|_{H^1(\T)} \to 0 \quad \mbox{as} \quad N \to \infty.
\ee
We set $\Ub_N := \tilde{\Wb}_N \circ \mathcal{S}$ and $\Ub_{\infty,N} := \tilde{\Wb}_N(i) = \lim_{|x| \to \infty} \Ub_N(x)$. By \eqref{eq:H1T} and $H^1(\T) \subset C(\T)$, we have $\Ub_{\infty,N} \to \Ub_\infty$. Furthermore, by the conformal invariance of the $\dot{H}^{1/2}$-seminorm (see \cite{GeLe-25}), it follows for $\Vb_N = \Ub_N - \Ub_{\infty,N}$ that
$$
\| \Vb_N - \Vb \|_{\dot{H}^{1/2}(\R)} = \| \tilde{\Wb}_N - \tilde{\Wb} \|_{\dot{H}^{1/2}(\T)} \leq C \| \tilde{\Wb}_N - \tilde{\Wb} \|_{H^1(\T)} \to 0 .
$$

It remains to show that $\|\Vb_N - \Vb \|_{L^2(\R)} \to 0$. We have $\Vb_N - \Vb = f_N \circ \mathcal{S}$ with $f_N := (\tilde{\Wb}_N - \tilde{\Wb}) - (\tilde{\Wb}_N - \tilde{\Wb})(i)$, which vanishes at $i$. By a change of variables and Hardy's inequality, we obtain
$$
\| \Vb_N - \Vb \|_{L^2(\R)}^2 = 2 \int_{\T} \frac{ | f_N(\theta) |_F^2 }{ | \eu^{i \theta} - i |^2 } \, d \theta \leq C \| \pt_\theta ( \tilde{\Wb}_N - \tilde{\Wb} ) \|_{L^2(\T)}^2 \to 0 .
$$
In particular, the rational function $\Vb_N$ belongs to $L^2$, so that $\Ub_N \in \Rat(\R; \Gr_k(\C^d))$.

\medskip
\textbf{Step 3 (Conclusion).} The claim of Lemma \ref{lem:dense_Hbullet} follows by combining Steps 1 and 2.
\end{proof}

\subsection{Weak solutions}

\label{subsec:weak}

Recall that $\langle \Fb | \Gb \rangle_{L^2} = \int_\R \Tr ( \Fb(x) \Gb(x)^* ) \, dx$ and $\langle A | B \rangle_F = \Tr(A B^*)$. For $\Ub \in \EE$ and a measurable function $\phi : \R \to \Cd$ with $\| \phi \|_{\dot{H}^{1/2}} < \infty$, we define
\be \label{def:N}
\Ns(\Ub; \phi) := - \frac{1}{2 \pi} \int_\R \! \int_\R \frac{ \big \langle [\Ub(x), \Ub(y)] \, \big | \, \phi(x) - \phi(y) \big \rangle_F }{|x-y|^2} \, dx \, dy ,
\ee
which is conjugate linear in $\phi$. This is the weak form of the nonlinearity in \eqref{eq:HWM}, obtained by symmetrizing the formula
$$
[\Ub, |D| \Ub](x) = - \frac{1}{\pi} \, \mathrm{p.v.} \! \int_\R \frac{[\Ub(x), \Ub(y)]}{|x-y|^2} \, dy
$$
in $x$ and $y$.

\begin{lem} \label{lem:N}
Let $\Ub \in \EE$ and let $\phi : \R \to \Cd$ be measurable with $\| \phi \|_{\dot{H}^{1/2}} < \infty$.
\begin{enumerate}
\item[(a)] The integral in \eqref{def:N} converges absolutely and
$$
| \Ns(\Ub; \phi) | \leq 2 \, \| \Ub \|_{\dot{H}^{1/2}} \, \| \phi \|_{\dot{H}^{1/2}} .
$$
\item[(b)] If $\Ub_n \in \EE$ with $\dd_\EE(\Ub_n, \Ub) \to 0$, then $\Ns(\Ub_n; \phi) \to \Ns(\Ub; \phi)$.
\item[(c)] If $\Ub = \Ub_\infty + \Vb$ with a constant matrix $\Ub_\infty$ and $\Vb \in H^1(\R; \Cd)$, and if $\phi \in H^{1/2}(\R; \Cd)$, then $\Ns(\Ub; \phi) = \langle [ \Ub, |D| \Vb ] \, | \, \phi \rangle_{L^2}$.
\end{enumerate}
\end{lem}

\begin{proof}
We write $\Delta \Fb := \Fb(x) - \Fb(y)$. Since $\Ub(x)$ is unitary for a.e.~$x \in \R$, we have
\be \label{eq:comm_bound}
[\Ub(x), \Ub(y)] = - [\Ub(x), \Delta \Ub] \quad \mbox{and hence} \quad \big | [\Ub(x), \Ub(y)] \big |_F \leq 2 \, | \Delta \Ub |_F .
\ee
Thus (a) follows from the Cauchy--Schwarz inequality.

(b) By \eqref{eq:comm_bound}, we have $[\Ub_n(x), \Ub_n(y)] - [\Ub(x), \Ub(y)] = - [\Ub_n(x), \Delta (\Ub_n - \Ub)] - [\Ub_n(x) - \Ub(x), \Delta \Ub]$. After division by $|x-y|$, both terms tend to zero in $L^2(\R^2)$; the first one by Lemma \ref{lem:conv_E} (a), and the second one by dominated convergence along a.e.~convergent subsequences. The claim follows from the Cauchy--Schwarz inequality.

(c) By (a) and density, we can assume $\phi \in H^1$, so that $[\Ub, \phi] \in H^{1/2}$. Using \eqref{eq:comm_bound} and the cyclicity of the trace, we find the pointwise identity $\Tr ( \Delta \Vb \, ( \Delta [\Ub, \phi] )^* ) = - \langle [\Ub(x), \Ub(y)] \, | \, \Delta \phi \rangle_F$. Dividing by $2 \pi |x-y|^2$ and integrating, we obtain
$$
\Ns(\Ub; \phi) = \big \langle |D| \Vb \, \big | \, [\Ub, \phi] \big \rangle_{L^2} = \big \langle [\Ub, |D| \Vb] \, \big | \, \phi \big \rangle_{L^2} ,
$$
where the last step uses $\Ub^* = \Ub$.
\end{proof}

\begin{definition} \label{def:weak}
We say that $\Ub \in C(\R; \EE)$ is a {\em weak solution} of \eqref{eq:HWM} if, for every $\phi \in H^{1/2}(\R; \Cd)$ with compact support, the function $t \mapsto \langle \Ub(t) | \phi \rangle_{L^2}$ is continuously differentiable on $\R$ with
\be \label{eq:weak}
\frac{d}{dt} \langle \Ub(t) | \phi \rangle_{L^2} = - \frac{i}{2} \, \Ns(\Ub(t); \phi) \quad \mbox{for all $t \in \R$}.
\ee
\end{definition}

Here the continuity of $t \mapsto \Ub(t)$ refers to the metric $\dd_\EE$. The compact support of $\phi$ is only needed for the pairing $\langle \Ub(t) | \phi \rangle_{L^2}$ to be well-defined; by Lemma \ref{lem:N} (a), the nonlinearity $[\Ub, |D| \Ub]$ belongs to $\dot{H}^{-1/2}$. By Lemma \ref{lem:N} (c), every solution $\Ub \in C(\R; H^\infty_\bullet(\R; \Gr_k(\C^d)))$ of \eqref{eq:HWM} is a weak solution.

\end{document}